\documentclass[preprint,11pt]{elsarticle}

\usepackage[T1]{fontenc}
\usepackage{amsmath,amssymb,amsthm,mathtools}
\usepackage{mathrsfs}
\usepackage{bm}
\usepackage{array}
\usepackage{booktabs}
\usepackage{enumitem}
\usepackage{microtype}
\usepackage{xcolor}
\usepackage{pgfplots}
\pgfplotsset{compat=1.18}
\usepackage[hidelinks]{hyperref}

\definecolor{paperbackground}{RGB}{255,255,255}
\pagecolor{paperbackground}

\newtheorem{theorem}{Theorem}[section]
\newtheorem{lemma}[theorem]{Lemma}
\newtheorem{proposition}[theorem]{Proposition}
\newtheorem{corollary}[theorem]{Corollary}
\theoremstyle{definition}

\theoremstyle{remark}
\newtheorem{remark}{Remark}[section]

\theoremstyle{plain}

\newcommand{\R}{\mathbb{R}}

\newcommand{\T}{\mathbb{T}}
\newcommand{\Jcal}{\mathcal{J}}
\newcommand{\Ncal}{\mathcal{N}}
\newcommand{\Gcal}{\mathcal{G}}
\newcommand{\Ical}{\mathcal{I}}

\newcommand{\Ecal}{\mathcal{E}}
\newcommand{\norm}[1]{\left\lVert #1\right\rVert}
\newcommand{\abs}[1]{\left\lvert #1\right\rvert}
\newcommand{\dd}{\,\mathrm{d}}
\newcommand{\eps}{\varepsilon}
\newcommand{\p}{\partial}

\newcommand{\dist}{\operatorname{dist}}
\newcommand{\Lip}{\operatorname{Lip}}

\newcolumntype{L}[1]{>{\raggedright\arraybackslash}p{#1}}
\journal{arXiv preprint}

\begin{document}

\begin{frontmatter}

\title{Density-Gradient Mean-Field Games}

\author[aff1]{Ruisen Qian}
\address[aff1]{School of Mathematical Sciences, Fudan University, Shanghai 200433, China}

\begin{abstract}
Motivated by the hidden fragility of limit order books, we study a mean-field game of limit order placement on a bounded depth interval with reflecting boundaries.
The density measures resting order volume per unit depth.
We model adverse selection risk through a nonlinear integral of the positive part of the density gradient.
This risk signal is positive precisely when the density increases with depth on a set of positive measure.
The coupling parameter $\lambda\ge0$ controls the effect of the signal on liquidity providers' running costs.
The main difficulty in proving existence is that even uniform convergence of the densities need not imply convergence of the risk signal.
We address this difficulty using a priori gradient estimates and compactness in the spatial $C^1$ norm.

We prove global existence of a positive strong solution in $(W^{2,1}_r)^2$, $r>3$, for every time horizon $T>0$ and all $\lambda\ge0$.
For sufficiently small $\lambda$, this solution is unique among positive strong solutions and locally stable under perturbations of the data and the feedback.
We then study stationary equilibria with unit total order volume and a constant coefficient in the quadratic cost of repricing orders.
The opportunity cost of quoting increases linearly with depth, while the weight on the risk signal decays exponentially.
We show that a strictly decreasing stationary density exists for all $\lambda\ge0$.
Above a critical value of $\lambda$, at least two other stationary densities yield a positive risk signal, and this critical value admits a lower bound proportional to the repricing cost coefficient.
\end{abstract}

\begin{keyword}
Mean-field games \sep density-gradient coupling \sep reflecting boundary \sep global existence \sep stationary multiplicity
\MSC[2020]{35Q89 \sep 35K55 \sep 91A16}
\end{keyword}

\end{frontmatter}

\section{Introduction}\label{sec:intro}

\subsection{Order-book motivation}

A limit order book records the prices and sizes of resting buy and sell orders.  The depth profile, that is, the distribution of resting volume across prices, is a central state variable for liquidity providers.  Cont et al. \cite{cont2014} study the relation between order-flow imbalance and price changes.  Cont \& de Larrard \cite{cont2013} and Huang et al. \cite{huang2015} model the dynamics of limit order books using the state of the queues.  The classical models of Kyle \cite{kyle1985} and Glosten \& Milgrom \cite{glosten1985} explain why liquidity providers require compensation for trading against informed order flow.

We describe the book on a bounded depth interval $(0,L)$, where $x=0$ is the quoting boundary and $x=L$ is the far end.  The density $m(t,x)$ is the amount of resting liquidity per unit depth, so that $\int_0^L m(t,x)\dd x$ is the total resting volume.  We take a nonincreasing profile, $m_x\le0$, as a modeling assumption for a calm book.  A large market order depletes orders near $x=0$ and can create a locally inverted profile with $m_x>0$.  We model a locally increasing profile near the quoting boundary as a signal of adverse selection.  The resulting cost encourages liquidity providers to reprice their orders farther from the boundary; cancellation is accompanied by redistribution within the modeled interval, so total mass is conserved.

We define the toxicity alarm by integrating a one-sided response to the density gradient,
\begin{equation}\label{eq:directional}
\begin{gathered}
  \Ical_\sigma[m](t)=\int_0^L \phi_\sigma\bigl(m_x(t,y)\bigr)\dd y,\\
  \phi_\sigma(p)=\frac{p_+^3}{\sigma^2+p_+^2},
  \qquad p_+=\max\{p,0\},
\end{gathered}
\end{equation}
with a smoothing scale $\sigma>0$.  The alarm is weighted by
\[
  w(x)=e^{-x/d},\qquad d>0,
\]
so that adverse-selection losses are concentrated near the quoting boundary.  A liquidity provider at depth $x$ faces the running cost
\begin{equation}\label{eq:directional-cost}
  \ell(x)+\alpha m(t,x)+\lambda w(x)\Ical_\sigma[m](t),
  \qquad \alpha>0,\quad \lambda\ge 0.
\end{equation}
Here $\ell$ is the opportunity cost of quoting at depth $x$, $\alpha m$ is a congestion cost, and $\lambda w\Ical_\sigma$ is the nonlocal toxicity cost.  The coefficient $\lambda$ measures the feedback from the book shape to the cancellation decision.

The scalar response $\phi_\sigma$ belongs to $C^{2,1}(\R)$ and vanishes on $(-\infty,0]$.  It satisfies $0\le\phi_\sigma(p)\le p_+$ and $\Lip(\phi_\sigma)\le9/8$, uniformly in $\sigma>0$.  For $0<p\ll\sigma$ one has $\phi_\sigma(p)\sim p^3/\sigma^2$, while for $p\gg\sigma$ the response is asymptotically linear.  Thus $\sigma$ is the slope scale of the response.

The dependence on the density gradient distinguishes the model from standard mean-field games, where the coupling depends on the density itself, possibly through a convolution.  Gradient dependence is natural for order books because the slope measures the local imbalance between the front and the back of the queue.  The coupling is discontinuous in the uniform topology of densities, which prevents a direct application of existence results based on weak continuity of the coupling.  We therefore work in the strong parabolic space $W^{2,1}_r(Q_T)$ with $r>3$, which controls $m$ and $m_x$ uniformly.

\subsection{Contributions and methods}

For every finite horizon and every $\lambda\ge0$, the directional system admits a positive strong solution (Theorem~\ref{thm:main-global}). The product energy identity and the entropy inequality bound the time integral of the Fisher information. A one-dimensional cancellation and a quartic interpolation inequality then give a uniform bound on $\sup_t\|m_x(t)\|_2$. This bound removes the truncation used in the Schauder construction. The argument also treats subquadratic responses at arbitrary finite coupling and quadratic responses under an explicit smallness condition.

For sufficiently small $\lambda$, the common a priori bound and the stability estimate for the forced problem give a contraction inequality between any two positive strong solutions (Theorem~\ref{thm:main-uniqueness}). For general kernel feedback, a contraction near an uncoupled solution yields a local branch and quantitative estimates for perturbations of the data, the feedback and the kernel.

In the normalized stationary problem, zero flux gives $v=-\gamma_0\nu\log r$. The substitution $\psi=\sqrt r$ reduces the system to a frozen elliptic problem and the scalar equation $a=\lambda R(a)$. The response vanishes for small $a$, is positive for large $a$, and grows at most as $\sqrt a$. These properties yield a finite threshold above which at least two activated densities coexist with the calm density (Theorem~\ref{thm:main-stationary}). The threshold has a lower bound linear in friction. At the calm matched data, the vanishing first variation of the alarm gives local uniqueness for every fixed finite coupling (Corollary~\ref{cor:calmlocal}).

\subsection{Related literature}

Mean-field game theory was introduced by Lasry \& Lions \cite{lasry2007} and by Huang et al. \cite{huang2006}.  The lecture notes of Cardaliaguet \& Porretta \cite{cardaliaguet2020}, the probabilistic treatment of Carmona \& Delarue \cite{carmona2018}, and the master-equation theory of Cardaliaguet et al. \cite{cardaliaguet2019} give comprehensive accounts.  The classical existence and uniqueness results rely on monotonicity, weak continuity, or a variational structure.

Nonlocal mean-field games on bounded domains with Neumann conditions have been studied by Bardi \& Cirant \cite{bardi2018}, who prove uniqueness results for multi-population systems.  Graber \& Mouzouni \cite{graber2018} use a variational formulation for market competition with reflection.  Short-time existence for congested mean-field games is due to Gomes \& Voskanyan \cite{gomes2015}.  Cirant \& Goffi \cite{cirant2021} develop maximal parabolic regularity for Hamilton--Jacobi equations and apply it to mean-field games.  Kernel-based and finite-rank representations of nonlocal interactions appear in the computational framework of Liu et al. \cite{liu2021} and in the Fourier approximation methods of Nurbekyan \& Sa\'ude \cite{nurbekyan2019}.  Our local theory uses a full-kernel norm and treats finite rank as an approximation, which gives a quantitative error in the strong solution space.

Stationary mean-field games with attractive interactions include the local focusing models studied by Cirant \cite{cirant2016} and the Choquard-type models studied by Bernardini \& Cesaroni \cite{bernardini2023} and Kong et al. \cite{kong2025}.  M\'esz\'aros \& Silva \cite{meszaros2018} study variational formulations of stationary second-order mean-field games.  Gomes et al. \cite{gomes2014} establish classical existence results for stationary extended mean-field games.  Carrillo et al. \cite{carrillo2019} review aggregation--diffusion energies.  In the present model, the directional alarm \eqref{eq:directional} depends on the density gradient, and stationary multiplicity follows from a scalar self-consistency equation for this alarm and from the zero interval of its response.

\subsection{Organization}

Section~\ref{sec:model} introduces the directional model, the common assumptions, and the main results.  Section~\ref{sec:global} develops global existence and the a priori estimates.  Section~\ref{sec:uniqueness} treats small-coupling uniqueness, the local branch, and perturbation estimates.  Section~\ref{sec:stationary} analyzes stationary equilibria, multiplicity, and the friction lower bound.  The appendix collects the linear parabolic estimates and the long proofs.
\section{The model and main results}\label{sec:model}

\subsection{The directional model}

Let $T>0$, $L>0$, and let $\nu>0$ be a diffusion coefficient.  The friction $\gamma\in C([0,T])$ is strictly positive.  With the running cost \eqref{eq:directional-cost}, the value function $u(t,x)$ of a representative liquidity provider and the density $m(t,x)$ of resting orders solve the Hamilton--Jacobi--Fokker--Planck system
\begin{equation}\label{eq:model}
\begin{cases}
  -u_t-\nu u_{xx}+\dfrac{1}{2\gamma(t)}\abs{u_x}^2
  =\ell(x)+\alpha m+\lambda w(x)\Ical_\sigma[m](t), & (t,x)\in Q_T,\\[2mm]
  m_t-\nu m_{xx}-\dfrac{1}{\gamma(t)}\p_x(m u_x)=0, & (t,x)\in Q_T,\\[2mm]
  u_x(t,0)=u_x(t,L)=m_x(t,0)=m_x(t,L)=0, & t\in(0,T),\\[2mm]
  u(T,x)=g(x),\qquad m(0,x)=m_0(x), & x\in(0,L),
\end{cases}
\end{equation}
where $Q_T=(0,T)\times(0,L)$.  The quadratic Hamiltonian corresponds to a quadratic adjustment cost.  The optimal drift is $-u_x/\gamma$, and the Fokker--Planck equation describes the transport of orders by this drift and by diffusion.  The Neumann condition for $u$ is the natural reflecting condition for the value function.  The Neumann condition for $m$ makes the flux $-\nu m_x-mu_x/\gamma$ vanish at $x=0,L$.  Integrating the Fokker--Planck equation over $(0,L)$ therefore gives exact mass conservation,
\[
  \int_0^L m(t,x)\dd x=\int_0^L m_0(x)\dd x=:M_0,
  \qquad t\in[0,T].
\]
Cancellation at the front is accompanied by repricing and redistribution within the modeled interval, so this total mass is conserved.  The reflecting boundary prevents liquidity from leaving the interval.

The depth variable $x$ is measured in price or tick units from the quoting boundary, and $m(t,x)$ is measured in volume per unit depth.  The congestion coefficient $\alpha>0$ and the feedback strength $\lambda\ge0$ have the units of the running cost per unit density and per unit alarm, respectively.  The smoothing scale $\sigma>0$ has the units of $m_x$ and sets the slope scale at which the response changes from cubic to asymptotically linear.

\subsection{Assumptions and strong solutions}

Throughout the paper we fix $T,L,\nu>0$, $r>3$, and $0<\beta_0<1$.  We impose the following assumptions.
\begin{enumerate}[label=(H\arabic*),leftmargin=*]
  \item $\gamma\in C([0,T])$ and there are constants $\gamma_*,\gamma^*>0$ such that
  \[
    0<\gamma_*\le\gamma(t)\le\gamma^*<\infty,\qquad t\in[0,T].
  \]
  \item $\ell\in C^1([0,L])$.
  \item $g,m_0\in C^{2+\beta_0}([0,L])$ satisfy the Neumann conditions $g'(0)=g'(L)=m_0'(0)=m_0'(L)=0$, and there is $m_{\min}>0$ such that $m_0\ge m_{\min}$ on $[0,L]$.
  \item $f\in C^2([0,L]\times[0,\infty))$, and there are constants $a_0,C_f>0$ such that
  \[
    f_z(x,z)\ge a_0,\qquad \abs{f(x,z)}\le C_f(1+z),\qquad z\ge0.
  \]
\end{enumerate}
In the directional model \eqref{eq:model}, $f(x,z)=\alpha z$.  The stationary problem considered in Section~\ref{sec:stationary} additionally assumes $\gamma(t)=\gamma_0$ and $\ell(x)=\kappa x$.  In particular, the directional model satisfies (H4) with $a_0=\alpha$, $C_f=\alpha$, and $f_{zz}=0$.

We use the parabolic space
\[
  W^{2,1}_r(Q_T)
  =\bigl\{h\in L^r(Q_T): h_t,h_x,h_{xx}\in L^r(Q_T)\bigr\}
\]
equipped with
\[
  \norm{h}_{W^{2,1}_r(Q_T)}
  =\norm{h}_{L^r(Q_T)}+\norm{h_x}_{L^r(Q_T)}
  +\norm{h_{xx}}_{L^r(Q_T)}+\norm{h_t}_{L^r(Q_T)}.
\]
Let $W^{2,1}_{r,N}(Q_T)$ be the closed subspace of $W^{2,1}_r(Q_T)$ whose elements satisfy the homogeneous Neumann trace condition.  Because $r>3$, we have the compact parabolic embedding
\begin{equation}\label{eq:embedding}
\begin{gathered}
  W^{2,1}_r(Q_T)\Subset C\bigl([0,T];C^1([0,L])\bigr),\\
  \norm{h}_{C([0,T];C^1([0,L]))}\le C_{\mathrm{emb}}\norm{h}_{W^{2,1}_r(Q_T)},
\end{gathered}
\end{equation}
which gives pointwise meaning to $m_x$.  We also use the spaces
\[
\begin{aligned}
  X&=\bigl\{(v,n)\in W^{2,1}_{r,N}(Q_T)^2:\ v(T)=0,\ n(0)=0\bigr\},\\
  Y&=L^r(Q_T)^2,\\
  X_M&=\Bigl\{(v,n)\in X:\int_0^L n(t,x)\dd x=0\ \text{for all }t\Bigr\},\\
  Y_M&=\Bigl\{(F,H)\in Y:\int_0^L H(t,x)\dd x=0\ \text{for a.e. }t\Bigr\},
\end{aligned}
\]
with $\norm{(v,n)}_X=\norm{v}_{W^{2,1}_r(Q_T)}+\norm{n}_{W^{2,1}_r(Q_T)}$.  The subscript $M$ denotes the zero-mass constraint.

A \emph{positive strong solution} of system \eqref{eq:model} is a pair $(u,m)\in W^{2,1}_{r,N}(Q_T)^2$ that satisfies the equations almost everywhere, satisfies the boundary conditions in the trace sense and the initial and terminal conditions $u(T)=g$, $m(0)=m_0$, and has $m>0$ on $\overline{Q_T}$.  When $m$ is only nonnegative, we speak of a nonnegative strong solution.

We use standard estimates for the Neumann heat equation on $(0,L)$: maximal $L^r$ regularity and trace lifting, the compact embedding and interpolation inequality, the Neumann heat-kernel bounds, and the parabolic H\"older estimate.  Their precise statements and proofs are collected in \ref{app:proofs}.  Let
\[
  D_r=\bigl\{h\in W^{2-2/r}_r(0,L): h'(0)=h'(L)=0\bigr\}.
\]
For $h\in W^{2,1}_{r,N}(Q_T)$ with $h(0)=0$, the zero-trace estimates
\begin{equation}\label{eq:heat-estimates}
\begin{gathered}
  \norm{h}_{W^{2,1}_r(Q_T)}\le C_H\norm{h_t-\nu h_{xx}}_{L^r(Q_T)},\\
  \sup_{\overline{Q_T}}\bigl(\abs{h}^2+\abs{h_x}^2\bigr)^{1/2}
  \le C_{\mathrm{emb}}\norm{h}_{W^{2,1}_r(Q_T)}
\end{gathered}
\end{equation}
hold; the same bounds hold for the time-reversed backward equation.  The embedding estimate requires no zero initial trace.  The constants depend only on $T,L,\nu,r$.

The scalar response $\phi_\sigma$ belongs to $C^{2,1}(\R)$ and vanishes on $(-\infty,0]$.  It satisfies $0\le\phi_\sigma(p)\le p_+$ and $\Lip(\phi_\sigma)\le9/8$ uniformly in $\sigma>0$.  The functional $\Ical_\sigma$ is defined on $W^{1,1}(0,L)$ and satisfies
\begin{equation}\label{eq:ailipschitz}
  \abs{\Ical_\sigma[m_1]-\Ical_\sigma[m_2]}
  \le\frac98\norm{(m_1-m_2)_x}_{L^1(0,L)}.
\end{equation}
Its first and second variations on $W^{1,\infty}(0,L)$, together with the vanishing of these variations on nonincreasing profiles, are recorded in Lemma~\ref{lem:phiproperties} in \ref{app:proofs}.

The following example shows that the alarm is discontinuous in the uniform topology; the compact embedding \eqref{eq:embedding} is the reason why the strong space is used.

\begin{remark}[Oscillating slopes]\label{rem:oscillation}
Let $M_0>0$, $A>0$, and $k_n=2\pi n/L$.  Set
\[
  m_n(x)=\frac{M_0}{L}-\frac{A}{k_n}\cos(k_nx).
\]
For large $n$, $m_n>0$ on $[0,L]$, $m_n'(0)=m_n'(L)=0$, and $\int_0^L m_n=M_0$.  The sequence converges uniformly to $M_0/L$, while
\[
  \Ical_\sigma[m_n]
  =\frac{L}{2\pi}\int_0^{2\pi}\phi_\sigma(A\sin s)\dd s>0
\]
for every $n$.  The constant density $M_0/L$ has zero alarm.  Hence $\Ical_\sigma$ is discontinuous in the uniform topology.  Since uniform convergence implies weak convergence of the associated measures, the same example rules out continuity in the weak topology on positive densities of fixed mass.  The compact embedding \eqref{eq:embedding} allows the alarm to pass to the limit in the strong space.
\end{remark}

\subsection{Main results}\label{subsec:main-results}

We first fix the normalization for the stationary problem.  Let $\gamma(t)=\gamma_0>0$, $\ell(x)=\kappa x$ with $\kappa>0$, $w(x)=e^{-x/d}$ with $d>0$, and normalize the total mass by $\int_0^L r(x)\dd x=1$.  For $a\ge0$, let $\psi_a>0$ and $\varrho_a$ solve the frozen problem
\[
\begin{gathered}
  -2\gamma_0\nu^2\psi_a''+(\kappa x+aw)\psi_a+\alpha\psi_a^3=\varrho_a\psi_a,\\
  \psi_a'(0)=\psi_a'(L)=0,
  \qquad
  \int_0^L\psi_a^2\dd x=1,
\end{gathered}
\]
and set $r_a=\psi_a^2$ and $R(a)=\Ical_\sigma[r_a]$.  A positive normalized stationary density is called calm if it equals $r_0$, and activated if it equals $r_a$ for some $a>0$ with $R(a)>0$.  The stationary system is equivalent to the scalar equation $a=\lambda R(a)$, as shown in Section~\ref{sec:stationary}.  The scaling from general mass $M_0$ is also given there.

\begin{theorem}[Global existence]\label{thm:main-global}
Assume (H1)--(H4) and let $T>0$.  For every $\lambda\ge0$ and $\sigma>0$, the directional system \eqref{eq:model} has a positive strong solution $z=(u,m)\in W^{2,1}_{r,N}(Q_T)^2$.  For every $\lambda_b<\infty$, there are constants $B$ and $c>0$ such that every positive strong solution with $0\le\lambda\le\lambda_b$ satisfies
\[
  \norm{z}_{W^{2,1}_r(Q_T)^2}\le B,
  \qquad
  m\ge c\quad\text{on }\overline{Q_T}.
\]
Here $B$ depends on $T,L,\nu,r,\beta_0,\gamma_*,\gamma^*$, the data norms $\norm{m_0}_{C^{2+\beta_0}}$, $\norm{g}_{C^{2+\beta_0}}$, $\norm{\ell}_\infty$, $M_0$, $\lambda_b$, and the constants in (H4), and is independent of $m_{\min}$ and $\sigma>0$.  The constant $c$ depends in addition on $m_{\min}$ and is also independent of $\sigma>0$.  Existence is proved in Section~\ref{subsec:directional-existence} and the a priori bounds in Section~\ref{subsec:directional-estimates}.
\end{theorem}

\begin{theorem}[Uniqueness and stability]\label{thm:main-uniqueness}
Assume (H1)--(H4) with $m_0\ge m_{\min}>0$.
\begin{enumerate}[label=(\roman*),leftmargin=*]
  \item There exists $\lambda_*>0$ such that for every $0\le\lambda<\lambda_*$ and every $\sigma>0$, the positive strong solution of system \eqref{eq:model} is unique in the class of positive strong solutions with the same data.
  \item Let $z^0$ be a positive strong solution of the uncoupled system, that is, system \eqref{eq:general-system} with $\theta=0$, and assume $m^0\ge\underline m>0$.  For a kernel feedback satisfying the assumptions of Section~\ref{subsec:kernel-branch}, there exist $\Theta>0$ and a unique branch $z^\theta$ in a closed ball around $z^0$ for $\abs{\theta}<\Theta$.  The branch is continuously differentiable in $\theta$ and obeys a Lipschitz estimate in $\theta$.  It depends Lipschitz continuously on the feedback map and quantitatively on perturbations of the data; when the feedback is continuously Fr\'echet differentiable, the dependence on the data is continuously differentiable.  Finite-rank kernels approximate the full kernel with an explicit error in the strong norm.
\end{enumerate}
Part (i) is proved in Section~\ref{subsec:small-coupling-uniqueness}.  Part (ii) is proved in Sections~\ref{subsec:kernel-branch}--\ref{subsec:perturbations}.
\end{theorem}

\begin{theorem}[Stationary multiplicity and friction lower bound]\label{thm:main-stationary}
Let $L,\nu,\gamma_0,\alpha,\kappa,d,\sigma>0$ and $w(x)=e^{-x/d}$.  There exists $\lambda_{\mathrm{st}}\in(0,\infty)$, defined by formula \eqref{eq:stationarycritical}, with the following properties.
\begin{enumerate}[label=(\roman*),leftmargin=*]
  \item For every $\lambda\ge0$, the calm density $r_0$ is a positive normalized stationary density.
  \item If $0\le\lambda<\lambda_{\mathrm{st}}$, then $r_0$ is the unique positive normalized stationary density.
  \item If $\lambda=\lambda_{\mathrm{st}}$, then at least one activated positive normalized stationary density exists.
  \item If $\lambda>\lambda_{\mathrm{st}}$, then at least two distinct activated positive normalized stationary densities coexist with $r_0$.
\end{enumerate}
Moreover, $\lambda_{\mathrm{st}}\ge\gamma_0/C_w$, where $C_w$ is defined in formula \eqref{eq:Cw}.  In particular, if $\gamma_0>\lambda C_w$, then $r_0$ is the unique positive normalized stationary density.  The theorem is proved in Section~\ref{subsec:stationary-multiplicity} and the lower bound in Section~\ref{subsec:friction-bound}.
\end{theorem}
\section{Global existence}\label{sec:global}

This section proves Theorem~\ref{thm:main-global} and treats general kernels and higher-order responses.  We first study the forced problem with a prescribed external cost $V(t,x)$ and establish a priori bounds and a uniform inverse estimate for its linearization.  For the directional model, an entropy--Fisher bound and a one-dimensional gradient estimate control $\sup_t\|m_x(t)\|_{L^2}$; a Schauder argument for a truncated bounded response and a choice of the truncation radius above the uniform signal bound then give existence.  The final subsection extends the argument to general kernels and responses with subquadratic or quadratic growth.

\subsection{The forced problem and its linearization}\label{subsec:forced}

Replacing the feedback term $\lambda w\Ical_\sigma[m]$ in system \eqref{eq:model} by a given function $V\in C(\overline{Q_T})$, we consider
\begin{equation}\label{eq:forced}
\begin{cases}
  -u_t-\nu u_{xx}+\dfrac{1}{2\gamma(t)}\abs{u_x}^2
  =\ell(x)+f(x,m)+V(t,x), & (t,x)\in Q_T,\\[2mm]
  m_t-\nu m_{xx}-\dfrac{1}{\gamma(t)}\p_x(m u_x)=0, & (t,x)\in Q_T,\\[2mm]
  u_x(t,0)=u_x(t,L)=m_x(t,0)=m_x(t,L)=0, & t\in(0,T),\\[2mm]
  u(T,x)=g(x),\qquad m(0,x)=m_0(x), & x\in(0,L).
\end{cases}
\end{equation}
A positive strong solution of system \eqref{eq:forced} is defined as in Section~\ref{sec:model}.  We assume (H1)--(H4) throughout this subsection.

The first estimate is the product energy identity and the resulting bound on the velocity.

\begin{lemma}[Product energy and velocity bounds]\label{lem:productenergy}
Fix $B_V<\infty$.  Under (H1)--(H4), every positive strong solution of system \eqref{eq:forced} with $\norm{V}_\infty\le B_V$ satisfies
\begin{equation}\label{eq:globalproduct}
\begin{aligned}
  \int_{Q_T}\Bigl(f(x,m)m+\frac{1}{2\gamma(t)}m\abs{u_x}^2\Bigr)\dd x\dd t
  &=\int_0^Lm_0u(0)\dd x-\int_0^Lm(T)g\dd x\\
  &\quad-\int_{Q_T}(\ell+V)m\dd x\dd t ,
\end{aligned}
\end{equation}
\begin{equation}\label{eq:globalenergy}
  D:=\int_{Q_T}\bigl(m^2+m\abs{u_x}^2\bigr)\dd x\dd t
  \le C_0+C_D\int_0^T\norm{V(t)}_\infty\dd t,
\end{equation}
and
\begin{equation}\label{eq:globalux}
  \sup_{0\le t\le T}\norm{u_x(t)}_{L^2}^2
  +\norm{u_{xx}}_{L^2(Q_T)}^2\le C .
\end{equation}
Here
\[
  C_D=\frac{4L\norm{m_0}_\infty}{d_*},
  \qquad
  d_*=\min\Bigl\{a_0,\frac{1}{2\gamma^*}\Bigr\}.
\]
The constant $C_0$ depends on $T,L,\nu,r,\gamma_*,\gamma^*$, the data norms, $\norm{\ell}_\infty$, and the constants in (H4), and is independent of $B_V$ and $m_{\min}$.  The constant $C$ in estimate \eqref{eq:globalux} may also depend on $B_V$.
\end{lemma}

\begin{proof}
Set $F=\ell+f(x,m)+V$ and $\mathcal A(t)=\norm{V(t)}_{L^\infty(0,L)}$.

\smallskip\noindent\textbf{Step 1: product identity and energy bound.}
Multiplying the Hamilton--Jacobi equation by $m$, multiplying the Fokker--Planck equation by $u$, adding, and integrating over space gives
\[
  \frac{\dd}{\dd t}\int_0^Lmu\dd x
  =-\int_0^L\Bigl(\frac{m\abs{u_x}^2}{2\gamma(t)}+mF\Bigr)\dd x,
\]
because the remaining terms are spatial divergences and vanish by the Neumann conditions.  Integrating in time gives identity \eqref{eq:globalproduct}.  Since $f(x,z)\ge a_0z-C_f$, the left-hand side of identity \eqref{eq:globalproduct} is at least $d_*D-C$.  The comparison principle for the Hamilton--Jacobi equation gives
\[
  u(t,x)\ge-\norm{g}_\infty-C(T-t)-\int_t^T\mathcal A(s)\dd s .
\]
Since $f(x,m)\le C_f(1+m)$ and $\int_0^Lm\dd x=M_0$, we have $\int_0^Lf(x,m)\dd x\le C_f(L+M_0)$.  Integrating the Hamilton--Jacobi equation over space yields
\[
  \int_0^Lu(0,x)\dd x\le C+C\int_0^T\mathcal A(s)\dd s .
\]
Let $M_\infty=\norm{m_0}_\infty$ and $J_V=\int_0^T\mathcal A(s)\dd s$.  Since $m_0\le M_\infty$ and $LM_\infty\ge M_0$, the comparison bound gives
\[
\begin{aligned}
  \int_0^Lm_0u(0)\dd x
  &\le M_\infty\int_0^Lu(0)\dd x\\
  &\quad+(M_0-LM_\infty)\bigl(-\norm{g}_\infty-C T-J_V\bigr)
  \le C+2LM_\infty J_V .
\end{aligned}
\]
The remaining terms on the right-hand side of identity \eqref{eq:globalproduct} are bounded by $C+(M_0+\norm{\ell}_\infty M_0T)+M_0J_V$.  Hence $d_*D\le C+3LM_\infty J_V$, which gives estimate \eqref{eq:globalenergy} with $C_D=4LM_\infty/d_*$.  The constant $C_0$ in this estimate does not involve $J_V$ or $B_V$.

\smallskip\noindent\textbf{Step 2: velocity bounds.}
Since $F\ge-C$ and $F\le C(1+m)$, the Hamilton--Jacobi equation is a backward heat equation with a source bounded above by an $L^2(Q_T)$ function, by estimate \eqref{eq:globalenergy}.  The comparison principle gives a lower bound for $u$, and the heat-kernel representation with this $L^2$ source gives an upper bound.  Hence $\norm{u}_\infty\le C$.  Testing the Hamilton--Jacobi equation with $-u_{xx}$ at a fixed time $t$ gives, using the cancellation $\int_0^L\frac{u_x^2}{2\gamma}u_{xx}\dd x=\frac1{6\gamma}[u_x^3]_0^L=0$,
\[
\begin{aligned}
  -\frac12\frac{\dd}{\dd t}\norm{u_x(t)}_{L^2}^2
  +\nu\norm{u_{xx}(t)}_{L^2}^2
  &=-\int_0^LFu_{xx}\dd x\\
  &\le\frac1{2\nu}\norm{F(t)}_{L^2}^2+\frac\nu2\norm{u_{xx}(t)}_{L^2}^2 .
\end{aligned}
\]
Integrating from $t$ to $T$ and using $u(T)=g$ yields estimate \eqref{eq:globalux}.  Thus $b=u_x/\gamma$ satisfies $\sup_t\norm{b(t)}_{L^2}\le C$.
\end{proof}

The next lemma uses the velocity bounds and the Neumann heat kernel to bound the density and the strong norm.

\begin{lemma}[Density and strong bounds]\label{lem:massbounds}
Under the hypotheses of Lemma~\ref{lem:productenergy}, every positive strong solution of system \eqref{eq:forced} satisfies
\[
  \norm{m}_{L^\infty(Q_T)}\le C,
  \qquad
  \norm{u}_{W^{2,1}_r(Q_T)}+\norm{m}_{W^{2,1}_r(Q_T)}\le C .
\]
The constants depend on the same quantities as in Lemma~\ref{lem:productenergy} and are independent of $m_{\min}$.
\end{lemma}

\begin{proof}
Write $b=u_x/\gamma$.  The Fokker--Planck equation reads $m_t-\nu m_{xx}=\p_x(bm)$.  The heat-kernel representation and the second kernel estimate in \eqref{eq:kernelbounds} give, with $\mathcal M(t)=\norm{m(t)}_{L^\infty(0,L)}$,
\[
  \mathcal M(t)\le\norm{m_0}_\infty
  +C\int_0^t\bigl(1+(t-s)^{-3/4}\bigr)\mathcal M(s)\dd s .
\]
Choose $\mu>0$ so large that $C\int_0^Te^{-\mu s}(1+s^{-3/4})\dd s\le1/2$.  Multiplying by $e^{-\mu t}$ and taking the supremum gives
\[
  \sup_t\mathcal M(t)\le2e^{\mu T}\norm{m_0}_\infty .
\]
Thus $m$ is bounded independently of the candidate solution and of $m_{\min}$.

At this point $F\in L^3(Q_T)$, because $m$ is bounded and $\ell\in C^1([0,L])$.  The one-dimensional interpolation inequality
\[
  \int_{Q_T}\abs{u_x}^6\dd x\dd t
  \le C\sup_t\norm{u_x(t)}_{L^2}^4
  \int_0^T\bigl(\norm{u_{xx}(t)}_{L^2}^2+\norm{u_x(t)}_{L^2}^2\bigr)\dd t
\]
and the gradient bound \eqref{eq:globalux} give $u_x\in L^6(Q_T)$.  Hence $F-\frac{1}{2\gamma(t)}u_x^2\in L^3(Q_T)$.  The kernel bound \eqref{eq:kernelbounds} gives $\p_xG_t\in L^s_y$ uniformly in $x$ for $1\le s<3/2$.  We choose $s=24/19<3/2$ so that
\[
  \frac13+\frac1s=1+\frac18,
  \qquad
  \int_0^Tt^{-s+1/2}\dd t<\infty .
\]
To apply the space-time Young inequality, extend the data evenly to $\T_{2L}$, reverse time in the backward equation, and extend the forcing by zero outside the time interval.  The periodic heat kernel then acts by convolution on $(0,T)\times\T_{2L}$, and Young's inequality gives $u_x\in L^8(Q_T)$.  Consequently $F-\frac{1}{2\gamma(t)}u_x^2\in L^4(Q_T)$.  The maximal $L^4$ regularity and the parabolic embedding with exponent $4$ give $u_x\in L^\infty(Q_T)$.  The maximal $L^r$ regularity then gives $\norm{u}_{W^{2,1}_r(Q_T)}\le C$.

Since $b=u_x/\gamma$ is bounded and $b_x=u_{xx}/\gamma\in L^r(Q_T)$, the Fokker--Planck equation can be written as $m_t-\nu m_{xx}=bm_x+b_xm$.  The heat estimate and the interpolation inequality
\[
  \norm{m_x}_{L^r}\le\eps\norm{m}_{W^{2,1}_r(Q_T)}+C_\eps\norm{m}_{L^r}
\]
give $\norm{m}_{W^{2,1}_r(Q_T)}\le C$ after choosing $\eps$ small and absorbing the high-order term.
\end{proof}

The third lemma gives the positive lower bound and specifies its dependence on $m_{\min}$.

\begin{lemma}[Positive lower bound]\label{lem:positivity}
Under the hypotheses of Lemma~\ref{lem:productenergy}, every positive strong solution of system \eqref{eq:forced} satisfies
\[
  m(t,x)\ge c>0
  \qquad\text{on }\overline{Q_T},
\]
where $c$ depends on $m_{\min}$, $B_V$, and the data.
\end{lemma}

\begin{proof}
Let $h=-\log m$.  The Fokker--Planck equation gives
\[
  h_t-\nu h_{xx}=-\nu h_x^2+bh_x-b_x
  \le\frac{\norm{b}_\infty^2}{4\nu}+\abs{b_x}.
\]
The Neumann heat potential maps $L^r(Q_T)$ into $L^\infty(Q_T)$ because $r>3/2$.  The comparison principle and $h(0)\le-\log m_{\min}$ therefore give
\[
  m\ge m_{\min}\exp\Bigl(-\frac{T\norm{b}_\infty^2}{4\nu}
  -C\norm{b_x}_{L^r(Q_T)}\Bigr)>0 .
\]
\end{proof}

Combining Lemmas~\ref{lem:productenergy}--\ref{lem:positivity} gives the a priori bound for the forced problem.

\begin{corollary}[A priori bound for the forced problem]\label{cor:forcedapriori}
Fix $B_V<\infty$.  There are constants $C_B$ and $c_B>0$ such that every positive strong solution of system \eqref{eq:forced} with $\norm{V}_\infty\le B_V$ satisfies
\[
  \norm{(u,m)}_{W^{2,1}_r(Q_T)^2}\le C_B,
  \qquad
  m\ge c_B\quad\text{on }\overline{Q_T}.
\]
The constant $C_B$ depends on the data norms, $B_V$, and the constants in (H4), and is independent of $m_{\min}$.  The constant $c_B$ depends in addition on $m_{\min}$.
\end{corollary}

The linearization of system \eqref{eq:forced} at a positive strong solution $(u,m)$ is the operator
\begin{equation}\label{eq:B}
  B(v,n)=\Bigl(
  -v_t-\nu v_{xx}+bv_x-an,\;
  n_t-\nu n_{xx}-\p_x(bn+cv_x)
  \Bigr),
\end{equation}
where
\[
  b=u_x/\gamma,\qquad c=m/\gamma,\qquad a=f_z(x,m).
\]
The following uniform inverse estimate is used repeatedly.  Its proof is given in \ref{app:proofs}.

\begin{lemma}[Uniform inverse estimate]\label{lem:inverse}
Let $(u,m)\in W^{2,1}_{r,N}(Q_T)^2$ with $m\ge\underline m>0$ on $\overline{Q_T}$, and let $a\in L^\infty(Q_T)$ satisfy $a_0\le a\le a^*$.  Put $b=u_x/\gamma$, $c=m/\gamma$, $c_0=\underline m/\gamma^*$, and
\[
  B_0\ge\max\bigl\{1,\norm b_\infty,\norm{b_x}_{L^r},\norm c_\infty,\norm{c_x}_\infty,a^*\bigr\}.
\]
Then $B$ is a Banach isomorphism from $X$ to $Y$ and from $X_M$ to $Y_M$.  Moreover,
\begin{equation}\label{eq:inverse}
  \norm{B^{-1}(F,H)}_X\le M\bigl(\norm{F}_{L^r(Q_T)}+\norm{H}_{L^r(Q_T)}\bigr),
\end{equation}
where $M$ depends only on $T,L,\nu,r$, $a_0,B_0$, and the bounds for $b,b_x,c,c_x$.
\end{lemma}

The next identity compares two solutions with possibly different external costs.

\begin{lemma}[Difference identity]\label{lem:difference}
Let $(u_i,m_i)$, $i=1,2$, be nonnegative strong solutions of system \eqref{eq:forced} with the same initial and terminal data and external costs $V_1,V_2\in C(\overline{Q_T})$.  Set $v=u_1-u_2$ and $n=m_1-m_2$.  Then
\begin{equation}\label{eq:differenceidentity}
\begin{aligned}
  \int_0^T\!\!\int_0^L
  \Bigl[&\bigl(f(x,m_1)-f(x,m_2)\bigr)n
  +\frac{1}{2\gamma(t)}(m_1+m_2)\abs{v_x}^2\Bigr]\dd x\dd t\\
  &=-\int_{Q_T}(V_1-V_2)n\dd x\dd t .
\end{aligned}
\end{equation}
\end{lemma}

\begin{proof}
The strong regularity is sufficient for the product rule in time and the spatial integrations by parts, and the identity does not require positivity.  Subtract the two Hamilton--Jacobi equations and the two Fokker--Planck equations.  Using the difference equations to express $v_t$ and $n_t$, integrating by parts in space, and using the Neumann conditions, we obtain
\[
\begin{aligned}
  \frac{\dd}{\dd t}\int_0^Lvn\dd x
  =-\int_0^L\Bigl[&\bigl(f(x,m_1)-f(x,m_2)\bigr)n
  +(V_1-V_2)n\\
  &+\frac{1}{2\gamma(t)}(m_1+m_2)\abs{v_x}^2\Bigr]\dd x.
\end{aligned}
\]
The momentum terms combine as
\[
  \frac{1}{2\gamma(t)}(u_{1,x}^2-u_{2,x}^2)n
  -\frac{1}{\gamma(t)}v_x(m_1u_{1,x}-m_2u_{2,x})
  =-\frac{1}{2\gamma(t)}(m_1+m_2)\abs{v_x}^2.
\]
Integrating in time and using $n(0)=0$ and $v(T)=0$ gives identity \eqref{eq:differenceidentity}.
\end{proof}

The difference identity and the inverse estimate give uniqueness and stability for the forced problem.

\begin{proposition}[Uniqueness and stability]\label{prop:forcedstability}
Assume (H1)--(H4).  Let $V_1,V_2\in C(\overline{Q_T})$ with $\norm{V_i}_\infty\le B_V$, and let $z_i=(u_i,m_i)$ be nonnegative strong solutions of system \eqref{eq:forced}.  If $V_1=V_2$, then $z_1=z_2$.  In general,
\begin{equation}\label{eq:globalforcedstability}
  \norm{z_1-z_2}_{W^{2,1}_r(Q_T)^2}
  \le M_{B_V}\norm{V_1-V_2}_{L^r(Q_T)},
\end{equation}
where $M_{B_V}$ depends on the data, on $m_{\min}$, on $B_V$, and on the fixed function $f$ through its derivative on the attained density range.
\end{proposition}

\begin{proof}
\smallskip\noindent\textbf{Uniqueness.}
Let $(u_i,m_i)$ be two nonnegative strong solutions with the same $V$.  Set $v=u_1-u_2$ and $n=m_1-m_2$.  The identity \eqref{eq:differenceidentity} with $V_1=V_2$ gives
\[
  \int_{Q_T}\Bigl[\bigl(f(x,m_1)-f(x,m_2)\bigr)n
  +\frac{1}{2\gamma(t)}(m_1+m_2)\abs{v_x}^2\Bigr]\dd x\dd t=0 .
\]
Since $f_z\ge a_0$, the first term is at least $a_0\norm{n}_{L^2}^2$.  Hence $n=0$.  The difference of the Hamilton--Jacobi equations is then
\[
  -v_t-\nu v_{xx}+\frac{u_{1,x}+u_{2,x}}{2\gamma(t)}v_x=0,
  \qquad v(T)=0.
\]
Uniqueness for this backward linear parabolic equation gives $v=0$.

\smallskip\noindent\textbf{Stability.}
We first note that every nonnegative strong solution with data satisfying (H1)--(H4) is strictly positive.  Write the Fokker--Planck equation as $m_t-\nu m_{xx}=\p_x(bm)$ with $b=u_x/\gamma$, and for $\eps>0$ put $h_\eps=-\log(m+\eps)$.  Then
\[
  (h_\eps)_t-\nu(h_\eps)_{xx}
  =-\nu\abs{(h_\eps)_x}^2+b(h_\eps)_x-\frac{m}{m+\eps}b_x
  \le\frac{\norm b_\infty^2}{4\nu}+\abs{b_x}.
\]
The comparison principle, the initial bound $h_\eps(0)\le-\log m_{\min}$, and $\eps\downarrow0$ give
\[
  m(t,x)\ge m_{\min}\exp\Bigl(-\frac{T\norm b_\infty^2}{4\nu}
  -C\norm{b_x}_{L^r(Q_T)}\Bigr)>0
  \qquad\text{on }\overline{Q_T}.
\]
Hence Corollary~\ref{cor:forcedapriori} and Lemma~\ref{lem:inverse} apply to $z_1$ and $z_2$.
For two external costs $V_1,V_2$, the difference $(v,n)$ solves $B(v,n)=(V_1-V_2,0)$ with
\[
\begin{aligned}
  b&=\frac{1}{2\gamma(t)}(u_{1,x}+u_{2,x}),&
  c&=\frac{1}{2\gamma(t)}(m_1+m_2),\\
  a&=\int_0^1f_z(x,m_2+s(m_1-m_2))\dd s .
\end{aligned}
\]
The common a priori bounds of Corollary~\ref{cor:forcedapriori} control $b,b_x,c,c_x,a$, and $a\ge a_0$.  Lemma~\ref{lem:inverse} therefore gives estimate \eqref{eq:globalforcedstability}.
\end{proof}

The solution map for the forced problem is now constructed by a homotopy argument.

\begin{theorem}[Existence and stability for the forced problem]\label{thm:forcedexistence}
Assume (H1)--(H4).  For each $V\in C(\overline{Q_T})$ there is a unique positive strong solution $z^V$ of system \eqref{eq:forced}, and it satisfies the stability estimate \eqref{eq:globalforcedstability}.  For every $B<\infty$, the map
\[
  S\colon\{V\in C(\overline{Q_T}):\norm{V}_\infty\le B\}\longrightarrow W^{2,1}_{r,N}(Q_T)^2,
  \qquad V\longmapsto z^V,
\]
is Lipschitz with constant $M_B$ in the norm of $L^r(Q_T)$.
\end{theorem}

\begin{proof}
Set $\overline m=M_0/L$ and fix $\alpha>0$.  For $0\le\tau\le1$, define
\[
\begin{aligned}
  f_\tau&=(1-\tau)\alpha z+\tau f(x,z),&
  \ell_\tau&=\tau\ell,&
  V_\tau&=\tau V,\\
  g_\tau&=\tau g,&
  m_{0,\tau}&=(1-\tau)\overline m+\tau m_0,
\end{aligned}
\]
and keep $\gamma$ fixed.  At $\tau=0$, the solution is $m=\overline m$ and $u=\alpha\overline m(T-t)$.  Let $S_0$ be the set of $\tau\in[0,1]$ for which the problem with data $f_\tau,\ell_\tau,V_\tau,g_\tau,m_{0,\tau}$ has a positive strong solution.  The set $S_0$ is nonempty.

The set $S_0$ is relatively open.  Introduce the parameter-dependent heat lift
\[
  E_\tau=\bigl(P^N_{T-t}g_\tau,\;P^N_tm_{0,\tau}\bigr).
\]
Since $m_{0,\tau}$ has constant mass $M_0$, the density component of $E_\tau$ has spatial integral $M_0$ throughout.  Write $z=E_\tau+w$ with $w\in X_M$, and let $\mathcal G_\tau(z)$ be the residual of the system with data $f_\tau,\ell_\tau,V_\tau,g_\tau,m_{0,\tau}$.  Fix $\tau_*\in S_0$, let $z_*=(u_*,m_*)$ be a corresponding positive strong solution, and put $w_*=z_*-E_{\tau_*}\in X_M$.  On a neighborhood of $(\tau_*,w_*)$ in $\R\times X_M$ on which the density remains positive, the map $(\tau,w)\mapsto\mathcal G_\tau(E_\tau+w)$ is continuously Fr\'echet differentiable with values in $Y_M$.  Its derivative with respect to $w$ at $(\tau_*,w_*)$ is the operator $B$ of formula \eqref{eq:B} on $X_M\to Y_M$, with $a=f_{\tau_*,z}$, $b=u_{*,x}/\gamma$, and $c=m_*/\gamma$, and Lemma~\ref{lem:inverse} shows that it is an isomorphism.  The affine formulas for the homotopy extend to a real neighborhood of each parameter, so the implicit function theorem gives solutions for $\tau$ sufficiently close to $\tau_*$.  Intersecting this parameter neighborhood with $[0,1]$ proves relative openness.

The set $S_0$ is relatively closed.  If $\tau_j\to\tau$ and $z_j$ are the corresponding solutions, Lemmas~\ref{lem:productenergy}--\ref{lem:positivity} give a common $W^{2,1}_r(Q_T)^2$ bound and a common positive lower bound, because the constants in (H4) are uniform along the path and $m_{0,\tau}\ge\min\{M_0/L,m_{\min}\}$.  The compact embedding \eqref{eq:embedding} into $C([0,T];C^1([0,L]))$ gives a subsequence with $u_j\to u$, $u_{j,x}\to u_x$, $m_j\to m$, and $m_{j,x}\to m_x$ uniformly, while the terminal traces converge in $D_r$.  The Hamilton--Jacobi source converges strongly in $L^r$, so the heat estimate gives $u_j\to u$ in $W^{2,1}_r(Q_T)$.  The Fokker--Planck source $\gamma^{-1}(m_{j,x}u_{j,x}+m_ju_{j,xx})$ converges strongly in $L^r$, so the heat estimate gives $m_j\to m$ in $W^{2,1}_r(Q_T)$.  The limit satisfies the equations and the trace conditions and keeps the positive lower bound.  Hence $\tau\in S_0$, and $S_0=[0,1]$.  This proves existence.  Uniqueness and the stability estimate follow from Proposition~\ref{prop:forcedstability}.
\end{proof}

The positive lower bound on $m_0$ can be removed by approximation.

\begin{corollary}[Nonnegative initial density]\label{cor:nonnegativeinitial}
Assume (H1)--(H4), but replace $m_0\ge m_{\min}>0$ by $m_0\ge0$ and $M_0>0$.  For every $V\in C(\overline{Q_T})$ with $\norm{V}_\infty\le B$, the forced system \eqref{eq:forced} has a unique nonnegative strong solution.  It satisfies the common $W^{2,1}_r(Q_T)^2$ bound of Corollary~\ref{cor:forcedapriori}, with a constant that depends on $\norm{m_0}_\infty$, $M_0$, $B$, and the data, and not on a positive lower bound.  If $V\in C^{\beta/2,\beta}(\overline{Q_T})$ and $\gamma\in C^{\beta/2}([0,T])$ with $0<\beta<\min\{\beta_0,1-3/r\}$, then the solution is classical and $m(t,x)>0$ for every $t>0$ and $x\in[0,L]$.
\end{corollary}

\begin{proof}
Let $m_{0,\eps}=(1-\eps)m_0+\eps M_0/L$ with $0<\eps<1$, and let $z_\eps$ be the corresponding positive strong solution.  The proofs of Lemmas~\ref{lem:productenergy} and \ref{lem:massbounds} give, before the lower-bound step, $W^{2,1}_r(Q_T)^2$ bounds that are uniform in $\eps$.  The compact embedding \eqref{eq:embedding} into $C([0,T];C^1([0,L]))$ gives a convergent subsequence, and the heat estimates identify the limit as a nonnegative strong solution.  Uniqueness follows from Proposition~\ref{prop:forcedstability}: the difference identity gives $n=0$, and then $v$ solves the backward linear parabolic equation with bounded drift and zero terminal value, so $v=0$.  The classical regularity follows from Lemma~\ref{lem:heatholder} applied first to the Hamilton--Jacobi equation and then to the Fokker--Planck equation.  For strict positivity, extend $m$ evenly and $b=u_x/\gamma$ oddly to $\T_{2L}$.  The drift is continuous and $b_x$ is bounded.  The strong maximum principle for the periodic Fokker--Planck equation and $M_0>0$ exclude a zero at a positive time.
\end{proof}

The next corollary records the classical regularity conditions.  An arbitrary continuous external cost produces a strong solution, and the Hölder condition on $V$ is sufficient for the stated Schauder conclusion.

\begin{corollary}[Classical regularity]\label{cor:classicalforced}
Let $V\in C^{\beta/2,\beta}(\overline{Q_T})$ and $\gamma\in C^{\beta/2}([0,T])$ with $0<\beta<\min\{\beta_0,1-3/r\}$.  Assume $g,m_0\in C^{2+\beta}([0,L])$ satisfy the endpoint Neumann conditions.  Then the positive strong solution of Theorem~\ref{thm:forcedexistence} belongs to $C^{1+\beta/2,2+\beta}(\overline{Q_T})$.  The same conclusion holds for the nonnegative solutions of Corollary~\ref{cor:nonnegativeinitial}.
\end{corollary}

\begin{proof}
The trace embedding gives $m,m_x\in C^{\beta/2,\beta}(\overline{Q_T})$.  Since $f\in C^2$ and $\ell\in C^1([0,L])\subset C^\beta([0,L])$, the Hamilton--Jacobi source
\[
  \ell+f(x,m)+V-\frac{1}{2\gamma(t)}u_x^2
\]
belongs to $C^{\beta/2,\beta}(\overline{Q_T})$.  Lemma~\ref{lem:heatholder} gives $u\in C^{1+\beta/2,2+\beta}(\overline{Q_T})$.  The Fokker--Planck source $\gamma^{-1}(m_xu_x+mu_{xx})$ then belongs to $C^{\beta/2,\beta}$, and Lemma~\ref{lem:heatholder} gives the stated regularity of $m$.
\end{proof}

\subsection{A priori estimates for the directional model}\label{subsec:directional-estimates}

We fix a smooth cutoff $\eta\in C^\infty(\R)$ with $0\le\eta\le1$, $\eta=1$ on $[0,1]$, and $\eta=0$ on $[2,\infty)$.  For $R>0$, define the truncated feedback
\[
  V_R[m](t,x)=\lambda w(x)\,\eta\!\left(\frac{\Ical_\sigma[m](t)}{R}\right)\Ical_\sigma[m](t).
\]
Since $0\le\eta(s/R)s\le2R$ for $s\ge0$, the truncated response is bounded by $2\lambda\norm{w}_\infty R$.  The truncated system is the system \eqref{eq:model} with $\lambda w\Ical_\sigma[m]$ replaced by $V_R[m]$.

The first estimate is the entropy--Fisher bound.

\begin{lemma}[Entropy--Fisher bound]\label{lem:fisher}
Let $(u,m)$ be a positive strong solution of system \eqref{eq:forced} with external cost $V$.  Put
\[
  \mathscr H(m)=\int_0^Lm\log m\dd x,
  \qquad
  I(t)=\int_0^L\frac{\abs{m_x(t,x)}^2}{m(t,x)}\dd x .
\]
Then
\[
  \frac{\dd}{\dd t}\mathscr H(m)
  \le-\frac\nu2I(t)+\frac{1}{2\nu\gamma_*^2}\int_0^Lm\abs{u_x}^2\dd x .
\]
Consequently,
\begin{equation}\label{eq:fisherbound}
\begin{gathered}
  \int_0^TI(t)\dd t\le C_{I,0}+C_ID,\\
  C_{I,0}=\frac2\nu\Bigl(\mathscr H(m_0)-M_0\log\frac{M_0}{L}\Bigr),
  \qquad
  C_I=\frac{1}{\nu^2\gamma_*^2}.
\end{gathered}
\end{equation}
\end{lemma}

\begin{proof}
Multiplying the Fokker--Planck equation by $1+\log m$ and integrating over space gives
\[
  \frac{\dd}{\dd t}\mathscr H(m)
  =-\nu I(t)-\int_0^L\gamma^{-1}u_xm_x\dd x
  \le-\frac\nu2I(t)+\frac{1}{2\nu\gamma_*^2}\int_0^Lm\abs{u_x}^2\dd x .
\]
Since $\mathscr H(m(T))\ge M_0\log(M_0/L)$ by Jensen's inequality, integration in time gives estimate \eqref{eq:fisherbound}.
\end{proof}

For the truncated cost, the product energy bound and the Fisher bound close on $D$ and $\int_0^T I$.

\begin{corollary}[Energy--entropy closure]\label{cor:truncatedclosure}
Let $(u,m)$ be a positive strong solution of the truncated system with $0\le\lambda\le\lambda_b$.  Then there is $C$, depending on the data, $\lambda_b$, and the constants in (H4), such that
\[
  D+\int_0^TI(t)\dd t+\int_0^T\norm{V_R[m](t)}_{L^\infty(0,L)}^2\dd t\le C .
\]
The constant is independent of $R$ and of $\sigma>0$.
\end{corollary}

\begin{proof}
Since $0\le\eta\le1$, we have
\[
  \abs{V_R[m](t,x)}
  \le\lambda\norm{w}_\infty\Ical_\sigma[m](t)
  \le\lambda\norm{w}_\infty\sqrt{M_0I(t)},
\]
where the last inequality follows from Cauchy--Schwarz and $\int_0^Lm=M_0$.  Lemma~\ref{lem:productenergy} and estimate \eqref{eq:fisherbound} give
\[
  D\le C_0+C_D\lambda\norm{w}_\infty\sqrt{M_0T}
  \Bigl(\int_0^TI(t)\dd t\Bigr)^{1/2}
  \le C+C\bigl(1+D\bigr)^{1/2}.
\]
Young's inequality gives $D\le C$.  Then estimate \eqref{eq:fisherbound} gives $\int_0^TI(t)\dd t\le C$, and
\[
  \int_0^T\norm{V_R[m](t)}_{L^\infty(0,L)}^2\dd t
  \le\lambda^2\norm{w}_\infty^2M_0\int_0^TI(t)\dd t\le C .
\]
The constants use only the bound $\phi_\sigma\le p_+$, which is uniform in $\sigma>0$.
\end{proof}

We now isolate the gradient lifting argument shared by the linear and higher-order responses.

\begin{lemma}[Gradient lifting]\label{lem:gradientlifting}
Let $(u,m)$ be a positive strong solution of system \eqref{eq:forced} with external cost $V$.  Assume there are constants $C_1,C_3$ such that
\begin{enumerate}[label=(\roman*),leftmargin=*]
  \item $D\le C_1$;
  \item either $\norm{V}_{L^2(Q_T)}\le C_3$, or $V\in L^1(0,T;W^{1,\infty}(0,L))$ and
  \[
    \int_0^T\norm{V_x(t)}_{L^\infty(0,L)}\dd t\le C_3;
  \]
  \item there is $C_V>0$ such that
  \[
    \abs{V(t,x)}\le C_V\bigl(1+\norm{m_x(t)}_{L^2(0,L)}^2\bigr)
    \qquad\text{on }Q_T .
  \]
\end{enumerate}
Then there is $C$, depending on $C_1,C_3,C_V$ and the data, such that
\[
\begin{gathered}
  \norm{m}_{L^\infty(Q_T)}
  +\sup_t\norm{u_x(t)}_{L^2(0,L)}
  +\norm{u_{xx}}_{L^2(Q_T)}\\
  +\norm{u_x}_{L^6(Q_T)}
  +\sup_t\norm{m_x(t)}_{L^2(0,L)}
  +\norm{m_{xx}}_{L^2(Q_T)}\\
  +\norm{u}_{W^{2,1}_r(Q_T)}
  +\norm{m}_{W^{2,1}_r(Q_T)}
  +\norm{V}_\infty\le C .
\end{gathered}
\]
\end{lemma}

\begin{proof}
\smallskip\noindent\textbf{Step 1: velocity bound.}
Write $F_0=\ell+f(x,m)$ and $F=F_0+V$.  Multiplying the Hamilton--Jacobi equation by $-u_{xx}$ and integrating by parts in space gives
\begin{equation}\label{eq:hjbintegrated}
  -\frac12\frac{\dd}{\dd t}\norm{u_x(t)}_{L^2}^2
  +\nu\norm{u_{xx}(t)}_{L^2}^2
  =-\int_0^LF_0u_{xx}\dd x-\int_0^LVu_{xx}\dd x .
\end{equation}
The growth condition (H4) and $D\le C_1$ give $\norm{F_0}_{L^2(Q_T)}\le C$.  Integrating identity \eqref{eq:hjbintegrated} from $t$ to $T$ and using $u(T)=g$, we obtain
\[
  \frac12\norm{u_x(t)}_{L^2}^2+\nu\int_t^T\norm{u_{xx}(s)}_{L^2}^2\dd s
  \le C+\Bigl|\int_t^T\!\!\int_0^L(F_0+V)u_{xx}\dd x\dd s\Bigr|.
\]
If $\norm{V}_{L^2(Q_T)}\le C_3$, Young's inequality on $(t,T)\times(0,L)$ gives
\[
  \Bigl|\int_t^T\!\!\int_0^LVu_{xx}\dd x\dd s\Bigr|
  \le\frac\nu4\int_t^T\norm{u_{xx}(s)}_{L^2}^2\dd s+C\norm{V}_{L^2(Q_T)}^2 .
\]
If $\int_0^T\norm{V_x(t)}_\infty\dd t\le C_3$, we integrate by parts in space, $\int_0^LVu_{xx}\dd x=-\int_0^LV_xu_x\dd x$, and obtain
\[
\begin{aligned}
  \Bigl|\int_t^T\!\!\int_0^LV_xu_x\dd x\dd s\Bigr|
  &\le\int_0^T\norm{V_x(s)}_\infty\norm{u_x(s)}_{L^1}\dd s\\
  &\le\sqrt L\int_0^T\norm{V_x(s)}_\infty\norm{u_x(s)}_{L^2}\dd s .
\end{aligned}
\]
Writing $Y_*=\sup_t\norm{u_x(t)}_{L^2}^2$, taking the supremum in $t$ in both cases, and absorbing the terms with $u_{xx}$ gives
\[
  Y_*+\norm{u_{xx}}_{L^2(Q_T)}^2
  \le C+C\sqrt{Y_*}
  \le C+\frac12Y_*+C .
\]
Absorption gives $Y_*\le C$ and $\norm{u_{xx}}_{L^2(Q_T)}\le C$.  Hence $b=u_x/\gamma$ satisfies $\sup_t\norm{b(t)}_{L^2}\le C$.

\smallskip\noindent\textbf{Step 2: density bound and interpolation.}
The heat-kernel absorption argument of Lemma~\ref{lem:massbounds} applies with $\sup_t\norm{b(t)}_{L^2}\le C$ and gives $\norm{m}_{L^\infty(Q_T)}\le C$.  The one-dimensional interpolation inequality then gives $\norm{u_x}_{L^6(Q_T)}\le C$.  Hence
\[
  \norm{b}_{L^6(Q_T)}+\norm{b_x}_{L^2(Q_T)}\le C .
\]

\smallskip\noindent\textbf{Step 3: density gradient bound.}
Integration by parts in space, with $m_x=0$ at the endpoints, gives
\[
  \int_0^L\abs{m_x}^4\dd x
  =-3\int_0^Lmm_x^2m_{xx}\dd x .
\]
Taking absolute values and applying Cauchy--Schwarz in space and time yields
\begin{equation}\label{eq:quarticbound}
  \norm{m_x}_{L^4(Q_T)}
  \le C\norm{m}_{L^\infty(Q_T)}^{1/2}
  \norm{m_{xx}}_{L^2(Q_T)}^{1/2}.
\end{equation}
The Fokker--Planck equation reads $m_t-\nu m_{xx}=bm_x+b_xm$.  Using $\norm{b}_{L^6}+\norm{b_x}_{L^2}\le C$ and bound \eqref{eq:quarticbound}, we obtain
\[
\begin{aligned}
  \norm{bm_x+b_xm}_{L^2(Q_T)}
  &\le\norm{b}_{L^6}\norm{m_x}_{L^3}
  +\norm{m}_\infty\norm{b_x}_{L^2}\\
  &\le C\bigl(1+\norm{m_{xx}}_{L^2(Q_T)}^{1/2}\bigr).
\end{aligned}
\]
Multiplying the Fokker--Planck equation by $-m_{xx}$ and integrating over $(0,t)\times(0,L)$ gives
\[
  \frac12\norm{m_x(t)}_{L^2}^2+\nu\int_0^t\norm{m_{xx}(s)}_{L^2}^2\dd s
  \le C+C\norm{m_{xx}}_{L^2(Q_T)}
  +C\norm{m_{xx}}_{L^2(Q_T)}^{3/2}.
\]
Taking the supremum in $t$ and applying Young's inequality gives
\[
  \sup_t\norm{m_x(t)}_{L^2}^2+\nu\norm{m_{xx}}_{L^2(Q_T)}^2
  \le C+\frac\nu2\norm{m_{xx}}_{L^2(Q_T)}^2 .
\]
Absorption gives $\sup_t\norm{m_x(t)}_{L^2}\le C$.  Hence $\Ical_\sigma[m](t)\le C$ for every $t$.

\smallskip\noindent\textbf{Step 4: strong norm and bounded cost.}
By (iii) and the bound on $\norm{m_x(t)}_{L^2}$, we obtain $\norm{V}_\infty\le C$.  The source $F-\frac{1}{2\gamma}u_x^2$ belongs to $L^3(Q_T)$, because $m$ is bounded and $V$ is bounded.  The bootstrap of Lemma~\ref{lem:massbounds} with $s=24/19$ gives $u_x\in L^8(Q_T)$, then $u_x\in L^\infty(Q_T)$ by maximal $L^4$ regularity, and then $\norm{u}_{W^{2,1}_r(Q_T)}\le C$ by maximal $L^r$ regularity.  Since $b\in L^\infty(Q_T)$ and $b_x\in L^r(Q_T)$, the interpolation argument of Lemma~\ref{lem:massbounds} gives $\norm{m}_{W^{2,1}_r(Q_T)}\le C$.
\end{proof}

The next corollary gives the bounds used in the existence proof and in Section~\ref{sec:uniqueness}.

\begin{corollary}[A priori bounds for the truncated and original systems]\label{cor:directionalapriori}
Let $\lambda_b<\infty$.
\begin{enumerate}[label=(\roman*),leftmargin=*]
  \item Let $(u_R,m_R)$ be a positive strong solution of the truncated system with $0\le\lambda\le\lambda_b$.  Then there is $C_*$, independent of $R$ and of $\sigma>0$, such that
  \[
    \norm{(u_R,m_R)}_{W^{2,1}_r(Q_T)^2}\le C_*,
    \qquad
    \norm{\Ical_\sigma[m_R]}_{C([0,T])}\le C_* .
  \]
  \item Let $(u,m)$ be any positive strong solution of the original directional system \eqref{eq:model} with $0\le\lambda\le\lambda_b$.  Then
  \[
    \norm{(u,m)}_{W^{2,1}_r(Q_T)^2}\le B,
    \qquad
    m\ge c\quad\text{on }\overline{Q_T},
  \]
  where $B$ is independent of $\sigma>0$ and of $m_{\min}$, and $c>0$ depends on $m_{\min}$, $\lambda_b$, and the data.
\end{enumerate}
\end{corollary}

\begin{proof}
For the truncated system, Corollary~\ref{cor:truncatedclosure} gives (i) and (ii) of Lemma~\ref{lem:gradientlifting} with $V=V_R[m_R]$ and constants independent of $R$ and $\sigma$.  Condition (iii) holds because
\[
  \abs{V_R[m_R]}\le\lambda\norm{w}_\infty\Ical_\sigma[m_R]
  \le\lambda\norm{w}_\infty\sqrt L\norm{m_{R,x}(t)}_{L^2}
\]
and $\sqrt L\norm{m_{R,x}(t)}_{L^2}\le\frac12(L+\norm{m_{R,x}(t)}_{L^2}^2)\le C_L(1+\norm{m_{R,x}(t)}_{L^2}^2)$.  This proves (i).  The same estimates apply to the original system with $V=\lambda w\Ical_\sigma[m]$, because $\abs{\Ical_\sigma[m]}\le\int\abs{m_x}\le\sqrt{M_0I}$ and $\Ical_\sigma[m]\le\int\abs{m_x}\le\sqrt{L}\norm{m_x}_{L^2}$.  Lemma~\ref{lem:positivity} then gives the lower bound $c$ depending on $m_{\min}$.
\end{proof}

\subsection{Existence for the directional model}\label{subsec:directional-existence}

We first state the Schauder construction for a bounded response.

\begin{proposition}[Bounded response]\label{prop:boundedresponse}
Let $\mathcal B=C([0,T];C_N^1([0,L]))$, where $C_N^1$ is the space of $C^1$ functions with zero derivatives at the endpoints, and let $\mathcal B_+=\{m\in\mathcal B:m\ge0\}$.  Let $\mathcal V:\mathcal B_+\to C(\overline{Q_T})$ be continuous, and assume that there is $B_V<\infty$ such that
\[
  \sup_{m\in\mathcal B_+}\norm{\mathcal V[m]}_\infty\le B_V .
\]
Then the system \eqref{eq:forced} with external cost $\mathcal V[m]$ has a positive strong solution.
\end{proposition}

\begin{proof}
By Corollary~\ref{cor:forcedapriori}, every positive strong solution of system \eqref{eq:forced} with $\norm{V}_\infty\le B_V$ satisfies
\[
  \norm{(u,m)}_{W^{2,1}_r(Q_T)^2}\le C_{B_V},
\]
where $C_{B_V}$ is independent of the solution.  By embedding \eqref{eq:embedding}, the density satisfies $\norm{m}_{\mathcal B}\le C_{\mathrm{emb}}C_{B_V}$.  Choose $R_0>C_{\mathrm{emb}}C_{B_V}$, and define $\mathcal C=\{m\in\mathcal B_+: \norm{m}_{\mathcal B}\le R_0\}$.  Let $\mathcal S(m)$ be the density component of the unique solution of system \eqref{eq:forced} with external cost $\mathcal V[m]$.  Then $\mathcal S$ maps $\mathcal C$ into itself.  The map $m\mapsto\mathcal V[m]$ is continuous from $\mathcal C$ to $C(\overline{Q_T})$ by hypothesis.  The stability estimate \eqref{eq:globalforcedstability} makes $\mathcal S$ continuous, and the compact embedding $W^{2,1}_r(Q_T)\Subset\mathcal B$ makes $\mathcal S(\mathcal C)$ relatively compact in $\mathcal B$.  The Schauder fixed-point theorem gives $m=\mathcal S(m)$, hence a positive strong solution.
\end{proof}

We now prove existence for the directional system.

\begin{proof}[Proof of Theorem~\ref{thm:main-global}, existence]
For each $R>0$, set $\mathcal V_R[m]=V_R[m]=\lambda w\,\eta(\Ical_\sigma[m]/R)\Ical_\sigma[m]$.  The feedback $\mathcal V_R$ is globally bounded on $\mathcal B_+$ by $2\lambda\norm{w}_\infty R$, and it is continuous on $\mathcal B$ because $m_j\to m$ in $\mathcal B$ gives $m_{j,x}\to m_x$ uniformly, hence $\Ical_\sigma[m_j]\to\Ical_\sigma[m]$ uniformly.  Proposition~\ref{prop:boundedresponse} therefore gives a positive strong solution $(u_R,m_R)$ of the truncated system.

By Corollary~\ref{cor:directionalapriori}(i), there is $C_*$ independent of $R$ such that
\[
  \norm{\Ical_\sigma[m_R]}_{C([0,T])}\le C_*.
\]
Choose $R>C_*$.  Then $\Ical_\sigma[m_R](t)/R<1$ for all $t$, so $\eta(\Ical_\sigma[m_R]/R)=1$ and $(u_R,m_R)$ solves the original directional system \eqref{eq:model}.  This proves existence for every $\lambda\ge0$ and $\sigma>0$.  The common bounds follow from Corollary~\ref{cor:directionalapriori}(ii), which completes the proof of Theorem~\ref{thm:main-global}.
\end{proof}

The positive lower bound on $m_0$ can be removed for the directional model as well.

\begin{corollary}[Nonnegative initial density for the directional model]\label{cor:directionalnonnegative}
Assume (H1)--(H4), but replace $m_0\ge m_{\min}>0$ by $m_0\ge0$ and $M_0>0$.  For every $\lambda\ge0$ and $\sigma>0$, the directional system \eqref{eq:model} has a nonnegative strong solution satisfying the common upper bound of Corollary~\ref{cor:directionalapriori}(ii), with a constant independent of $m_{\min}$ and $\sigma$.  If in addition $g,m_0\in C^{2+\beta}([0,L])$ and $\gamma\in C^{\beta/2}([0,T])$ with $0<\beta<\min\{\beta_0,1-3/r\}$, then the solution is classical and $m(t,x)>0$ for every $t>0$ and $x\in[0,L]$.
\end{corollary}

\begin{proof}
Let $m_{0,\eps}=(1-\eps)m_0+\eps M_0/L$ with $0<\eps<1$.  For each $\eps$, Theorem~\ref{thm:main-global} gives a positive strong solution $z_\eps$.  The upper bound of Corollary~\ref{cor:directionalapriori}(ii) is independent of $\eps$, because it uses $\norm{m_{0,\eps}}_\infty\le\norm{m_0}_\infty$, $M_0$, and the growth constants, and not the lower bound.  The compact embedding \eqref{eq:embedding} gives a subsequence with $m_\eps\to m$ and $m_{\eps,x}\to m_x$ uniformly.  The Lipschitz bound \eqref{eq:ailipschitz} identifies the limit of $\Ical_\sigma[m_\eps]$, and the heat estimates, first for the Hamilton--Jacobi equation and then for the Fokker--Planck equation, give strong convergence to a nonnegative strong solution.  The classical regularity follows from Corollary~\ref{cor:classicalforced}.  To verify the regularity hypothesis for the classical lift, note that $m_x\in C^{\beta/2,\beta}$ implies $t\mapsto\Ical_\sigma[m](t)\in C^{\beta/2}([0,T])$ by the Lipschitz estimate \eqref{eq:ailipschitz}, and the exponential weight is smooth, so the induced cost has the required H\"older regularity.  The strong maximum principle for the periodic Fokker--Planck equation gives strict positivity at positive times.
\end{proof}

\subsection{General kernels and higher-order responses}\label{subsec:general}

We now introduce the general kernel feedback.  Let $K\in C([0,L]^2;\R^{k\times k})$, let $\Phi:[0,L]\times[0,\infty)\times\R\to\R^k$, and let $\Psi:[0,L]\times\R^k\to\R$.  Set
\begin{equation}\label{eq:kernel-signal}
\begin{gathered}
  Z_K[m](t,x)=\int_0^L K(x,y)\Phi\bigl(y,m(t,y),m_y(t,y)\bigr)\dd y,\\
  \Ncal_K[m](t,x)=\Psi\bigl(x,Z_K[m](t,x)\bigr).
\end{gathered}
\end{equation}
We replace the local and nonlocal costs in system \eqref{eq:model} by $f(x,m)$ and $\theta\Ncal_K[m]$: the system is
\begin{equation}\label{eq:general-system}
\begin{cases}
  -u_t-\nu u_{xx}+\dfrac{1}{2\gamma(t)}\abs{u_x}^2
  =\ell(x)+f(x,m)+\theta\Ncal_K[m], & (t,x)\in Q_T,\\[2mm]
  m_t-\nu m_{xx}-\dfrac{1}{\gamma(t)}\p_x(m u_x)=0, & (t,x)\in Q_T,
\end{cases}
\end{equation}
with the same traces and boundary conditions as in system \eqref{eq:model}.  The directional model is the special case $k=1$, $K=1$, $\Phi(y,z,p)=\phi_\sigma(p)$, $\Psi(x,s)=w(x)s$, and $\theta=\lambda$.

We impose the following kernel assumptions.
\begin{enumerate}[label=(K\arabic*),leftmargin=*]
  \item $K$ and $\p_xK$ are continuous on $[0,L]^2$.  Put
  \[
  \begin{gathered}
    K_0=\sup_{(x,y)\in[0,L]^2}\norm{K(x,y)}_{\mathrm{op}},\qquad
    K_1=\sup_{(x,y)\in[0,L]^2}\norm{\p_xK(x,y)}_{\mathrm{op}},\\
    \kappa(K)=\sup_{x\in[0,L]}\int_0^L\norm{K(x,y)}_{\mathrm{op}}\dd y .
  \end{gathered}
  \]
  \item $\Phi$ is continuous on $[0,L]\times[0,\infty)\times\R$ and uniformly Lipschitz in $(z,p)$ on every compact subset of $[0,\infty)\times\R$, and there is $C_\Phi>0$ such that
  \[
    \abs{\Phi(y,z,p)}\le C_\Phi(1+z+\abs{p}),\qquad z\ge0.
  \]
  \item $\Psi\in C^2([0,L]\times\R^k)$, and the derivatives of $\Psi$ are bounded on every bounded subset of $[0,L]\times\R^k$.
\end{enumerate}

We first record the bounded and linear growth cases.  The bounded case follows directly from Proposition~\ref{prop:boundedresponse}.  The linear case uses the closure argument of Sections~\ref{subsec:directional-estimates}--\ref{subsec:directional-existence}.

\begin{proposition}[Linear growth response]\label{prop:lineargrowth}
Assume (H1)--(H4), (K1)--(K2), and that $\Psi\in C^2([0,L]\times\R^k)$ satisfies $\abs{\Psi(x,s)}\le C_\Psi(1+\abs{s})$.  For every finite $\theta$, the system with feedback $\Ncal_K$ has a positive strong solution.  For every $\theta_b<\infty$, all positive strong solutions with $\abs{\theta}\le\theta_b$ satisfy a common $W^{2,1}_r(Q_T)^2$ bound and a common positive lower bound.  The upper bound is independent of $m_{\min}$.
\end{proposition}

\begin{proof}
Mass conservation and the growth condition give
\[
\begin{aligned}
  \norm{Z_K[m](t)}_{L^\infty(0,L)}
  &\le K_0C_\Phi\bigl(L+M_0+\sqrt{M_0I(t)}\bigr),\\
  \norm{\Ncal_K[m](t)}_{L^\infty(0,L)}
  &\le C\bigl(1+I(t)^{1/2}\bigr).
\end{aligned}
\]
The closure argument of Corollary~\ref{cor:truncatedclosure} gives $D\le C$, $\int_0^TI(t)\dd t\le C$, and $\norm{\theta\Ncal_K[m]}_{L^2(Q_T)}\le C$.  Lemma~\ref{lem:gradientlifting} then gives the common $W^{2,1}_r(Q_T)^2$ bound and $\norm{\Ncal_K[m]}_\infty\le C$.  For existence, fix a smooth radial cutoff $\chi\in C_c^\infty(\R^k)$ with $0\le\chi\le1$, $\chi(s)=1$ for $\abs s\le1$, and $\chi(s)=0$ for $\abs s\ge2$, and truncate $\Psi$ as $\Psi_R(x,s)=\chi(s/R)\Psi(x,s)$ for $R\ge1$.  The truncated response is bounded, so Proposition~\ref{prop:boundedresponse} gives a positive strong solution.  The bound above is independent of $R$ and gives $\norm{Z_K[m_R]}_\infty\le C$.  For $R>C$, the truncation is inactive on the range of $Z_K[m_R]$, and $z_R$ solves the original system.  The lower bound follows from Lemma~\ref{lem:positivity} with $B_V=\norm{\theta\Ncal_K[m]}_\infty\le C$.
\end{proof}

We now turn to responses of order $p\in(1,2]$.  Assume (H1)--(H4), (K1)--(K2), and:
\begin{enumerate}[label=(P\arabic*),leftmargin=*]
  \item $1<p\le2$, $\Psi\in C^2([0,L]\times\R^k)$, and there are constants $C_\Psi,C_{\Psi,s}>0$ such that
  \begin{equation}\label{eq:powerresponse}
  \begin{gathered}
    \abs{\Psi(x,s)}+\abs{\p_x\Psi(x,s)}
    \le C_\Psi(1+\abs{s})^p,\\
    \norm{D_s\Psi(x,s)}\le C_{\Psi,s}(1+\abs{s})^{p-1}.
  \end{gathered}
  \end{equation}
\end{enumerate}
Define
\[
\begin{gathered}
  d_*=\min\Bigl\{a_0,\frac{1}{2\gamma^*}\Bigr\},\qquad
  C_D=\frac{4L\norm{m_0}_\infty}{d_*},\\
  C_I=\frac{1}{\nu^2\gamma_*^2},\qquad
  C_A=2C_\Psi C_\Phi^2K_0^2M_0 .
\end{gathered}
\]
For quadratic growth we use the sufficient condition
\begin{equation}\label{eq:quadraticcondition}
  \zeta:=\abs{\theta}C_DC_AC_I<1 .
\end{equation}

\begin{lemma}[Subquadratic and quadratic bounds]\label{lem:powerbounds}
Assume (H1)--(H4), (K1)--(K2), and (P1).
\begin{enumerate}[label=(\roman*),leftmargin=*]
  \item If $1<p<2$ and $\abs{\theta}\le\theta_b<\infty$, then all positive strong solutions of the system with feedback $\Ncal_K$ have a common $W^{2,1}_r(Q_T)^2$ bound and a common positive lower bound.
  \item If $p=2$, $\abs{\theta}\le\theta_b$, and $\abs{\theta}C_DC_AC_I\le\zeta_b<1$, then the same conclusion holds.
\end{enumerate}
The upper bounds depend on $T,L,\nu,r,\gamma_*,\gamma^*$, the data norms including $\norm{m_0}_\infty$ and $M_0$, $\theta_b$, $p$, $C_\Phi,C_\Psi,C_{\Psi,s},K_0,K_1$, the constants in (H4), and in part (ii) also on $(1-\zeta_b)^{-1}$.  They are independent of $m_{\min}$.  In the general kernel model there is no intrinsic smoothing parameter; bounds are uniform in a parameter whenever the displayed structural constants are uniform in it.
\end{lemma}

\begin{proof}
Write $V=\theta\Ncal_K[m]$, $\mathcal A_0(t)=\norm{V(t)}_\infty$, and $\mathcal A_1(t)=\norm{V_x(t)}_\infty$.  Mass conservation and Cauchy--Schwarz give
\[
  \norm{Z_K[m](t)}_\infty
  \le K_0C_\Phi\bigl(L+M_0+\sqrt{M_0I(t)}\bigr).
\]
Differentiating in $x$ replaces $K_0$ by $K_1$.  The growth condition \eqref{eq:powerresponse} and the chain rule
\[
  V_x=\theta\bigl(\Psi_x(x,Z_K[m])+D_s\Psi(x,Z_K[m])\p_xZ_K[m]\bigr)
\]
therefore give
\begin{equation}\label{eq:powercostbound}
  \mathcal A_0(t)+\mathcal A_1(t)\le C\abs{\theta}\bigl(1+I(t)^{p/2}\bigr).
\end{equation}
Lemma~\ref{lem:productenergy} and estimate \eqref{eq:fisherbound} yield
\[
  D\le C_0+C_D\int_0^T\mathcal A_0(t)\dd t
  \le C+C\abs{\theta}\int_0^T\bigl(1+I(t)^{p/2}\bigr)\dd t .
\]
If $1<p<2$, Hölder's inequality in time, estimate \eqref{eq:fisherbound}, and $p/2<1$ give
\[
  D\le C+C\abs{\theta}\bigl(1+D\bigr)^{p/2},
\]
and Young's inequality gives $D\le C$; the constants may depend on $p$, and the estimate is not uniform as $p\uparrow2$.  If $p=2$, the sharper bound
\[
  \mathcal A_0(t)\le\abs{\theta}\Bigl(
  2C_\Psi\bigl(1+K_0C_\Phi(L+M_0)\bigr)^2+C_AI(t)\Bigr)
\]
and estimate \eqref{eq:fisherbound} give $D\le C+\abs{\theta}C_DC_AC_ID$.  Under the condition of part (ii), absorption gives $D\le C$.  In both cases, estimate \eqref{eq:fisherbound} and bound \eqref{eq:powercostbound} give
\[
  D+\int_0^TI(t)\dd t+\int_0^T\bigl(\mathcal A_0(t)+\mathcal A_1(t)\bigr)\dd t\le C .
\]
Condition (iii) of Lemma~\ref{lem:gradientlifting} follows from (P1) and the bound $\abs{Z_K[m](t)}\le K_0C_\Phi(L+M_0+\sqrt L\norm{m_x(t)}_{L^2})$, because $p\le2$.  Hence Lemma~\ref{lem:gradientlifting} gives the common $W^{2,1}_r(Q_T)^2$ bound and $\norm{V}_\infty\le C$.  Lemma~\ref{lem:positivity} then gives the positive lower bound.
\end{proof}

\begin{theorem}[Subquadratic and quadratic responses]\label{thm:powerglobal}
Assume (H1)--(H4), (K1)--(K2), and (P1).  If $1<p<2$, then for every finite $\theta$ the system with feedback $\Ncal_K$ has a positive strong solution.  If $p=2$ and the smallness condition \eqref{eq:quadraticcondition} holds, the same conclusion holds.  All these solutions satisfy the common bounds of Lemma~\ref{lem:powerbounds}.  If $m_0\ge0$ and $M_0>0$, there exists a nonnegative strong solution satisfying the same upper bounds.  Under the additional H\"older assumptions of Corollary~\ref{cor:classicalforced}, it is classical and strictly positive for every $t>0$.
\end{theorem}

\begin{proof}
Use the radial truncation $\Psi_R(x,s)=\chi(s/R)\Psi(x,s)$ with $R\ge1$, where $\chi\in C_c^\infty(\R^k)$ satisfies $0\le\chi\le1$, $\chi(s)=1$ for $\abs s\le1$, and $\chi(s)=0$ for $\abs s\ge2$.  Its values and its spatial derivative preserve the growth condition \eqref{eq:powerresponse} with the same constant $C_\Psi$.  The additional term in the derivative is
\[
  D_s\Psi_R(x,s)=\chi(s/R)D_s\Psi(x,s)+\frac1R\Psi(x,s)D\chi(s/R).
\]
The second term is supported on $R\le\abs{s}\le2R$, where $(1+\abs{s})/R\le3$, so
\[
  \norm{D_s\Psi_R(x,s)}
  \le\bigl(C_{\Psi,s}+3C_\Psi\norm{D\chi}_\infty\bigr)(1+\abs{s})^{p-1}.
\]
This may increase $C_{\Psi,s}$ but not $C_\Psi$.  The quadratic condition \eqref{eq:quadraticcondition} uses only $C_\Psi$, so the same $\zeta_b<1$ applies to the truncations.  Each truncation is a bounded response, so Proposition~\ref{prop:boundedresponse} gives a positive strong solution.  Lemma~\ref{lem:powerbounds} gives a bound independent of $R$ for $\norm{Z_K[m_R]}_\infty$, and for $R$ large the truncation equals $\Psi$ on the attained range of $Z_K[m_R]$.  This proves existence for positive initial data.

For nonnegative initial data, take $m_{0,\eps}=(1-\eps)m_0+\eps M_0/L$ with $0<\eps<1$.  The mass is fixed and $\norm{m_{0,\eps}}_\infty\le\norm{m_0}_\infty$, so the quadratic condition is preserved.  The bounds of Lemma~\ref{lem:powerbounds} are uniform in $\eps$ and independent of the lower bound.  Compactness, the Lipschitz property of $\Phi$, and the heat estimates give a nonnegative strong solution satisfying the same upper bounds.  For the classical lift, spatial H\"older regularity of the induced cost follows from $K_x$ and $\Psi_x$, and temporal H\"older regularity follows from the local Lipschitz property of $\Phi$, the H\"older regularity of $m,m_x$, and the local Lipschitz property of $\Psi$.  Hence Corollary~\ref{cor:classicalforced} applies, and the periodic strong maximum principle gives strict positivity at positive times.
\end{proof}

\begin{remark}[Critical quadratic growth]\label{rem:quadratic}
For $p=2$, the condition \eqref{eq:quadraticcondition} is sufficient for the absorption argument above.  Failure of this absorption estimate does not imply that no solution exists.  The condition $1<p<2$ requires no smallness condition on $\theta$.
\end{remark}
\section{Uniqueness and stability}\label{sec:uniqueness}

This section proves Theorem~\ref{thm:main-uniqueness}.  Section~\ref{subsec:small-coupling-uniqueness} compares any two positive strong solutions of the directional model in the common a priori bound of Section~\ref{sec:global}.  Section~\ref{subsec:kernel-branch} constructs a unique local branch near a positive uncoupled solution for a general kernel feedback.  Section~\ref{subsec:perturbations} gives the stability estimates for perturbations of the data and of the feedback, and it derives the finite-rank approximation from the general kernel error estimate.

\subsection{Small-coupling uniqueness in the positive strong class}\label{subsec:small-coupling-uniqueness}

The common bound of Corollary~\ref{cor:directionalapriori} is uniform in $\sigma>0$ and applies to every positive strong solution.  It therefore allows us to compare two arbitrary solutions before choosing the coupling threshold.

\begin{proposition}[Small-coupling uniqueness]\label{prop:smallcoupling}
Assume (H1)--(H4) with $m_0\ge m_{\min}>0$.  There exists $\lambda_*>0$ such that for every $0\le\lambda<\lambda_*$ and every $\sigma>0$, the positive strong solution of system \eqref{eq:model} is unique in the class of positive strong solutions with the same data.
\end{proposition}

\begin{proof}
Fix $\lambda_b=1$.  By Corollary~\ref{cor:directionalapriori}(ii), there are $B$ and $c>0$, independent of $\sigma>0$, such that every positive strong solution $z=(u,m)$ with $0\le\lambda\le1$ satisfies
\[
  \norm{z}_{W^{2,1}_r(Q_T)^2}\le B,
  \qquad
  m\ge c\quad\text{on }\overline{Q_T}.
\]
Let $C_E$ be the embedding constant in
\[
  \norm{m_x}_{L^\infty(Q_T)}\le C_E\norm{m}_{W^{2,1}_r(Q_T)}.
\]
For two positive strong solutions $z_i=(u_i,m_i)$, $i=1,2$, with the same data and $0\le\lambda\le1$, set $V_i=\lambda w\Ical_\sigma[m_i]$.  Since $\abs{\Ical_\sigma[m_i]}\le\int_0^L\abs{m_{i,x}}\dd x\le L\norm{m_{i,x}}_\infty$, we have
\[
  \norm{V_i}_\infty\le\norm{w}_\infty LC_EB .
\]
Let $M_B$ be the stability constant of Proposition~\ref{prop:forcedstability} for the cost bound $B_V=\norm{w}_\infty LC_EB$.  Proposition~\ref{prop:forcedstability} and the Lipschitz bound \eqref{eq:ailipschitz} give
\[
\begin{aligned}
  \norm{z_1-z_2}_{W^{2,1}_r(Q_T)^2}
  &\le M_B\norm{V_1-V_2}_{L^r(Q_T)}\\
  &\le\lambda M_B\norm{w}_\infty\abs{Q_T}^{1/r}
  \norm{\Ical_\sigma[m_1]-\Ical_\sigma[m_2]}_{C([0,T])}\\
  &\le\lambda M_B\norm{w}_\infty\abs{Q_T}^{1/r}\frac98
  \sup_{t\in[0,T]}\norm{(m_1-m_2)_x(t)}_{L^1(0,L)}\\
  &\le\lambda M_B\norm{w}_\infty\abs{Q_T}^{1/r}\frac{9L}{8}C_E
  \norm{z_1-z_2}_{W^{2,1}_r(Q_T)^2}.
\end{aligned}
\]
Set
\[
\begin{gathered}
  q=\lambda M_B\norm{w}_\infty\abs{Q_T}^{1/r}\frac{9L}{8}C_E,\\
  \lambda_*=\min\left\{1,\frac{1}{2M_B\norm{w}_\infty\abs{Q_T}^{1/r}(9L/8)C_E}\right\}.
\end{gathered}
\]
Then $0\le q\le1/2$ for $0\le\lambda<\lambda_*$.  Hence $z_1=z_2$.  The constants $M_B$ and $C_E$ depend only on the data, the common bound $B$, and the embedding, and not on $\sigma$ or on the solutions being compared.
\end{proof}

The condition $q<1$ is sufficient for uniqueness in the full positive strong class.  It does not describe the onset of multiplicity, and the equality $q=1$ has no such interpretation.

\subsection{Local branch for a general kernel feedback}\label{subsec:kernel-branch}

We now fix a positive reference solution $z^0=(u^0,m^0)$ of the forced system \eqref{eq:forced} with $V=0$, equivalently of the general system \eqref{eq:general-system} at $\theta=0$.  We assume $m^0\ge\underline m>0$ on $\overline{Q_T}$ and that $f\in C^2$ satisfies
\[
  0<a_0\le f_z(x,z)\le a^*,\qquad \abs{f_{zz}(x,z)}\le F_2
\]
on $[0,L]\times[\underline m/2,R_m]$ for a suitable $R_m>0$ specified below.  Let $C_{\mathrm{emb}}$ be the constant in embedding \eqref{eq:embedding}.  Choose
\[
  0<\bar\rho\le\frac{\underline m}{2C_{\mathrm{emb}}},
\]
and set
\[
  R_m=C_{\mathrm{emb}}\bigl(\norm{m^0}_{W^{2,1}_r(Q_T)}+\bar\rho\bigr),
  \qquad
  D=[0,L]\times[\underline m/2,R_m]\times[-R_m,R_m].
\]
Every density with $\norm{m-m^0}_{W^{2,1}_r(Q_T)}\le\bar\rho$ satisfies $(y,m(t,y),m_y(t,y))\in D$.

We consider the kernel feedback \eqref{eq:kernel-signal} and assume that $\Phi(y,z,p)$ is continuous in $y$ and twice continuously differentiable in $(z,p)$, with these derivatives continuous on a neighborhood of $D$.  Set
\[
  A_j=\sup_D\norm{D^j_{(z,p)}\Phi},\qquad j=0,1,2.
\]
Let $K\in C([0,L]^2;\R^{k\times k})$ and fix $\overline\kappa>0$ such that $\kappa(K)\le\overline\kappa$.  Assume that $\Psi(x,s)$ is continuous in $x$ and twice continuously differentiable in $s$, with the relevant derivatives continuous on a neighborhood of $[0,L]\times\{s\in\R^k:\abs s\le\overline\kappa A_0\}$, and set
\[
  P_j=\sup_{x,\abs s\le\overline\kappa A_0}\norm{D_s^j\Psi(x,s)},\qquad j=0,1,2.
\]

\begin{lemma}[Kernel feedback regularity]\label{lem:kernelvariations}
The map $\Ncal_K$ is continuously twice Fr\'echet differentiable from the density neighborhood into $L^r(Q_T)$.  The constants
\begin{equation}\label{eq:kernelconstants}
\begin{aligned}
  N_{0,K}&=\abs{Q_T}^{1/r}P_0,\\
  N_{1,K}&=\abs{Q_T}^{1/r}P_1\overline\kappa A_1C_{\mathrm{emb}},\\
  N_{2,K}&=\abs{Q_T}^{1/r}C_{\mathrm{emb}}^2
  \bigl(P_2\overline\kappa^2A_1^2+P_1\overline\kappa A_2\bigr)
\end{aligned}
\end{equation}
give the bounds
\[
\begin{gathered}
  \norm{\Ncal_K[m]}_{L^r}\le N_{0,K},\qquad
  \norm{D\Ncal_K[m]}_{W^{2,1}_r(Q_T)\to L^r}\le N_{1,K},\\
  \norm{D^2\Ncal_K[m]}_{W^{2,1}_r(Q_T)\times W^{2,1}_r(Q_T)\to L^r}\le N_{2,K}.
\end{gathered}
\]
For two kernels $K,\widetilde K$ with $\kappa(K),\kappa(\widetilde K)\le\overline\kappa$,
\begin{equation}\label{eq:kernelfeedbackerror}
  \sup_{\norm{m-m^0}_{W^{2,1}_r(Q_T)}\le\bar\rho}
  \norm{\Ncal_K[m]-\Ncal_{\widetilde K}[m]}_{L^r(Q_T)}
  \le\abs{Q_T}^{1/r}P_1A_0\kappa(K-\widetilde K).
\end{equation}
\end{lemma}

\begin{proof}
The integral norm of the kernel gives
\[
\begin{gathered}
  \norm{Z_K[m]}_{C(\overline{Q_T})}\le\overline\kappa A_0,
  \qquad
  \norm{DZ_K[m]h}_{C(\overline{Q_T})}\le\overline\kappa A_1C_{\mathrm{emb}}\norm h_{W^{2,1}_r(Q_T)},\\
  \norm{D^2Z_K[m][h,j]}_{C(\overline{Q_T})}
  \le\overline\kappa A_2C_{\mathrm{emb}}^2\norm h_{W^{2,1}_r(Q_T)}\norm j_{W^{2,1}_r(Q_T)}.
\end{gathered}
\]
The Taylor remainder is uniform on $D$, and the kernel integral is bounded and linear.  Hence these variations are continuous Fr\'echet derivatives.  The chain rule for $\Psi$ gives formulas \eqref{eq:kernelconstants}.  For the same density, the difference of the two kernel functionals is at most $A_0\kappa(K-\widetilde K)$ in the uniform norm.  The response ball is convex, so the $P_1$-Lipschitz bound for $\Psi$ gives bound \eqref{eq:kernelfeedbackerror}.
\end{proof}

We next state the abstract contraction lemma for a feedback map on the density ball.  For a feedback map $\mathcal V$ and a parameter $\theta$, the residual of the system is
\begin{equation}\label{eq:residual}
\begin{gathered}
  \Gcal_\theta(u,m)=\Bigl(
  -u_t-\nu u_{xx}+\frac{1}{2\gamma}u_x^2-\ell-f(x,m)-\theta\mathcal V[m],\\
  \qquad\qquad
  m_t-\nu m_{xx}-\frac{1}{\gamma}\p_x(mu_x)
  \Bigr).
\end{gathered}
\end{equation}

\begin{lemma}[Contraction branch]\label{lem:branchcontraction}
Let $\mathcal V$ map the density ball $\{m:\norm{m-m^0}_{W^{2,1}_r(Q_T)}\le\bar\rho\}$ into $L^r(Q_T)$ and satisfy
\[
  \sup_m\norm{\mathcal V[m]}_{L^r}\le N_0,
  \qquad
  \norm{\mathcal V[m]-\mathcal V[\widetilde m]}_{L^r}
  \le N_1\norm{m-\widetilde m}_{W^{2,1}_r(Q_T)}.
\]
Let $\Gcal_\theta(u,m)$ be the residual \eqref{eq:residual} with feedback $\theta\mathcal V[m]$, and let $M$ be the inverse-norm bound of Lemma~\ref{lem:inverse} at $z^0$.  There exist $\rho>0$ and $\Theta>0$ such that for every $\abs\theta<\Theta$, the system has a unique strong solution
\[
  z^\theta=z^0+w,\qquad w\in X_M,\qquad \norm w_X\le\rho,
\]
and it satisfies
\begin{equation}\label{eq:branchbound}
  \norm{z^\theta-z^0}_{W^{2,1}_r(Q_T)^2}\le2M\abs\theta N_0,
  \qquad
  \norm{z^\theta-z^\eta}_{W^{2,1}_r(Q_T)^2}\le2MN_0\abs{\theta-\eta}.
\end{equation}
The density of $z^\theta$ satisfies $m^\theta\ge\underline m/2$ on $\overline{Q_T}$.
\end{lemma}

\begin{proof}
The residual \eqref{eq:residual} is defined on a positive neighborhood of $z^0+X_M$ and maps it into $Y_M$, because $f$ and the feedback may not be defined for negative densities.  Its derivative with respect to $z$ at $(0,z^0)$ is the operator $B$ of Lemma~\ref{lem:inverse} with $a=f_z(x,m^0)$.  For $w_i=(v_i,n_i)$, the second derivative of $\Gcal_0$ contributes $\gamma^{-1}v_{1,x}v_{2,x}$, $-f_{zz}n_1n_2$, and $-\gamma^{-1}\p_x(n_1v_{2,x}+n_2v_{1,x})$.  Bounding one factor in each product by its uniform norm and the other by its $L^r$ norm gives
\[
  \norm{D^2\Gcal_0(z)[w_1,w_2]}_Y
  \le L_0\norm{w_1}_{W^{2,1}_r(Q_T)^2}\norm{w_2}_{W^{2,1}_r(Q_T)^2}
\]
for $\norm{z-z^0}_{W^{2,1}_r(Q_T)^2}\le\bar\rho$, where
\[
  L_0=C_{\mathrm{emb}}\Bigl(\frac{3}{\gamma_*}+F_2\Bigr).
\]
Let $R_0(w)=\Gcal_0(z^0+w)-Bw$.  Since $\Gcal_0(z^0)=0$,
\begin{equation}\label{eq:remainder}
  \norm{R_0(w)}_Y\le\frac{L_0}{2}\norm w_X^2,
  \qquad
  \norm{DR_0(w)}_{X_M\to Y_M}\le L_0\norm w_X.
\end{equation}
Define
\[
  \rho=\min\bigl\{\bar\rho,(4ML_0)^{-1}\bigr\},
  \qquad
  \Theta=\min\bigl\{(4MN_1)^{-1},\rho/(8MN_0)\bigr\},
\]
with a reciprocal of $0$ interpreted as $+\infty$.  The equation is equivalent to
\[
  w=\mathcal T_\theta(w)
  =B^{-1}\bigl((\theta\mathcal V[m^0+n],0)-R_0(w)\bigr).
\]
On the closed ball of radius $\rho$, the definitions of $\rho$ and $\Theta$ give, using the Lipschitz bound for $\mathcal V$ and the bound \eqref{eq:remainder} for $DR_0$, the two-point estimates
\[
\begin{aligned}
  \norm{\mathcal T_\theta(w_1)-\mathcal T_\theta(w_2)}_X
  &\le M(\abs\theta N_1+L_0\rho)\norm{w_1-w_2}_X
  \le\tfrac12\norm{w_1-w_2}_X,\\
  \norm{\mathcal T_\theta(w)}_X
  &\le M\abs\theta N_0+\tfrac12ML_0\rho^2\le\rho/4.
\end{aligned}
\]
The Banach fixed-point theorem gives existence and uniqueness in the closed ball.  Comparing $w$ with $0$ gives $\norm w_X\le\frac12\norm w_X+M\abs\theta N_0$, which is the first estimate in the branch bound \eqref{eq:branchbound}.  Comparing the fixed-point estimates at two parameters gives the second bound.  The choice of the density ball and the embedding estimate give $m^\theta\ge\underline m/2$.  Every strong solution with the same data conserves mass and lies in $z^0+X_M$, so the uniqueness statement covers every strong solution in the closed ball $\{w\in X_M:\norm w_X\le\rho\}$.
\end{proof}

\begin{corollary}[Smoothness and inverse estimate]\label{cor:branchsmooth}
Assume in addition that $\mathcal V$ is twice continuously Fr\'echet differentiable with second-derivative bound $N_2$.  Then the branch $z^\theta$ of Lemma~\ref{lem:branchcontraction} is continuously differentiable in $\theta$, and
\[
  \norm{(D_z\Gcal_\theta(z^\theta))^{-1}}_{Y_M\to X_M}\le2M .
\]
Moreover,
\begin{equation}\label{eq:parameterderivative}
  \frac{\dd z^\theta}{\dd\theta}
  =(D_z\Gcal_\theta(z^\theta))^{-1}(\mathcal V[m^\theta],0).
\end{equation}
\end{corollary}

\begin{proof}
Along the branch, the fixed-point map of Lemma~\ref{lem:branchcontraction} has derivative at most $1/2$ in operator norm, so
\[
  \norm{B^{-1}\bigl(D_z\Gcal_\theta(z^\theta)-B\bigr)}\le\frac12 .
\]
Since $B^{-1}D_z\Gcal_\theta(z^\theta)$ is an isomorphism, the Neumann series for $I-\bigl(I-B^{-1}D_z\Gcal_\theta(z^\theta)\bigr)$ gives
\[
  \norm{(D_z\Gcal_\theta(z^\theta))^{-1}}_{Y_M\to X_M}\le2M .
\]
The residual is continuously differentiable in $(\theta,z)$, and the implicit function theorem gives continuous differentiability of the branch and formula \eqref{eq:parameterderivative}.
\end{proof}

\begin{theorem}[Small-coupling branch]\label{thm:branch}
Let the reference solution, the local cost, and the kernel feedback satisfy the assumptions of Lemma~\ref{lem:kernelvariations}.  Let $N_{0,K},N_{1,K}$ be the constants defined by formulas \eqref{eq:kernelconstants}, and let $M$ be the inverse bound at $z^0$.  There exists $\Theta_K>0$ such that for every $\abs\theta<\Theta_K$, the general system \eqref{eq:general-system} with coupling $\theta\Ncal_K$ has a unique positive strong solution $z_K^\theta=z^0+w$ in the closed ball $\{w\in X_M:\norm w_X\le\rho\}$.  It satisfies
\begin{equation}\label{eq:branchboundK}
  \norm{z_K^\theta-z^0}_{W^{2,1}_r(Q_T)^2}\le2M\abs\theta N_{0,K}.
\end{equation}
If $\kappa(K),\kappa(\widetilde K)\le\overline\kappa$ for two kernels and $\abs\theta$ lies in the common contraction interval, then
\begin{equation}\label{eq:kernelerror}
  \norm{z_K^\theta-z_{\widetilde K}^\theta}_{W^{2,1}_r(Q_T)^2}
  \le2M\abs\theta\abs{Q_T}^{1/r}P_1A_0\kappa(K-\widetilde K).
\end{equation}
\end{theorem}

\begin{proof}
Lemma~\ref{lem:kernelvariations} gives the uniform bound and the Lipschitz bound for $\Ncal_K$ required by Lemma~\ref{lem:branchcontraction}.  Choosing $\Theta_K=\Theta(N_{0,K},N_{1,K})$ from the proof of that lemma gives the branch statements and estimate \eqref{eq:branchboundK}.  For the kernel error, compare the two fixed-point equations.  The difference of the feedback terms is bounded by $\abs\theta$ times bound \eqref{eq:kernelfeedbackerror}, and the contraction estimate absorbs the remainder, which gives estimate \eqref{eq:kernelerror}.
\end{proof}

\begin{remark}[Constant kernel]\label{rem:constantkernel}
For $K=I_k$ one has $\kappa(I_k)=L$ and $Z_{I_k}[m]=\Jcal[m]=\int_0^L\Phi(y,m,m_y)\dd y$, so the preceding results cover the finite-dimensional signal model.
\end{remark}

\begin{remark}[Three thresholds]\label{rem:thresholds}
The condition $q<1$ in Proposition~\ref{prop:smallcoupling} gives uniqueness in the whole positive strong class for small $\lambda$.  The condition $\abs\theta<\Theta_K$ in Theorem~\ref{thm:branch} is a local contraction condition near a fixed reference solution.  The stationary threshold $\lambda_{\mathrm{st}}$ in Section~\ref{sec:stationary} concerns multiplicity of normalized stationary densities.  These conditions refer to different solution classes and different questions.
\end{remark}

\subsection{Perturbations and finite-rank approximation}\label{subsec:perturbations}

Let $D_r=\{h\in W^{2-2/r}_r(0,L):h'(0)=h'(L)=0\}$.  Let $\delta m_0,\delta g\in D_r$ with $\int_0^L\delta m_0=0$.  Let $P^N_t$ be the Neumann heat semigroup generated by $\nu\p_{xx}$ and take the lifts
\[
  e=(e_u,e_m),\qquad
  e_u(t)=P^N_{T-t}\delta g,\qquad
  e_m(t)=P^N_t\delta m_0 .
\]
The trace-lifting estimate of Lemma~\ref{lem:tracelift} gives
\[
  \norm{e}_{W^{2,1}_r(Q_T)^2}\le C_{\mathrm{tr}}
  \bigl(\norm{\delta g}_{W^{2-2/r}_r(0,L)}+\norm{\delta m_0}_{W^{2-2/r}_r(0,L)}\bigr),
\]
and the spatial integral of $e_m$ vanishes.  Let $C_B$ be an operator-norm bound for $B$ from $W^{2,1}_{r,N}(Q_T)^2$ to $Y$, and let $d\in Y_M$ denote an external forcing.  A change $\delta\ell$ in the cost corresponds to $d=(\delta\ell,0)$.

\begin{corollary}[Data stability]\label{cor:data}
Let $\mathcal V$ satisfy the hypotheses of Lemma~\ref{lem:branchcontraction} with constants $N_0,N_1$, and let $\abs\theta<\Theta(N_0,N_1)$.  Assume
\begin{equation}\label{eq:databall}
\begin{aligned}
  &\norm{e}_{W^{2,1}_r(Q_T)^2}\le\rho/2,\\
  &M\Bigl(C_B\norm{e}_{W^{2,1}_r(Q_T)^2}
  +\frac{L_0}{2}\norm{e}_{W^{2,1}_r(Q_T)^2}^2\\
  &\qquad+\abs\theta N_0+\norm{d}_Y\Bigr)\le\rho/4.
\end{aligned}
\end{equation}
Then the equation $\Gcal_\theta(z)=d$ has a unique solution in
\[
  z=z^0+e+w,\qquad w\in X_M,\qquad \norm w_X\le\rho/2,
\]
and its density satisfies $m\ge\underline m/2$.  For two data sets satisfying these conditions at the same $\theta$,
\[
  \norm{z_1-z_2}_{W^{2,1}_r(Q_T)^2}
  \le(1+2MD_*)\norm{e_1-e_2}_{W^{2,1}_r(Q_T)^2}+2M\norm{d_1-d_2}_Y,
\]
where $D_*=C_B+L_0\rho+\abs\theta N_1$.  If, in addition, $\mathcal V$ is continuously Fr\'echet differentiable on a neighborhood of the density ball, then the solution depends continuously differentiably on the lift and the forcing in the interior of the admissible set defined by condition \eqref{eq:databall}.
\end{corollary}

\begin{proof}
On the ball of radius $\rho/2$ in $w$, consider the map
\[
  \mathcal T_{e,d}(w)=B^{-1}\bigl(d-\Gcal_\theta(z^0+e+w)+Bw\bigr).
\]
For $w_1,w_2$ in this ball, the quadratic remainder estimate \eqref{eq:remainder}, the Lipschitz bound for $\mathcal V$, and the contraction estimate $M(L_0\rho+\abs\theta N_1)\le1/2$ from the proof of Lemma~\ref{lem:branchcontraction} give
\[
  \norm{\mathcal T_{e,d}(w_1)-\mathcal T_{e,d}(w_2)}_X
  \le M(L_0\rho+\abs\theta N_1)\norm{w_1-w_2}_X
  \le\frac12\norm{w_1-w_2}_X.
\]
The remainder estimate \eqref{eq:remainder} and condition \eqref{eq:databall} bound the image of the origin by $\rho/4$.  Hence the map preserves the closed ball and is a contraction.

For two data sets, let $z_i=z^0+e_i+w_i$, $i=1,2$, and write $\norm{\cdot}_{\mathbb E}$ for the norm of $W^{2,1}_r(Q_T)^2$.  The difference of the fixed-point equations gives
\[
  w_1-w_2
  =B^{-1}(d_1-d_2)-B^{-1}\bigl[\Gcal_\theta(z_1)-\Gcal_\theta(z_2)-B(w_1-w_2)\bigr].
\]
Write the bracket as
\[
  \bigl[\Gcal_\theta(z_1)-\Gcal_\theta(z_2)-B(z_1-z_2)\bigr]+B(e_1-e_2).
\]
The quadratic and feedback terms give
\[
  \norm{\Gcal_\theta(z_1)-\Gcal_\theta(z_2)-B(z_1-z_2)}_Y
  \le\bigl(L_0\rho+\abs\theta N_1\bigr)\norm{z_1-z_2}_{\mathbb E},
\]
while $\norm{B(e_1-e_2)}_Y\le C_B\norm{e_1-e_2}_{\mathbb E}$.  The contraction estimate $M(L_0\rho+\abs\theta N_1)\le1/2$ and the inequality $\norm{z_1-z_2}_{\mathbb E}\le\norm{e_1-e_2}_{\mathbb E}+\norm{w_1-w_2}_X$ yield
\[
  \norm{w_1-w_2}_X
  \le2M\norm{d_1-d_2}_Y
  +2M D_*\norm{e_1-e_2}_{\mathbb E}.
\]
Adding the difference of the lifts gives the stated bound.

If $\mathcal V$ is continuously Fr\'echet differentiable on a neighborhood of the density ball, the fixed-point map depends continuously differentiably on $(e,d)$ and its derivative with respect to $w$ has norm at most $1/2$.  The implicit function theorem in the interior of the admissible set gives continuous differentiability of $w$, and hence of $z=z^0+e+w$.
\end{proof}

The calm matched data of Section~\ref{subsec:calm-variation} satisfy condition \eqref{eq:databall} with strict inequalities at zero perturbation.  Hence an open neighborhood of these data admits a local branch for coupling in the small-coupling range.  The calm-data corollary below addresses arbitrary fixed finite coupling by a different argument.

\begin{corollary}[Feedback stability]\label{cor:feedbackstability}
Let two feedback maps $\mathcal V,\widetilde{\mathcal V}$ satisfy the hypotheses of Lemma~\ref{lem:branchcontraction} on the same density ball, with common constants $N_0,N_1$ and the same threshold.  For fixed data, the corresponding branches satisfy
\[
  \norm{z^\theta-\widetilde z^\theta}_{W^{2,1}_r(Q_T)^2}
  \le2M\abs\theta\sup_{\norm{m-m^0}_{W^{2,1}_r(Q_T)}\le\rho}
  \norm{\mathcal V[m]-\widetilde{\mathcal V}[m]}_{L^r(Q_T)}.
\]
\end{corollary}

\begin{proof}
In the two fixed-point equations, one term is estimated by the common contraction constant $1/2$ and the other by the supremum of the feedback difference.  Moving the contraction term to the left-hand side gives the claim.
\end{proof}

A continuous kernel can be approximated by finite-rank kernels that preserve the integral-norm bound.  This construction does not require the $C^1_x$ kernel hypothesis of Section~\ref{subsec:general}; the local theory below uses only a continuous kernel.

\begin{corollary}[Finite-rank approximation]\label{cor:ranklimit}
Let $K$ be continuous.  Take a grid $0=x_1<\cdots<x_R=L$ with $R\ge2$, let $h_R=\max_i(x_{i+1}-x_i)$, and let $\eta_i$ be the piecewise linear hat functions of the grid.  Define
\[
\begin{gathered}
  K_R(x,y)=\sum_{i=1}^R\eta_i(x)K(x_i,y),\\
  \omega_x(K;h)=\sup_{\substack{\abs{x-\widetilde x}\le h\\y\in[0,L]}}
  \norm{K(x,y)-K(\widetilde x,y)}_{\mathrm{op}}.
\end{gathered}
\]
Then $K_R$ is a finite-rank integral kernel,
\[
  \kappa(K_R)\le\kappa(K),
  \qquad
  \kappa(K_R-K)\le L\omega_x(K;h_R).
\]
In the common parameter region of Theorem~\ref{thm:branch}, each $z_{K_R}^\theta$ can be constructed independently, and the kernel error estimate \eqref{eq:kernelerror} gives
\[
  \norm{z_{K_R}^\theta-z_K^\theta}_{W^{2,1}_r(Q_T)^2}
  \le2M\abs\theta\abs{Q_T}^{1/r}P_1A_0L\omega_x(K;h_R).
\]
If $h_R\to0$, then $z_{K_R}^\theta\to z_K^\theta$ in $W^{2,1}_r(Q_T)^2$, and the kernel functional converges in $C(\overline{Q_T};\R^k)$.
\end{corollary}

\begin{proof}
The hat functions are nonnegative and satisfy $\sum_i\eta_i=1$.  At every $x$, the kernel integral norm is bounded by the corresponding convex combination of the nodal integral norms, so $\kappa(K_R)\le\kappa(K)$.  When $\eta_i(x)>0$, one has $\abs{x-x_i}\le h_R$, hence
\[
  \norm{K_R-K}_{C([0,L]^2)}\le\omega_x(K;h_R).
\]
Integrating in $y$ gives the kernel error.  The image of the operator is contained in
\[
  \Bigl\{\sum_i\eta_i(x)c_i:\ c_i\in\R^k\Bigr\},
\]
whose dimension is at most $kR$, so the kernel has finite rank.  The strong-solution error follows from estimate \eqref{eq:kernelerror}.  Finally,
\[
\begin{aligned}
  &\norm{Z_{K_R}[m_{K_R}^\theta]-Z_K[m_K^\theta]}_{C(\overline{Q_T})}\\
  &\qquad\le\overline\kappa A_1C_{\mathrm{emb}}\norm{m_{K_R}^\theta-m_K^\theta}_{W^{2,1}_r(Q_T)}
  +A_0\kappa(K_R-K),
\end{aligned}
\]
so the kernel functional is also recovered in the limit.
\end{proof}
\section{Stationary equilibria and multiplicity}\label{sec:stationary}

This section proves Theorem~\ref{thm:main-stationary}.  We reduce the stationary system to a frozen elliptic problem, study the alarm response, and derive the critical coupling and stationary multiplicity.  A direct estimate of the negative part of the value-function gradient gives the lower bound for the critical coupling.  The final subsection proves local uniqueness of the calm solution for its matched data at every finite coupling.

\subsection{The stationary system and the frozen problem}\label{subsec:stationary-frozen}

We take constant friction $\gamma(t)=\gamma_0>0$, linear depth cost $\ell(x)=\kappa x$ with $\kappa>0$, exponential weight $w(x)=e^{-x/d}$ with $d>0$, and linear congestion $f(x,z)=\alpha z$ with $\alpha>0$.  We first normalize the total mass by $\int_0^L r(x)\dd x=1$.  A positive normalized stationary triple $(v,r,\varrho)$ solves
\begin{equation}\label{eq:stationarysystem}
\begin{cases}
  \varrho-\nu v''+\dfrac{(v')^2}{2\gamma_0}
  =\kappa x+\alpha r+\lambda w\Ical_\sigma[r],\\[1mm]
  -\nu r''-\gamma_0^{-1}(rv')'=0,\\[1mm]
  v'(0)=v'(L)=r'(0)=r'(L)=0,\qquad r>0,\qquad
  \displaystyle\int_0^Lr\dd x=1.
\end{cases}
\end{equation}
The additive constant of the value function is fixed by the normalization $v=-\gamma_0\nu\log r$ below.

Integrating the stationary Fokker--Planck equation gives $\nu r'+\gamma_0^{-1}rv'=C$.  The Neumann conditions at $x=0$ make $C=0$, so
\[
  v'=-\gamma_0\nu\frac{r'}r,
  \qquad
  v=-\gamma_0\nu\log r,
\]
where the additive constant is fixed as indicated.  Writing $\psi=\sqrt r$ gives $r'=2\psi\psi'$ and $r''=2(\psi')^2+2\psi\psi''$, hence
\[
  -\nu v''+\frac{(v')^2}{2\gamma_0}
  =\frac{2\gamma_0\nu^2\psi''}{\psi}.
\]
For $a\ge0$, define the frozen problem
\begin{equation}\label{eq:stationaryfrozen}
\begin{gathered}
  -2\gamma_0\nu^2\psi_a''+(\kappa x+aw)\psi_a+\alpha\psi_a^3=\varrho_a\psi_a,\\
  \psi_a'(0)=\psi_a'(L)=0,
  \qquad
  \int_0^L\psi_a^2\dd x=1.
\end{gathered}
\end{equation}
Set $r_a=\psi_a^2$, $v_a=-\gamma_0\nu\log r_a$, and $R(a)=\Ical_\sigma[r_a]$.  Substituting $\psi_a$ into the stationary Hamilton--Jacobi equation shows that system \eqref{eq:stationarysystem} is equivalent to the scalar self-consistency relation
\[
  a=\lambda R(a).
\]
Every stationary triple $(v,r,\varrho)$ generates matched finite-horizon data $m_0=r$, $g=v$, with $u(t,x)=v(x)+\varrho(T-t)$ and $m(t,x)=r(x)$.

\begin{proposition}[Frozen stationary density]\label{prop:stationarybase}
For every $a\ge0$, the frozen problem \eqref{eq:stationaryfrozen} has a unique positive normalized solution $(\psi_a,\varrho_a)$.  Fix $0<\beta<1$ and let $C_N^{2+\beta}([0,L])=\{h\in C^{2+\beta}([0,L]):h'(0)=h'(L)=0\}$.  On every bounded parameter interval, the map $a\mapsto(\psi_a,v_a,\varrho_a)$ is smooth with values in $C_N^{2+\beta}([0,L])^2\times\R$.  The response satisfies $R\in C^2([0,\infty))$.  For $a=0$, the density $r_0$ is strictly decreasing on $(0,L)$, and $\Ical_\sigma[r_0]=0$ for every $\sigma>0$.
\end{proposition}

\begin{proof}
Minimize the energy
\[
  \mathcal E_a(\psi)=\int_0^L
  \Bigl(2\gamma_0\nu^2\abs{\psi'}^2+(\kappa x+aw)\psi^2+\frac\alpha2\psi^4\Bigr)\dd x
\]
on the mass constraint $\int_0^L\psi^2\dd x=1$.  Since the potential is bounded, a minimizing sequence is bounded in $H^1(0,L)$.  A weakly convergent subsequence converges in $C([0,L])$ by the one-dimensional compact embedding.  The mass constraint is preserved, the potential term converges, and the derivative term is lower semicontinuous, so a minimizer exists.  Replacing it by its absolute value preserves minimality, so we may take $\psi\ge0$.  The derivative of the constraint is nonzero, and the Lagrange multiplier rule gives the weak Euler--Lagrange equation.  One-dimensional regularity and the natural boundary conditions give equation \eqref{eq:stationaryfrozen}.

If $\psi$ vanishes at a point of the closed interval, nonnegativity or the Neumann condition gives $\psi'=0$ at that point.  Uniqueness for the initial-value problem of the second-order ODE then gives $\psi\equiv0$, which contradicts the mass constraint.  Hence $\min\psi>0$.

In terms of $m=\psi^2$,
\[
  \mathcal E_a(\sqrt m)=\frac{\gamma_0\nu^2}{2}\int_0^L\frac{\abs{m'}^2}{m}\dd x
  +\int_0^L(\kappa x+aw)m\dd x+\frac\alpha2\int_0^Lm^2\dd x .
\]
The map $(m,p)\mapsto p^2/m$ is convex on $m>0$, and the last term is strictly convex.  Every nonnegative minimizer is strictly positive by the preceding ODE argument.  Every positive normalized solution has zero first variation under the mass constraint, hence is a minimizer.  Strict convexity on the positive density class therefore gives uniqueness of the positive normalized solution.

Let
\[
  \mathcal H_a=-2\gamma_0\nu^2\p_{xx}+\kappa x+aw+3\alpha\psi_a^2-\varrho_a.
\]
The frozen equation gives, for $h\in H^1(0,L)$,
\[
  \langle \mathcal H_ah,h\rangle
  =2\gamma_0\nu^2\int_0^L\psi_a^2\abs{(h/\psi_a)'}^2\dd x
  +2\alpha\int_0^L\psi_a^2h^2\dd x .
\]
Hence the Neumann realization of $\mathcal H_a$ is strictly positive and invertible.  On $C_N^{2+\beta}([0,L])\times\R$ with values in $C^\beta([0,L])\times\R$, the derivative of the equation and the normalization is
\[
  (h,s)\mapsto\bigl(\mathcal H_ah-s\psi_a,\;2\textstyle\int\psi_ah\bigr).
\]
The first equation is solved with $\mathcal H_a^{-1}$.  The normalization then determines $s$, because $\int\psi_a\mathcal H_a^{-1}\psi_a>0$.  Hence this derivative is invertible.  The implicit function theorem gives the stated smooth dependence of $(\psi_a,\varrho_a)$ and of $v_a=-\gamma_0\nu\log(\psi_a^2)$.  Since $\phi_\sigma\in C^2(\R)$, the superposition and integration define a $C^2$ map on $C^1([0,L])$, and therefore $R\in C^2([0,\infty))$.

For $a=0$, set $z=\psi_0'$.  Differentiating equation \eqref{eq:stationaryfrozen} gives
\[
  \mathcal H_0z=-\kappa\psi_0,
  \qquad
  z(0)=z(L)=0.
\]
Testing with $z_+$ and using the positive quadratic form gives $z_+=0$, hence $z\le0$.  At an interior zero of $z$, the left-hand side of the differentiated equation is nonnegative while the right-hand side is strictly negative, a contradiction.  Therefore $z<0$ on $(0,L)$, and $r_0'=2\psi_0\psi_0'<0$ on $(0,L)$.  Hence $\Ical_\sigma[r_0]=0$ for every $\sigma>0$.
\end{proof}

We record the scaling from a general mass.

\begin{remark}[General mass]\label{rem:massscaling}
For total mass $M_0>0$, write $r=M_0\hat r$ with $\int_0^L\hat r=1$.  The scaling identity $\phi_\sigma(M_0p)=M_0\phi_{\sigma/M_0}(p)$ gives
\[
  \Ical_\sigma[r]=M_0\Ical_{\sigma/M_0}[\hat r].
\]
Hence the stationary problem with mass $M_0$ reduces to the normalized problem with parameters
\[
  (M_0\alpha,\;M_0\lambda,\;\sigma/M_0).
\]
\end{remark}

\subsection{Response estimates and stationary multiplicity}\label{subsec:stationary-multiplicity}

Set
\[
  a_{\mathrm{lo}}=\kappa d,
  \qquad
  a_{\mathrm{hi}}=\kappa d\,e^{L/d},
  \qquad
  \overline w=\frac1L\int_0^Lw(x)\dd x .
\]
We first record the zero interval, the positive interval, and the growth bound for $R$.

\begin{proposition}[Response estimates]\label{lem:stationaryresponse}
The response $R(a)=\Ical_\sigma[r_a]$ belongs to $C^2([0,\infty))$ and satisfies
\begin{equation}\label{eq:stationaryresponsebounds}
\begin{aligned}
  R(a)&=0 &&(0\le a\le a_{\mathrm{lo}}),\\
  R(a)&>0 &&(a\ge a_{\mathrm{hi}}),\\
  R(a)&\le
  \left[\frac{2}{\gamma_0\nu^2}
  \Bigl(\frac{\kappa L}{2}+a(\overline w-w(L))\Bigr)\right]^{1/2}
  &&(a\ge0).
\end{aligned}
\end{equation}
\end{proposition}

\begin{proof}
The spatial derivative $z=\psi_a'$ satisfies
\[
  \mathcal H_az=-(\kappa+aw')\psi_a,
  \qquad
  z(0)=z(L)=0.
\]
The positive quadratic form of Proposition~\ref{prop:stationarybase} applies to Dirichlet-zero functions.  If $0\le a\le a_{\mathrm{lo}}$, then $\kappa+aw'\ge0$, because $w'(x)=-e^{-x/d}/d\ge-1/d$.  Testing with $z_+$ gives $z_+\le0$, hence $z\le0$ and $R(a)=0$.  If $a\ge a_{\mathrm{hi}}$, then $\kappa+aw'\le0$, with strict negativity in $(0,L)$.  Testing with the negative part and applying the strong maximum principle gives $z>0$ in $(0,L)$, hence $R(a)>0$.

Comparing the minimizer with the constant density $1/L$, and using $x\ge0$, $w\ge w(L)$, and $\int_0^Lr_a^2\dd x\ge1/L$, gives
\[
  2\gamma_0\nu^2\int_0^L\abs{\psi_a'}^2\dd x
  \le\frac{\kappa L}{2}+a(\overline w-w(L)).
\]
On the other hand,
\[
  R(a)\le\int_0^L\abs{r_a'}\dd x
  \le2\norm{\psi_a}_{L^2}\norm{\psi_a'}_{L^2}
  =2\norm{\psi_a'}_{L^2}.
\]
This proves estimate \eqref{eq:stationaryresponsebounds}.
\end{proof}

We now relate roots of the scalar equation to stationary densities.  A positive normalized stationary triple $(v,r,\varrho)$ gives $v=-\gamma_0\nu\log r$ and $\psi=\sqrt r$ solving equation \eqref{eq:stationaryfrozen} with $a=\lambda R(a)$, as shown in Section~\ref{subsec:stationary-frozen}.  Conversely, every root $a\ge0$ of $a=\lambda R(a)$ gives the stationary triple $(v_a,r_a,\varrho_a)$.  The root $a=0$ gives the calm density $r_0$ for every $\lambda\ge0$, because $R(0)=0$.  Distinct roots give distinct densities.  Indeed, if $r_a=r_b$, then subtracting the two frozen equations and using $\psi_a=\psi_b>0$ gives $(a-b)w=\varrho_a-\varrho_b$, which is impossible for $a\ne b$ because $w$ is not constant.

\begin{theorem}[Stationary multiplicity]\label{thm:stationarymultiplicity}
Define
\begin{equation}\label{eq:stationarycritical}
  \lambda_{\mathrm{st}}
  =\min_{\{a>0:\,R(a)>0\}}\frac{a}{R(a)} .
\end{equation}
The minimum exists and satisfies $0<\lambda_{\mathrm{st}}<\infty$.  For every $\lambda\ge0$, the stationary system \eqref{eq:stationarysystem} has the calm solution $(v_0,r_0,\varrho_0)$.  If $0\le\lambda<\lambda_{\mathrm{st}}$, then $r_0$ is the unique positive normalized stationary density.  If $\lambda=\lambda_{\mathrm{st}}$, then at least one activated stationary density exists.  If $\lambda>\lambda_{\mathrm{st}}$, then at least two distinct activated stationary densities coexist with the calm density.
\end{theorem}

\begin{proof}
Let $\mathcal A=\{a>0:R(a)>0\}$ and define $\Lambda(a)=a/R(a)$ on this open set.  The response bounds \eqref{eq:stationaryresponsebounds} show that $\mathcal A$ is nonempty and contained in $(a_{\mathrm{lo}},\infty)$.  If $a_j\in\mathcal A$ tends to a finite boundary point $b$, then $b\ge a_{\mathrm{lo}}>0$, $R(a_j)\to R(b)=0$, and $\Lambda(a_j)\to\infty$.  As $a\to\infty$, the square-root upper bound for $R$ gives $\Lambda(a)\to\infty$.  Hence every nonempty finite sublevel set of $\Lambda$ is compact and contained in $\mathcal A$.  Continuity then gives a positive global minimum at some $a_c\in\mathcal A$.

Let $(b,c)$ be the connected component of $\mathcal A$ containing $a_c$, with $c=\infty$ allowed.  The function $\Lambda$ tends to infinity at both ends.  For every $\lambda>\Lambda(a_c)$, the intermediate value theorem gives $a_-<a_c<a_+$ with $\Lambda(a_-)=\Lambda(a_+)=\lambda$.  At the critical value there is at least the root $a_c$, and below it there is no positive root.  The critical point $a_c$ is activated because $a_c\in\mathcal A$, that is, $R(a_c)>0$.  The root correspondence proved above converts roots into stationary densities and shows that distinct roots give distinct densities.  This gives the stated coexistence.
\end{proof}

\begin{figure}[htbp]
  \centering
\begin{tikzpicture}
\begin{axis}[
  width=0.82\linewidth, height=0.50\linewidth,
  xmin=0, xmax=80,
  ymin=0, ymax=53.7467,
  xlabel={$a$}, ylabel={$a/R(a)$},
  legend cell align=left,
  legend style={at={(0.5,-0.30)}, anchor=north, legend columns=3, draw=none, fill=none, font=\small, /tikz/every even column/.append style={column sep=1.0em}},
  grid=major, tick label style={font=\small},
  label style={font=\small},
]
\addplot[thick,blue] coordinates {(5.0000,98.942371) (5.2500,89.560067) (5.5000,81.826087) (5.7500,75.373783) (6.0000,69.933054) (6.2500,65.301446) (6.5000,61.324828) (6.7500,57.884207) (7.0000,54.886543) (7.2500,52.258243) (7.5000,49.940481) (7.7500,47.885776) (8.0000,46.055462) (8.2500,44.417790) (8.5000,42.946493) (8.7500,41.619685) (9.0000,40.419009) (9.2500,39.328972) (9.5000,38.336424) (9.7500,37.430146) (10.0000,36.600511) (10.2500,35.839225) (10.5000,35.139106) (10.7500,34.493913) (11.0000,33.898196) (11.2500,33.347179) (11.5000,32.836665) (11.7500,32.362948) (12.0000,31.922749) (12.2500,31.513155) (12.5000,31.131572) (12.7500,30.775683) (13.0000,30.443414) (13.2500,30.132902) (13.5000,29.842469) (13.7500,29.570602) (14.0000,29.315935) (14.2500,29.077227) (14.5000,28.853353) (14.7500,28.643288) (15.0000,28.446099) (15.2500,28.260932) (15.5000,28.087008) (15.7500,27.923610) (16.0000,27.770082) (16.2500,27.625821) (16.5000,27.490270) (16.7500,27.362916) (17.0000,27.243286) (17.2500,27.130940) (17.5000,27.025474) (17.7500,26.926511) (18.0000,26.833700) (18.2500,26.746718) (18.5000,26.665261) (18.7500,26.589047) (19.0000,26.517814) (19.2500,26.451316) (19.5000,26.389322) (19.7500,26.331618) (20.0000,26.278003) (20.2500,26.228287) (20.5000,26.182293) (20.7500,26.139854) (21.0000,26.100813) (21.2500,26.065024) (21.5000,26.032347) (21.7500,26.002651) (22.0000,25.975812) (22.2500,25.951713) (22.5000,25.930245) (22.7500,25.911303) (23.0000,25.894787) (23.2500,25.880605) (23.5000,25.868667) (23.7500,25.858890) (24.0000,25.851193) (24.2500,25.845501) (24.5000,25.841741) (24.7500,25.839845) (25.0000,25.839748) (25.2500,25.841387) (25.5000,25.844704) (25.7500,25.849641) (26.0000,25.856145) (26.2500,25.864164) (26.5000,25.873649) (26.7500,25.884554) (27.0000,25.896834) (27.2500,25.910444) (27.5000,25.925346) (27.7500,25.941498) (28.0000,25.958864) (28.2500,25.977408) (28.5000,25.997094) (28.7500,26.017889) (29.0000,26.039762) (29.2500,26.062682) (29.5000,26.086620) (29.7500,26.111546) (30.0000,26.137435) (30.2500,26.164260) (30.5000,26.191995) (30.7500,26.220617) (31.0000,26.250102) (31.2500,26.280428) (31.5000,26.311572) (31.7500,26.343515) (32.0000,26.376236) (32.2500,26.409714) (32.5000,26.443933) (32.7500,26.478873) (33.0000,26.514517) (33.2500,26.550847) (33.5000,26.587849) (33.7500,26.625505) (34.0000,26.663800) (34.2500,26.702720) (34.5000,26.742250) (34.7500,26.782377) (35.0000,26.823086) (35.2500,26.864365) (35.5000,26.906202) (35.7500,26.948583) (36.0000,26.991497) (36.2500,27.034932) (36.5000,27.078878) (36.7500,27.123322) (37.0000,27.168256) (37.2500,27.213668) (37.5000,27.259549) (37.7500,27.305888) (38.0000,27.352677) (38.2500,27.399906) (38.5000,27.447567) (38.7500,27.495650) (39.0000,27.544147) (39.2500,27.593051) (39.5000,27.642352) (39.7500,27.692044) (40.0000,27.742119) (40.2500,27.792568) (40.5000,27.843386) (40.7500,27.894566) (41.0000,27.946099) (41.2500,27.997980) (41.5000,28.050202) (41.7500,28.102759) (42.0000,28.155645) (42.2500,28.208853) (42.5000,28.262377) (42.7500,28.316213) (43.0000,28.370354) (43.2500,28.424794) (43.5000,28.479529) (43.7500,28.534553) (44.0000,28.589861) (44.2500,28.645449) (44.5000,28.701310) (44.7500,28.757441) (45.0000,28.813836) (45.2500,28.870492) (45.5000,28.927403) (45.7500,28.984565) (46.0000,29.041974) (46.2500,29.099626) (46.5000,29.157516) (46.7500,29.215642) (47.0000,29.273997) (47.2500,29.332580) (47.5000,29.391385) (47.7500,29.450410) (48.0000,29.509650) (48.2500,29.569103) (48.5000,29.628764) (48.7500,29.688630) (49.0000,29.748698) (49.2500,29.808965) (49.5000,29.869427) (49.7500,29.930081) (50.0000,29.990924) (50.2500,30.051953) (50.5000,30.113165) (50.7500,30.174557) (51.0000,30.236126) (51.2500,30.297870) (51.5000,30.359785) (51.7500,30.421869) (52.0000,30.484119) (52.2500,30.546533) (52.5000,30.609108) (52.7500,30.671841) (53.0000,30.734730) (53.2500,30.797773) (53.5000,30.860966) (53.7500,30.924309) (54.0000,30.987798) (54.2500,31.051431) (54.5000,31.115206) (54.7500,31.179121) (55.0000,31.243173) (55.2500,31.307360) (55.5000,31.371681) (55.7500,31.436133) (56.0000,31.500715) (56.2500,31.565423) (56.5000,31.630257) (56.7500,31.695214) (57.0000,31.760293) (57.2500,31.825491) (57.5000,31.890807) (57.7500,31.956238) (58.0000,32.021784) (58.2500,32.087442) (58.5000,32.153211) (58.7500,32.219089) (59.0000,32.285074) (59.2500,32.351165) (59.5000,32.417360) (59.7500,32.483657) (60.0000,32.550055) (60.2500,32.616552) (60.5000,32.683147) (60.7500,32.749839) (61.0000,32.816625) (61.2500,32.883504) (61.5000,32.950476) (61.7500,33.017537) (62.0000,33.084688) (62.2500,33.151927) (62.5000,33.219252) (62.7500,33.286662) (63.0000,33.354156) (63.2500,33.421732) (63.5000,33.489390) (63.7500,33.557127) (64.0000,33.624943) (64.2500,33.692836) (64.5000,33.760805) (64.7500,33.828850) (65.0000,33.896968) (65.2500,33.965160) (65.5000,34.033422) (65.7500,34.101755) (66.0000,34.170158) (66.2500,34.238628) (66.5000,34.307166) (66.7500,34.375770) (67.0000,34.444439) (67.2500,34.513172) (67.5000,34.581968) (67.7500,34.650826) (68.0000,34.719745) (68.2500,34.788724) (68.5000,34.857762) (68.7500,34.926858) (69.0000,34.996011) (69.2500,35.065221) (69.5000,35.134486) (69.7500,35.203805) (70.0000,35.273178) (70.2500,35.342603) (70.5000,35.412080) (70.7500,35.481608) (71.0000,35.551186) (71.2500,35.620814) (71.5000,35.690490) (71.7500,35.760213) (72.0000,35.829983) (72.2500,35.899799) (72.5000,35.969661) (72.7500,36.039566) (73.0000,36.109516) (73.2500,36.179508) (73.5000,36.249543) (73.7500,36.319619) (74.0000,36.389736) (74.2500,36.459893) (74.5000,36.530089) (74.7500,36.600323) (75.0000,36.670596) (75.2500,36.740906) (75.5000,36.811252) (75.7500,36.881635) (76.0000,36.952052) (76.2500,37.022504) (76.5000,37.092991) (76.7500,37.163510) (77.0000,37.234062) (77.2500,37.304647) (77.5000,37.375262) (77.7500,37.445909) (78.0000,37.516586) (78.2500,37.587293) (78.5000,37.658029) (78.7500,37.728793) (79.0000,37.799585) (79.2500,37.870405) (79.5000,37.941252) (79.7500,38.012125) (80.0000,38.083024)};
\addlegendentry{$a/R(a)$}
\addplot[only marks,mark=*,mark size=2pt,red] coordinates {(25.0000,25.839748)};
\addlegendentry{numerical minimum}
\addplot[dashed,thick,black] coordinates {(0,33.591673) (80,33.591673)};
\addlegendentry{$\lambda=33.5917$}
\end{axis}
\end{tikzpicture}
  \caption{Numerical graph of $a/R(a)$ on the region $R(a)>10^{-8}$ with vertical range truncated; the red dot marks the sampled minimum and the dashed line is the level $\lambda=33.59167$.}
  \label{fig:response}
\end{figure}
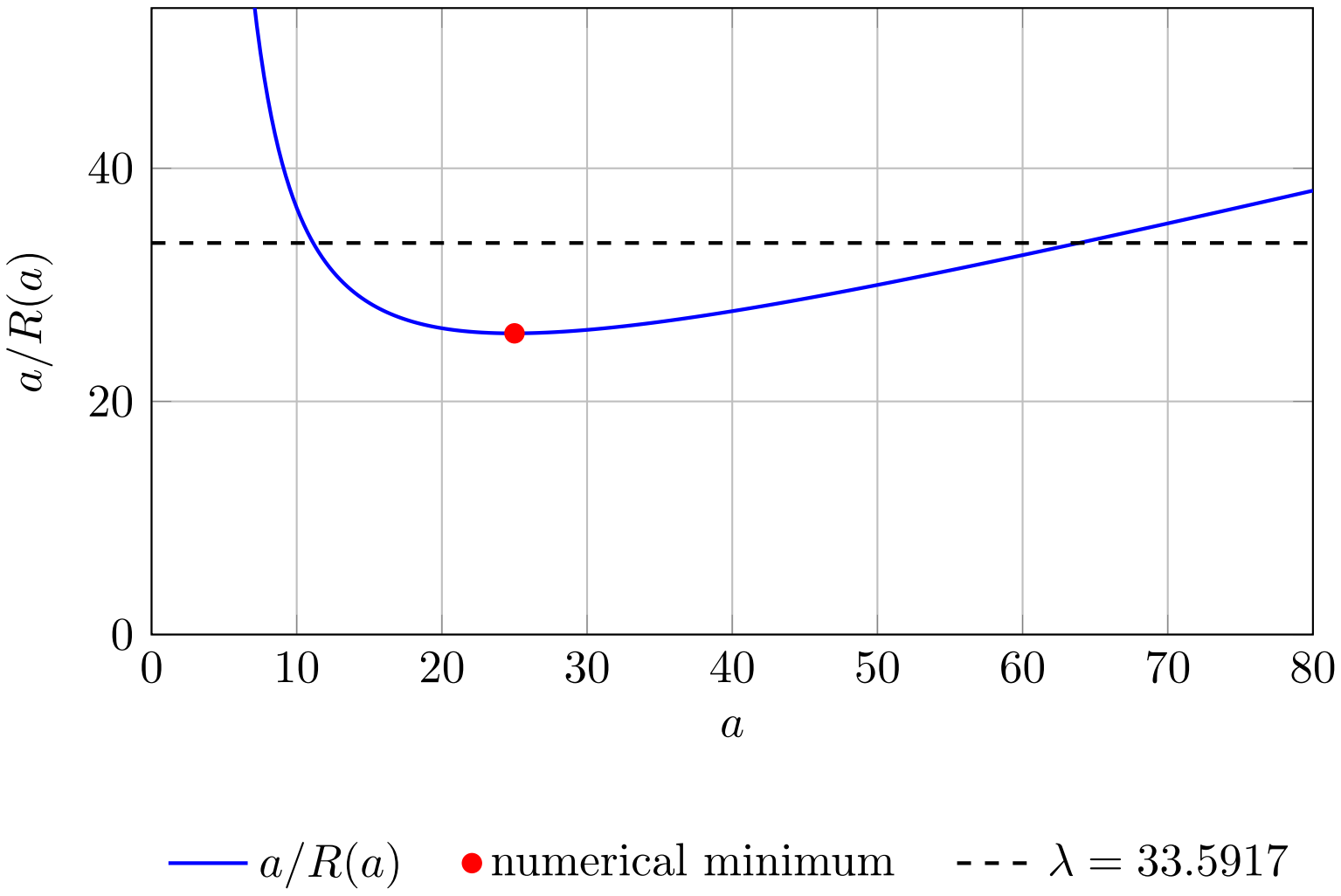

Figures~\ref{fig:density} and \ref{fig:response} give a numerical illustration for the fixed parameter set
\[
  L=\nu=\gamma_0=\alpha=\kappa=1,\qquad d=0.25,\qquad \sigma=0.5.
\]

\begin{figure}[htbp]
  \centering
\begin{tikzpicture}
\begin{axis}[
  width=0.82\linewidth, height=0.50\linewidth,
  xmin=0, xmax=1,
  xlabel={$x$}, ylabel={$r_a(x)$},
  legend cell align=left,
  legend style={at={(0.5,-0.30)}, anchor=north, legend columns=3, draw=none, fill=none, font=\small, /tikz/every even column/.append style={column sep=1.0em}},
  grid=major, tick label style={font=\small},
  label style={font=\small},
]
\addplot[thick,black] coordinates {(0.00000,1.038155) (0.00750,1.038142) (0.01500,1.038103) (0.02250,1.038037) (0.03000,1.037946) (0.03750,1.037830) (0.04500,1.037689) (0.05250,1.037525) (0.06000,1.037336) (0.06750,1.037124) (0.07500,1.036890) (0.08250,1.036633) (0.09000,1.036354) (0.09750,1.036053) (0.10500,1.035732) (0.11250,1.035389) (0.12000,1.035027) (0.12750,1.034645) (0.13500,1.034243) (0.14250,1.033822) (0.15000,1.033383) (0.15750,1.032926) (0.16500,1.032451) (0.17250,1.031958) (0.18000,1.031449) (0.18750,1.030924) (0.19500,1.030382) (0.20250,1.029825) (0.21000,1.029253) (0.21750,1.028666) (0.22500,1.028065) (0.23250,1.027449) (0.24000,1.026821) (0.24750,1.026179) (0.25500,1.025524) (0.26250,1.024858) (0.27000,1.024179) (0.27750,1.023489) (0.28500,1.022788) (0.29250,1.022077) (0.30000,1.021355) (0.30750,1.020623) (0.31500,1.019882) (0.32250,1.019132) (0.33000,1.018374) (0.33750,1.017607) (0.34500,1.016832) (0.35250,1.016050) (0.36000,1.015261) (0.36750,1.014466) (0.37500,1.013664) (0.38250,1.012856) (0.39000,1.012043) (0.39750,1.011225) (0.40500,1.010402) (0.41250,1.009575) (0.42000,1.008744) (0.42750,1.007909) (0.43500,1.007071) (0.44250,1.006231) (0.45000,1.005388) (0.45750,1.004544) (0.46500,1.003697) (0.47250,1.002850) (0.48000,1.002001) (0.48750,1.001153) (0.49500,1.000304) (0.50250,0.999455) (0.51000,0.998607) (0.51750,0.997760) (0.52500,0.996915) (0.53250,0.996071) (0.54000,0.995229) (0.54750,0.994390) (0.55500,0.993554) (0.56250,0.992721) (0.57000,0.991892) (0.57750,0.991066) (0.58500,0.990245) (0.59250,0.989429) (0.60000,0.988618) (0.60750,0.987812) (0.61500,0.987012) (0.62250,0.986219) (0.63000,0.985432) (0.63750,0.984651) (0.64500,0.983878) (0.65250,0.983113) (0.66000,0.982355) (0.66750,0.981606) (0.67500,0.980866) (0.68250,0.980135) (0.69000,0.979413) (0.69750,0.978701) (0.70500,0.977999) (0.71250,0.977307) (0.72000,0.976627) (0.72750,0.975957) (0.73500,0.975300) (0.74250,0.974654) (0.75000,0.974020) (0.75750,0.973399) (0.76500,0.972792) (0.77250,0.972197) (0.78000,0.971617) (0.78750,0.971050) (0.79500,0.970498) (0.80250,0.969961) (0.81000,0.969438) (0.81750,0.968932) (0.82500,0.968441) (0.83250,0.967967) (0.84000,0.967509) (0.84750,0.967069) (0.85500,0.966646) (0.86250,0.966240) (0.87000,0.965853) (0.87750,0.965484) (0.88500,0.965134) (0.89250,0.964803) (0.90000,0.964492) (0.90750,0.964201) (0.91500,0.963931) (0.92250,0.963681) (0.93000,0.963452) (0.93750,0.963245) (0.94500,0.963059) (0.95250,0.962897) (0.96000,0.962756) (0.96750,0.962639) (0.97500,0.962545) (0.98250,0.962476) (0.99000,0.962430) (0.99750,0.962409) (1.00000,0.962408)};
\addlegendentry{$a=0$}
\addplot[thick,dashed,blue] coordinates {(0.00000,0.906091) (0.00750,0.906152) (0.01500,0.906332) (0.02250,0.906626) (0.03000,0.907028) (0.03750,0.907533) (0.04500,0.908136) (0.05250,0.908834) (0.06000,0.909620) (0.06750,0.910491) (0.07500,0.911443) (0.08250,0.912472) (0.09000,0.913573) (0.09750,0.914744) (0.10500,0.915979) (0.11250,0.917277) (0.12000,0.918634) (0.12750,0.920045) (0.13500,0.921509) (0.14250,0.923022) (0.15000,0.924581) (0.15750,0.926183) (0.16500,0.927825) (0.17250,0.929506) (0.18000,0.931221) (0.18750,0.932970) (0.19500,0.934748) (0.20250,0.936555) (0.21000,0.938387) (0.21750,0.940243) (0.22500,0.942120) (0.23250,0.944016) (0.24000,0.945930) (0.24750,0.947859) (0.25500,0.949802) (0.26250,0.951757) (0.27000,0.953721) (0.27750,0.955694) (0.28500,0.957674) (0.29250,0.959658) (0.30000,0.961647) (0.30750,0.963637) (0.31500,0.965629) (0.32250,0.967619) (0.33000,0.969608) (0.33750,0.971593) (0.34500,0.973574) (0.35250,0.975550) (0.36000,0.977518) (0.36750,0.979479) (0.37500,0.981431) (0.38250,0.983373) (0.39000,0.985304) (0.39750,0.987223) (0.40500,0.989129) (0.41250,0.991021) (0.42000,0.992899) (0.42750,0.994762) (0.43500,0.996608) (0.44250,0.998438) (0.45000,1.000250) (0.45750,1.002044) (0.46500,1.003819) (0.47250,1.005574) (0.48000,1.007310) (0.48750,1.009024) (0.49500,1.010718) (0.50250,1.012389) (0.51000,1.014039) (0.51750,1.015666) (0.52500,1.017270) (0.53250,1.018850) (0.54000,1.020406) (0.54750,1.021939) (0.55500,1.023446) (0.56250,1.024929) (0.57000,1.026386) (0.57750,1.027818) (0.58500,1.029225) (0.59250,1.030605) (0.60000,1.031959) (0.60750,1.033287) (0.61500,1.034588) (0.62250,1.035862) (0.63000,1.037110) (0.63750,1.038330) (0.64500,1.039523) (0.65250,1.040690) (0.66000,1.041828) (0.66750,1.042940) (0.67500,1.044024) (0.68250,1.045080) (0.69000,1.046110) (0.69750,1.047111) (0.70500,1.048085) (0.71250,1.049032) (0.72000,1.049952) (0.72750,1.050844) (0.73500,1.051708) (0.74250,1.052546) (0.75000,1.053356) (0.75750,1.054139) (0.76500,1.054895) (0.77250,1.055624) (0.78000,1.056327) (0.78750,1.057003) (0.79500,1.057653) (0.80250,1.058276) (0.81000,1.058873) (0.81750,1.059444) (0.82500,1.059989) (0.83250,1.060509) (0.84000,1.061003) (0.84750,1.061472) (0.85500,1.061916) (0.86250,1.062335) (0.87000,1.062729) (0.87750,1.063099) (0.88500,1.063445) (0.89250,1.063768) (0.90000,1.064066) (0.90750,1.064341) (0.91500,1.064593) (0.92250,1.064823) (0.93000,1.065029) (0.93750,1.065213) (0.94500,1.065376) (0.95250,1.065516) (0.96000,1.065635) (0.96750,1.065733) (0.97500,1.065810) (0.98250,1.065867) (0.99000,1.065903) (0.99750,1.065920) (1.00000,1.065921)};
\addlegendentry{$a=4$}
\addplot[thick,dotted,red] coordinates {(0.00000,0.787054) (0.00750,0.787173) (0.01500,0.787521) (0.02250,0.788090) (0.03000,0.788870) (0.03750,0.789853) (0.04500,0.791029) (0.05250,0.792392) (0.06000,0.793932) (0.06750,0.795643) (0.07500,0.797517) (0.08250,0.799548) (0.09000,0.801728) (0.09750,0.804052) (0.10500,0.806513) (0.11250,0.809106) (0.12000,0.811823) (0.12750,0.814660) (0.13500,0.817612) (0.14250,0.820672) (0.15000,0.823837) (0.15750,0.827100) (0.16500,0.830458) (0.17250,0.833904) (0.18000,0.837436) (0.18750,0.841048) (0.19500,0.844737) (0.20250,0.848497) (0.21000,0.852326) (0.21750,0.856218) (0.22500,0.860170) (0.23250,0.864179) (0.24000,0.868240) (0.24750,0.872350) (0.25500,0.876506) (0.26250,0.880703) (0.27000,0.884940) (0.27750,0.889212) (0.28500,0.893516) (0.29250,0.897849) (0.30000,0.902209) (0.30750,0.906591) (0.31500,0.910994) (0.32250,0.915414) (0.33000,0.919849) (0.33750,0.924295) (0.34500,0.928751) (0.35250,0.933213) (0.36000,0.937680) (0.36750,0.942148) (0.37500,0.946615) (0.38250,0.951079) (0.39000,0.955537) (0.39750,0.959987) (0.40500,0.964428) (0.41250,0.968856) (0.42000,0.973270) (0.42750,0.977668) (0.43500,0.982048) (0.44250,0.986407) (0.45000,0.990743) (0.45750,0.995056) (0.46500,0.999343) (0.47250,1.003602) (0.48000,1.007832) (0.48750,1.012030) (0.49500,1.016196) (0.50250,1.020328) (0.51000,1.024423) (0.51750,1.028481) (0.52500,1.032500) (0.53250,1.036479) (0.54000,1.040417) (0.54750,1.044311) (0.55500,1.048160) (0.56250,1.051964) (0.57000,1.055721) (0.57750,1.059430) (0.58500,1.063090) (0.59250,1.066700) (0.60000,1.070258) (0.60750,1.073763) (0.61500,1.077215) (0.62250,1.080612) (0.63000,1.083954) (0.63750,1.087240) (0.64500,1.090468) (0.65250,1.093639) (0.66000,1.096750) (0.66750,1.099802) (0.67500,1.102793) (0.68250,1.105723) (0.69000,1.108592) (0.69750,1.111398) (0.70500,1.114140) (0.71250,1.116819) (0.72000,1.119434) (0.72750,1.121984) (0.73500,1.124469) (0.74250,1.126888) (0.75000,1.129241) (0.75750,1.131527) (0.76500,1.133745) (0.77250,1.135897) (0.78000,1.137980) (0.78750,1.139996) (0.79500,1.141943) (0.80250,1.143821) (0.81000,1.145630) (0.81750,1.147370) (0.82500,1.149040) (0.83250,1.150641) (0.84000,1.152172) (0.84750,1.153632) (0.85500,1.155023) (0.86250,1.156344) (0.87000,1.157594) (0.87750,1.158774) (0.88500,1.159883) (0.89250,1.160922) (0.90000,1.161890) (0.90750,1.162788) (0.91500,1.163615) (0.92250,1.164372) (0.93000,1.165059) (0.93750,1.165675) (0.94500,1.166221) (0.95250,1.166696) (0.96000,1.167102) (0.96750,1.167438) (0.97500,1.167704) (0.98250,1.167900) (0.99000,1.168027) (0.99750,1.168084) (1.00000,1.168088)};
\addlegendentry{$a=8$}
\addplot[thick,dashdotted,brown] coordinates {(0.00000,0.588064) (0.00750,0.588253) (0.01500,0.588812) (0.02250,0.589725) (0.03000,0.590979) (0.03750,0.592562) (0.04500,0.594462) (0.05250,0.596666) (0.06000,0.599166) (0.06750,0.601949) (0.07500,0.605008) (0.08250,0.608331) (0.09000,0.611912) (0.09750,0.615740) (0.10500,0.619809) (0.11250,0.624110) (0.12000,0.628636) (0.12750,0.633379) (0.13500,0.638333) (0.14250,0.643490) (0.15000,0.648845) (0.15750,0.654390) (0.16500,0.660120) (0.17250,0.666028) (0.18000,0.672108) (0.18750,0.678356) (0.19500,0.684764) (0.20250,0.691327) (0.21000,0.698040) (0.21750,0.704897) (0.22500,0.711894) (0.23250,0.719023) (0.24000,0.726281) (0.24750,0.733663) (0.25500,0.741162) (0.26250,0.748774) (0.27000,0.756494) (0.27750,0.764317) (0.28500,0.772237) (0.29250,0.780251) (0.30000,0.788352) (0.30750,0.796537) (0.31500,0.804800) (0.32250,0.813137) (0.33000,0.821542) (0.33750,0.830011) (0.34500,0.838539) (0.35250,0.847121) (0.36000,0.855753) (0.36750,0.864430) (0.37500,0.873147) (0.38250,0.881900) (0.39000,0.890684) (0.39750,0.899495) (0.40500,0.908327) (0.41250,0.917177) (0.42000,0.926040) (0.42750,0.934911) (0.43500,0.943786) (0.44250,0.952661) (0.45000,0.961531) (0.45750,0.970392) (0.46500,0.979239) (0.47250,0.988068) (0.48000,0.996876) (0.48750,1.005657) (0.49500,1.014408) (0.50250,1.023125) (0.51000,1.031802) (0.51750,1.040438) (0.52500,1.049027) (0.53250,1.057565) (0.54000,1.066049) (0.54750,1.074475) (0.55500,1.082838) (0.56250,1.091136) (0.57000,1.099365) (0.57750,1.107520) (0.58500,1.115599) (0.59250,1.123597) (0.60000,1.131512) (0.60750,1.139340) (0.61500,1.147077) (0.62250,1.154720) (0.63000,1.162267) (0.63750,1.169713) (0.64500,1.177056) (0.65250,1.184293) (0.66000,1.191420) (0.66750,1.198436) (0.67500,1.205336) (0.68250,1.212118) (0.69000,1.218779) (0.69750,1.225317) (0.70500,1.231729) (0.71250,1.238013) (0.72000,1.244165) (0.72750,1.250184) (0.73500,1.256068) (0.74250,1.261813) (0.75000,1.267418) (0.75750,1.272880) (0.76500,1.278198) (0.77250,1.283370) (0.78000,1.288393) (0.78750,1.293265) (0.79500,1.297985) (0.80250,1.302552) (0.81000,1.306962) (0.81750,1.311215) (0.82500,1.315309) (0.83250,1.319243) (0.84000,1.323015) (0.84750,1.326624) (0.85500,1.330068) (0.86250,1.333346) (0.87000,1.336458) (0.87750,1.339401) (0.88500,1.342175) (0.89250,1.344779) (0.90000,1.347211) (0.90750,1.349472) (0.91500,1.351560) (0.92250,1.353474) (0.93000,1.355214) (0.93750,1.356778) (0.94500,1.358168) (0.95250,1.359381) (0.96000,1.360417) (0.96750,1.361277) (0.97500,1.361959) (0.98250,1.362464) (0.99000,1.362790) (0.99750,1.362939) (1.00000,1.362949)};
\addlegendentry{$a=16$}
\addplot[thick,densely dashed,violet] coordinates {(0.00000,0.324785) (0.00750,0.325008) (0.01500,0.325667) (0.02250,0.326745) (0.03000,0.328230) (0.03750,0.330110) (0.04500,0.332373) (0.05250,0.335010) (0.06000,0.338011) (0.06750,0.341369) (0.07500,0.345075) (0.08250,0.349125) (0.09000,0.353510) (0.09750,0.358226) (0.10500,0.363268) (0.11250,0.368631) (0.12000,0.374311) (0.12750,0.380303) (0.13500,0.386604) (0.14250,0.393210) (0.15000,0.400117) (0.15750,0.407324) (0.16500,0.414826) (0.17250,0.422620) (0.18000,0.430704) (0.18750,0.439073) (0.19500,0.447727) (0.20250,0.456660) (0.21000,0.465871) (0.21750,0.475355) (0.22500,0.485111) (0.23250,0.495134) (0.24000,0.505421) (0.24750,0.515968) (0.25500,0.526773) (0.26250,0.537830) (0.27000,0.549136) (0.27750,0.560687) (0.28500,0.572478) (0.29250,0.584505) (0.30000,0.596764) (0.30750,0.609249) (0.31500,0.621955) (0.32250,0.634877) (0.33000,0.648010) (0.33750,0.661348) (0.34500,0.674884) (0.35250,0.688614) (0.36000,0.702531) (0.36750,0.716628) (0.37500,0.730899) (0.38250,0.745337) (0.39000,0.759935) (0.39750,0.774686) (0.40500,0.789583) (0.41250,0.804618) (0.42000,0.819783) (0.42750,0.835070) (0.43500,0.850473) (0.44250,0.865982) (0.45000,0.881589) (0.45750,0.897285) (0.46500,0.913063) (0.47250,0.928914) (0.48000,0.944829) (0.48750,0.960798) (0.49500,0.976814) (0.50250,0.992867) (0.51000,1.008948) (0.51750,1.025047) (0.52500,1.041155) (0.53250,1.057264) (0.54000,1.073363) (0.54750,1.089444) (0.55500,1.105496) (0.56250,1.121511) (0.57000,1.137479) (0.57750,1.153390) (0.58500,1.169234) (0.59250,1.185004) (0.60000,1.200687) (0.60750,1.216277) (0.61500,1.231762) (0.62250,1.247134) (0.63000,1.262383) (0.63750,1.277501) (0.64500,1.292477) (0.65250,1.307303) (0.66000,1.321969) (0.66750,1.336467) (0.67500,1.350787) (0.68250,1.364922) (0.69000,1.378862) (0.69750,1.392598) (0.70500,1.406123) (0.71250,1.419427) (0.72000,1.432503) (0.72750,1.445342) (0.73500,1.457937) (0.74250,1.470280) (0.75000,1.482362) (0.75750,1.494177) (0.76500,1.505717) (0.77250,1.516975) (0.78000,1.527943) (0.78750,1.538616) (0.79500,1.548986) (0.80250,1.559046) (0.81000,1.568791) (0.81750,1.578214) (0.82500,1.587309) (0.83250,1.596070) (0.84000,1.604491) (0.84750,1.612568) (0.85500,1.620295) (0.86250,1.627667) (0.87000,1.634678) (0.87750,1.641325) (0.88500,1.647603) (0.89250,1.653508) (0.90000,1.659034) (0.90750,1.664180) (0.91500,1.668941) (0.92250,1.673313) (0.93000,1.677293) (0.93750,1.680879) (0.94500,1.684067) (0.95250,1.686855) (0.96000,1.689240) (0.96750,1.691221) (0.97500,1.692794) (0.98250,1.693960) (0.99000,1.694715) (0.99750,1.695059) (1.00000,1.695081)};
\addlegendentry{$a=32$}
\end{axis}
\end{tikzpicture}
  \caption{Numerical density profiles $r_a=\psi_a^2$ for $a=0,4,8,16,32$ with $L=\nu=\gamma_0=\alpha=\kappa=1$, $d=0.25$, and $\sigma=0.5$.}
  \label{fig:density}
\end{figure}
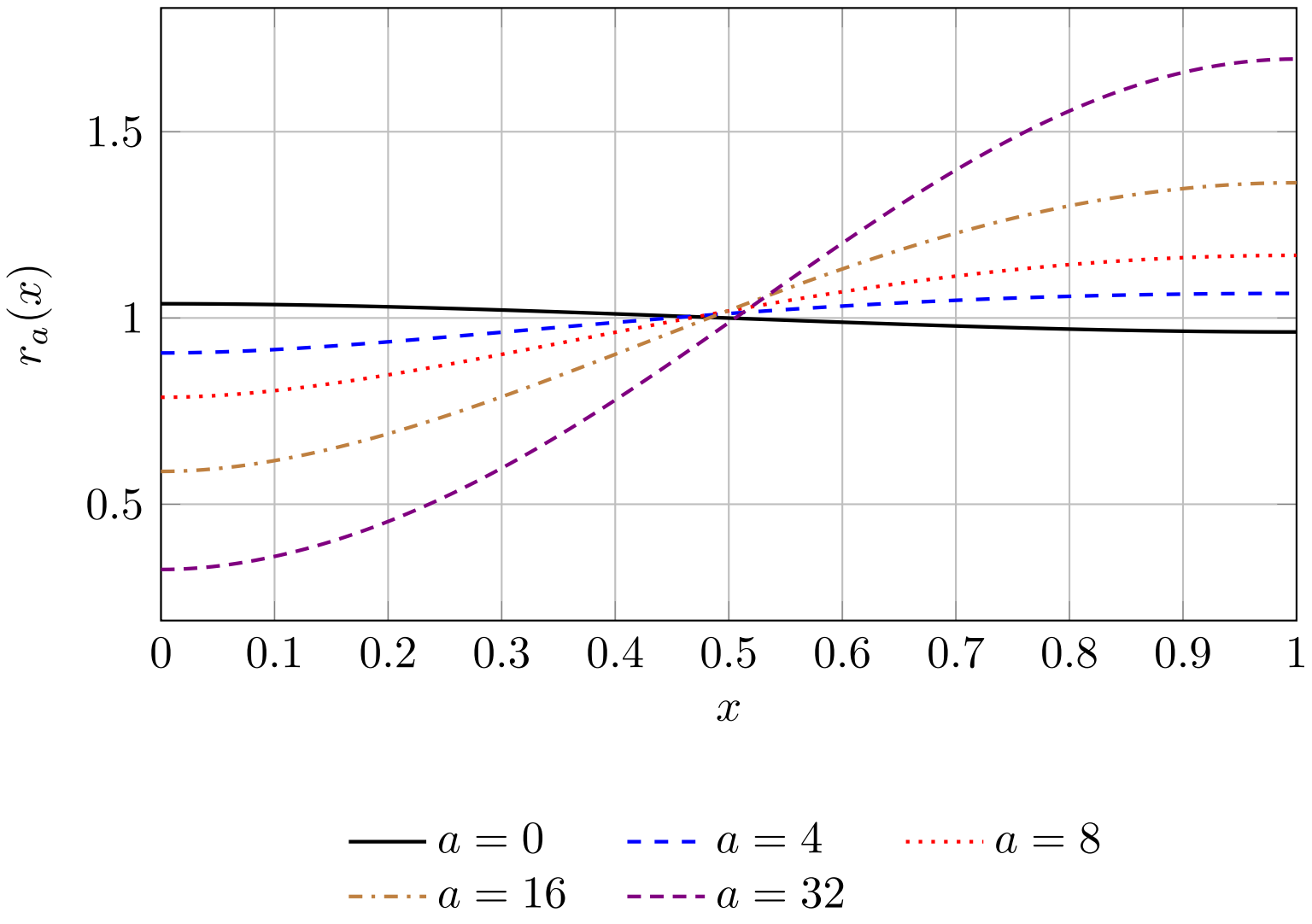

\subsection{The friction lower bound}\label{subsec:friction-bound}

A direct estimate of the negative part of the value-function gradient gives a lower bound for the critical coupling that grows linearly with friction.

\begin{proposition}[Friction lower bound]\label{prop:stationaryfriction}
Let
\begin{equation}\label{eq:Cw}
  C_w=\frac{L^{3/2}\norm{w'}_{L^2(0,L)}}{\pi\nu^2},
  \qquad
  \norm{w'}_{L^2(0,L)}
  =\Bigl(\frac{1-e^{-2L/d}}{2d}\Bigr)^{1/2}.
\end{equation}
Then $R(a)\le C_wa/\gamma_0$ for every $a\ge0$, and
\begin{equation}\label{eq:stationaryfrictionthreshold}
  \lambda_{\mathrm{st}}\ge\frac{\gamma_0}{C_w}.
\end{equation}
In particular, if $\gamma_0>\lambda C_w$, then $r_0$ is the unique positive normalized stationary density.  This sufficient condition is uniform in the smoothing scale $\sigma>0$.
\end{proposition}

\begin{proof}
Write $\mu=v_a'$ and $z=\min\{\mu,0\}\in H^1_0(0,L)$.  Differentiating the frozen Hamilton--Jacobi equation in space and using the zero-flux relation $r_a'=-r_a\mu/(\gamma_0\nu)$ gives
\[
  -\nu\mu''+\frac{\mu}{\gamma_0}\mu'
  +\frac{\alpha r_a}{\gamma_0\nu}\mu
  =\kappa+aw',
  \qquad
  \mu(0)=\mu(L)=0.
\]
Test with $z$.  Since $z=\mu$ on $\{\mu<0\}$ and $z=0$ otherwise, the convection term integrates to
\[
  \int_0^L\frac{\mu}{\gamma_0}\mu'z\dd x
  =\frac{1}{3\gamma_0}\int_0^L(z^3)'\dd x=0.
\]
The damping term satisfies $\alpha(\gamma_0\nu)^{-1}\int_0^Lr_a\mu z\dd x\ge0$, and $\kappa z\le0$.  Hence
\[
  \nu\norm{z'}_{L^2}^2
  \le a\int_0^Lw'z\dd x
  \le a\norm{w'}_{L^2}\norm z_{L^2}.
\]
The Dirichlet Poincar\'e inequality $\norm z_{L^2}\le(L/\pi)\norm{z'}_{L^2}$ gives
\[
  \norm{z'}_{L^2}\le\frac{aL\norm{w'}_{L^2}}{\pi\nu}.
\]
Using $\norm z_\infty\le\sqrt L\norm{z'}_{L^2}$ and $\int_0^Lr_a\dd x=1$, we obtain
\[
  R(a)\le\int_0^L(r_a')_+\dd x
  =-\frac1{\gamma_0\nu}\int_0^Lr_az\dd x
  \le\frac{\norm z_\infty}{\gamma_0\nu}
  \le\frac{C_wa}{\gamma_0}.
\]
Inserting this bound into the definition \eqref{eq:stationarycritical} gives bound \eqref{eq:stationaryfrictionthreshold}.  If $\gamma_0>\lambda C_w$, then $\lambda<\gamma_0/C_w\le\lambda_{\mathrm{st}}$, so Theorem~\ref{thm:stationarymultiplicity} gives uniqueness of $r_0$.  The bound uses only $\phi_\sigma\le p_+$, which is independent of $\sigma>0$.
\end{proof}

\begin{remark}[General depth costs and weights]\label{rem:generalweights}
The multiplicity argument extends to pairs $\ell,w\in C^2([0,L])$ that satisfy $\inf_{[0,L]}\ell'>0$, $\inf_{[0,L]}(-w')>0$, and $w>0$, together with the properties of $\phi_\sigma$ in Lemma~\ref{lem:phiproperties}.  The derivative bounds ensure that $\ell'+aw'$ has a definite sign on an initial interval of $a$ and the opposite sign for large $a$, so the zero and positive intervals persist.  The explicit constants in Proposition~\ref{prop:stationaryfriction} are computed for $\ell(x)=\kappa x$ and $w(x)=e^{-x/d}$.  The same mechanism applies to any such pair, with constants that depend on the pair.
\end{remark}

\subsection{Variation at the calm solution and local uniqueness}\label{subsec:calm-variation}

Since $r_0'\le0$ and $r_0$ is smooth with Neumann conditions, Lemma~\ref{lem:phiproperties} gives
\[
  \Ical_\sigma[r_0]=0,
  \qquad
  D\Ical_\sigma[r_0]=0,
  \qquad
  D^2\Ical_\sigma[r_0]=0.
\]
For every $\eta\in W^{1,\infty}(0,L)$ and every $\eps\in\R$,
\[
  0\le\Ical_\sigma[r_0+\eps\eta]
  \le\frac{\abs{\eps}^3}{\sigma^2}\int_0^L\abs{\eta_x}^3\dd x .
\]
Thus the feedback term $\lambda w\Ical_\sigma[m]$ vanishes to second order at the calm density.  In contrast, every activated stationary density has $a>a_{\mathrm{lo}}=\kappa d$ by Proposition~\ref{lem:stationaryresponse}.  Hence activated stationary solutions are separated from the calm solution by a positive gap in the amplitude parameter, and the linearization at the calm solution cannot detect them.

A stationary triple $(v,r,\varrho)$ generates matched finite-horizon data
\[
  m_0=r,\qquad g=v,\qquad
  m(t,x)=r(x),\qquad u(t,x)=v(x)+\varrho(T-t).
\]
The pair $(u,m)$ solves system \eqref{eq:model} with the same coupling, because $\Ical_\sigma[r]$ is constant in time and the stationary equations hold.  Different stationary densities give different initial densities $m_0$ and different terminal values $g$.  In particular, the calm triple $(v_0,r_0,\varrho_0)$ gives matched data $(r_0,v_0)$ whose finite-horizon solution exists for every $\lambda\ge0$.

The following corollary shows that the calm solution is locally unique for its matched data at every fixed finite coupling.  Its neighborhood may depend on the coupling and on $\sigma$.

\begin{corollary}[Local uniqueness at calm matched data]\label{cor:calmlocal}
Fix $\lambda_0\ge0$ and the calm matched data $m_0=r_0$, $g=v_0$.  Let $z_0=(u_0,r_0)$ with $u_0(t,x)=v_0(x)+\varrho_0(T-t)$.  Then there is a neighborhood $U$ of $z_0$ in the homogeneous trace space $z_0+X_M$ such that $z_0$ is the unique positive strong solution of system \eqref{eq:model} with $\lambda=\lambda_0$ in $U$.
\end{corollary}

\begin{proof}
Write $w_{\mathrm{wt}}(x)=e^{-x/d}$ for the spatial weight and denote a perturbation by $h=(v,n)\in X_M$.  Let $r_*=\min_{[0,L]}r_0>0$, and let $C_{\mathrm{emb}}$ be the constant in embedding \eqref{eq:embedding}.  Choose $\delta>0$ with $C_{\mathrm{emb}}\delta<r_*/2$; then $\norm h_X<\delta$ implies $r_0+n\ge r_*/2$ on $\overline{Q_T}$.  Define
\[
\begin{aligned}
\mathcal F_{\lambda_0}(h)=\Bigl(
&-(u_0+v)_t-\nu(u_0+v)_{xx}
+\frac{\abs{(u_0+v)_x}^2}{2\gamma_0}\\
&-\ell-\alpha(r_0+n)
-\lambda_0w_{\mathrm{wt}}\Ical_\sigma[r_0+n],\\
&n_t-\nu(r_0+n)_{xx}
-\frac{1}{\gamma_0}\p_x\bigl((r_0+n)(u_0+v)_x\bigr)
\Bigr).
\end{aligned}
\]
This map sends a neighborhood of $0$ in $X_M$ into $Y_M$.  Indeed, $h=(v,n)\in X_M$ satisfies $v(T)=0$, $n(0)=0$, and both spatial Neumann traces vanish, so $z_0+h$ has the same traces as $z_0$.  The density component has zero spatial integral for all $t$, so the spatial integral of $r_0+n$ is constant; integrating the second component in $x$ therefore gives zero for almost every $t$, and its boundary flux terms vanish.  Conversely, every strong solution with the same matched data differs from $z_0$ by an element of $X_M$.

For fixed $\sigma>0$, the embedding $W^{2,1}_r(Q_T)\hookrightarrow C([0,T];C^1([0,L]))$ and the Taylor estimate
\[
\norm{\Ical_\sigma[m+n]-\Ical_\sigma[m]-D\Ical_\sigma[m]n}_{C([0,T])}
\le\frac L2\norm{\phi_\sigma''}_\infty\norm{n_x}_\infty^2
\]
show that $\Ical_\sigma$ is continuously Fr\'echet differentiable from the strong density space into $C([0,T])$.  Hence the alarm term is continuously differentiable in the residual in $L^r(Q_T)$.  The quadratic Hamiltonian and the Fokker--Planck products are also continuously differentiable, because $\p_x(mu_x)=m_xu_x+mu_{xx}$ is a continuous bilinear map into $L^r$ under the strong embedding.  Thus $\mathcal F_{\lambda_0}$ is continuously differentiable near $0$.

The calm density satisfies $r_0'\le0$ and $\phi_\sigma'(r_0')=0$, so $D\Ical_\sigma[r_0]n=0$ for every admissible $n$.  Since $\mathcal F_{\lambda_0}(0)=0$, the derivative at $0$ is
\[
D\mathcal F_{\lambda_0}(0)(v,n)=
\begin{pmatrix}
-v_t-\nu v_{xx}+\dfrac{v_0'}{\gamma_0}v_x-\alpha n\\[1mm]
n_t-\nu n_{xx}-\p_x\Bigl(\dfrac{v_0'}{\gamma_0}n+\dfrac{r_0}{\gamma_0}v_x\Bigr)
\end{pmatrix}.
\]
This is the operator $B$ of Lemma~\ref{lem:inverse} with $a=\alpha>0$, $b=v_0'/\gamma_0$, and $c=r_0/\gamma_0>0$.  By Lemma~\ref{lem:inverse}, it is an isomorphism from $X_M$ to $Y_M$.  The inverse function theorem gives open neighborhoods of $0$ in $X_M$ and of $0$ in $Y_M$ on which $\mathcal F_{\lambda_0}$ is a diffeomorphism.  Intersecting the first neighborhood with the ball $\{\norm h_X<\delta\}$ keeps the density positive.  Hence $z_0$ is the unique positive strong solution with the calm matched data in a neighborhood of $z_0$; the neighborhood depends on $\lambda_0$ and $\sigma$ through the nonlinear derivative estimates.
\end{proof}

\begin{remark}[Further questions]\label{rem:furtherquestions}
\begin{enumerate}
  \item For fixed initial and terminal data, can sufficiently strong feedback produce multiple strong solutions of the finite-horizon system?
  \item Under a given dynamic or adjustment mechanism, which stationary equilibria are stable, and how does the initial state select among them?
\end{enumerate}
\end{remark}

\appendix
\section{Technical proofs}\label{app:proofs}
\renewcommand{\thesection}{\Alph{section}}

This appendix proves the linear parabolic estimates and the properties of the directional alarm stated in Section~\ref{sec:model}, together with the uniform inverse estimate of Section~\ref{subsec:forced}.  Throughout, the constants depend only on $T,L,\nu,r$ unless stated otherwise.

\subsection{Linear parabolic estimates}\label{subsec:linear-estimates}

We use the following standard estimates for the Neumann heat equation on $(0,L)$.  The periodic maximal $L^r$ regularity and periodic trace estimates are classical; for convenient formulations of the parabolic estimates used here we refer to Cirant \& Goffi \cite{cirant2021}.  The scaling to the interval is elementary.

\begin{lemma}[Maximal $L^r$ regularity]\label{lem:tracelift}
The trace map $W^{2,1}_{r,N}(Q_T)\to D_r$, $z\mapsto z(0)$, is continuous and surjective.  For every $h\in D_r$ and $F\in L^r(Q_T)$, the problem
\[
  z_t-\nu z_{xx}=F,\qquad z_x(t,0)=z_x(t,L)=0,\qquad z(0)=h
\]
has a unique solution $z\in W^{2,1}_{r,N}(Q_T)$, and there is a constant $C=C(T,L,\nu,r)$ such that
\begin{equation}\label{eq:tracelift-est}
  \norm{z}_{W^{2,1}_r(Q_T)}\le C\bigl(\norm{F}_{L^r(Q_T)}+\norm{h}_{W^{2-2/r}_r(0,L)}\bigr).
\end{equation}
The map $h\mapsto P^N_t h$ is a bounded linear lift from $D_r$ to $W^{2,1}_{r,N}(Q_T)$, where $P^N_t$ is the Neumann heat semigroup generated by $\nu\p_{xx}$.  It preserves the spatial integral and nonnegativity.  Time reversal gives the corresponding terminal-value lift.
\end{lemma}

\begin{lemma}[Compact embedding and interpolation]\label{lem:compact}
The map $h\mapsto(h,h_x)$ from $W^{2,1}_r(Q_T)$ to $C(\overline{Q_T};\R^2)$ is compact.  For every $\eps>0$ there is $C_\eps=C_\eps(T,L,r)$ such that for all $(v,n)\in W^{2,1}_r(Q_T)^2$,
\begin{equation}\label{eq:ehrling}
\begin{gathered}
  \norm{v_x}_{L^r}+\norm{n}_{L^r}+\norm{n_x}_{L^r}+\norm{n}_{L^\infty}\\
  \le\eps\bigl(\norm{v}_{W^{2,1}_r(Q_T)}+\norm{n}_{W^{2,1}_r(Q_T)}\bigr)
  +C_\eps\bigl(\norm{v}_{L^2}+\norm{n}_{L^2}\bigr).
\end{gathered}
\end{equation}
\end{lemma}

Let $G^N_t$ be the Neumann heat kernel of $\nu\p_{xx}$ on $(0,L)$.

\begin{lemma}[Neumann kernel bounds]\label{lem:kernelbounds}
For $0<t\le T$ and $1\le s<3/2$, there is a constant $C=C(T,L,\nu)$ such that
\begin{equation}\label{eq:kernelbounds}
\begin{gathered}
  \norm{P^N_t h}_{L^\infty(0,L)}
  \le C\bigl(1+t^{-1/4}\bigr)\norm{h}_{L^2(0,L)},\\
  \sup_{x\in[0,L]}\norm{\p_yG^N_t(x,\cdot)}_{L^2(0,L)}
  \le C\bigl(1+t^{-3/4}\bigr),\\
  \sup_{x\in[0,L]}\int_0^L\abs{\p_xG^N_t(x,y)}^s\dd y
  \le Ct^{-s+1/2}.
\end{gathered}
\end{equation}
\end{lemma}

\begin{lemma}[H\"older gain]\label{lem:heatholder}
Let $0<\beta<1$, let $h\in C^{2+\beta}([0,L])$ with $h'(0)=h'(L)=0$, and let $F\in C^{\beta/2,\beta}(\overline{Q_T})$.  Then the Neumann heat solution belongs to $C^{1+\beta/2,2+\beta}(\overline{Q_T})$, and there is a constant $C=C(T,L,\nu,\beta)$ such that
\[
  \norm{z}_{C^{1+\beta/2,2+\beta}}
  \le C\bigl(\norm{h}_{C^{2+\beta}}+\norm{F}_{C^{\beta/2,\beta}}\bigr).
\]
The same conclusion holds for the backward terminal-value problem.
\end{lemma}

The argument reduces the Neumann problem on $(0,L)$ to a periodic problem on $\T_{2L}=\R/(2L\mathbb Z)$ by even extension.

For $h\in W^{2,r}(0,L)$ define
\[
  (\Ecal h)(x)=h(\abs x),\qquad -L\le x\le L,
\]
and extend $2L$-periodically.  If $h'(0)=h'(L)=0$, then $\Ecal h$ and its first derivative are continuous at the junctions, and the second weak derivative is the even extension of $h''$.  Consequently,
\[
  \norm{\Ecal h}_{W^{2,r}(\T_{2L})}
  =2^{1/r}\norm{h}_{W^{2,r}(0,L)}
\]
for the norm given by the sum of the $L^r$ norms of the function and its first two derivatives.  The same identity holds for the four-term space-time norm on $W^{2,1}_{r,N}(Q_T)$.

Let $P^N_t$ be the Neumann heat semigroup on $(0,L)$ generated by $\nu\p_{xx}$, and let $P^{\T}_{t}$ be the periodic heat semigroup on $\T_{2L}$.  If $F$ is even and $h$ satisfies the Neumann condition, then $P^{\T}_t\Ecal h$ is even for every $t$, and its restriction to $(0,L)$ is $P^N_t h$.  The periodic heat kernel is nonnegative and has integral one, so the restriction preserves nonnegativity and the spatial integral.  The zero-trace estimates in \eqref{eq:heat-estimates} follow by applying periodic maximal regularity to the even extension of $h$ and $F$ when $h(0)=0$, and using the embedding \eqref{eq:embedding} for the second estimate.

\begin{proof}[Proof of Lemma~\ref{lem:tracelift}]
Let $s=2-2/r$ and $\beta=s-1=1-2/r$.  Since $r>3$, we have $\beta>1/r$.  If $h\in D_r$, then $k=h'\in W^{\beta,r}(0,L)$ and $k(0)=k(L)=0$.  We first prove the fractional Hardy inequality
\[
  \int_0^L\frac{\abs{k(x)}^r}{\dist(x,\{0,L\})^{\beta r}}\dd x
  \le C\norm{k}_{W^{\beta,r}(0,L)}^r.
\]
It suffices to consider a neighborhood of $x=0$.  For $j\ge0$, take
\[
  I_j=(2^{-j-1}L/2,\,2^{-j}L/2).
\]
Let $k_j$ be the mean of $k$ over $I_j$, and let
\[
  A_j=[k]_{W^{\beta,r}(I_j\cup I_{j+1})},
  \qquad
  \alpha_0=\beta-\frac1r>0.
\]
Jensen's inequality gives
\[
  \int_{I_j}\abs{k-k_j}^r\dd x\le\abs{I_j}^{\beta r}[k]_{W^{\beta,r}(I_j)}^r,
  \qquad
  \abs{k_j-k_{j+1}}\le C\abs{I_j}^{\alpha_0}A_j.
\]
Since $k_j\to k(0)=0$,
\[
  \abs{I_j}^{-\alpha_0}\abs{k_j}
  \le C\sum_{i\ge j}2^{-(i-j)\alpha_0}A_i.
\]
The geometric sequence belongs to $\ell^1$, and the discrete Young inequality controls the $\ell^r$ norm of the right-hand side.  The intervals $I_j\cup I_{j+1}$ overlap boundedly, so $\sum_jA_j^r\le C[k]_{W^{\beta,r}(0,L)}^r$.  Combining this with the local average estimate gives the Hardy inequality near $0$.  The endpoint $L$ is treated identically.

The first weak derivative of $\Ecal h$ is the odd extension of $k$.  The fractional seminorm across the junction $0$ is controlled by
\[
  \int_0^{L/2}\int_0^{L/2}
  \frac{\abs{k(x)+k(y)}^r}{(x+y)^{1+\beta r}}\dd y\dd x
  \le C\int_0^{L/2}\abs{k(x)}^r x^{-\beta r}\dd x,
\]
and the junction $L$ is analogous.  The remaining contributions are controlled by the interval seminorm and the $L^r$ norm.  Hence $\Ecal:D_r\to W^{s,r}(\T_{2L})$ is bounded.

Approximate $\Ecal h$ by smooth even $2L$-periodic functions $h_j$ in $W^{s,r}(\T_{2L})$, and approximate $\Ecal F$ by smooth even $2L$-periodic source terms $F_j$ in $L^r$.  The periodic heat equation with data $(h_j,F_j)$ has a smooth even periodic solution $z_j$.  Applying the periodic maximal regularity estimate to differences,
\[
  \norm{z_j-z_i}_{W^{2,1}_r((0,T)\times\T_{2L})}
  \le C\bigl(\norm{F_j-F_i}_{L^r}+\norm{h_j-h_i}_{W^{s,r}}\bigr),
\]
so $(z_j)$ is Cauchy in the strong space.  Its limit $z$ satisfies the equation, has trace $\Ecal h$ at $t=0$, and restricts to a solution of the Neumann problem on $(0,L)$.  Uniqueness follows from periodic maximal regularity applied to the difference of two solutions, or directly from the heat energy identity, and the same argument gives the maximal regularity estimate \eqref{eq:tracelift-est}.

When $F=0$, the smooth solutions are given by convolution with the periodic heat kernel, and the limit is $P^{\T}_t\Ecal h$.  Its restriction is $P^N_t h$.  The kernel is nonnegative and has integral one, which gives the positivity and mass preservation.  Finally, if $z\in W^{2,1}_{r,N}(Q_T)$, the trace $z(0)$ belongs to $W^{s,r}(0,L)$ by the trace theorem.  Since $s>1+1/r$, the first spatial derivative is continuous up to the boundary, so the Neumann condition holds at $t=0$ and $z(0)\in D_r$.  The trace map is therefore surjective.
\end{proof}

\begin{proof}[Proof of Lemma~\ref{lem:compact}]
Choose $s'$ with $1+1/r<s'<s=2-2/r$.  If $(h_j)$ is bounded in $W^{2,1}_r(Q_T)$, the trace theorem gives
\[
  \sup_{j,t}\norm{h_j(t)}_{W^{s,r}(0,L)}<\infty.
\]
The $L^r$ bound on $h_t$ gives, for $t,\tau\in[0,T]$,
\[
  \norm{h_j(t)-h_j(\tau)}_{L^r(0,L)}
  \le C\abs{t-\tau}^{1-1/r}.
\]
Interpolating between $L^r$ and $W^{s,r}$, and then using the one-dimensional Sobolev embedding, yields
\[
  \norm{h_j(t)-h_j(\tau)}_{C^1([0,L])}
  \le C\abs{t-\tau}^{(1-1/r)(1-s'/s)}.
\]
For each fixed $t$, the set $\{h_j(t)\}_j$ is bounded in $W^{s,r}(0,L)$ and hence relatively compact in $C^1([0,L])$.  The Banach-valued Arzel\`a--Ascoli theorem gives a subsequence converging in $C([0,T];C^1([0,L]))$.  This proves the compactness of $h\mapsto(h,h_x)$.

For the interpolation inequality \eqref{eq:ehrling}, denote its left-hand side by $p(v,n)$ and set $q(v,n)=\norm{v}_{L^2}+\norm{n}_{L^2}$.  Suppose that for some $\eps_0>0$ no constant $C_{\eps_0}$ exists.  Then there are $(v_j,n_j)\in W^{2,1}_r(Q_T)^2$ with $p(v_j,n_j)=1$ and
\[
  \eps_0\norm{(v_j,n_j)}_{W^{2,1}_r(Q_T)^2}+j\,q(v_j,n_j)<1.
\]
The sequence is bounded in $W^{2,1}_r(Q_T)^2$, and both components tend to zero in $L^2$.  By the compactness just proved, a subsequence converges in $C([0,T];C^1([0,L]))$.  The $L^2$ limit is zero, so the limiting function and its derivative are zero.  Hence $p(v_j,n_j)\to0$, contradicting the normalization $p(v_j,n_j)=1$.  This proves the interpolation inequality \eqref{eq:ehrling}.
\end{proof}

\begin{proof}[Proof of Lemma~\ref{lem:kernelbounds}]
Extend $h$ evenly across $x=0,L$ and $2L$-periodically.  By the reflection principle above, the Neumann solution is the restriction of the periodic solution on $\T_{2L}$.  Define the real-line Gaussian kernel and its $2L$-periodic summation by
\[
  K_t(z)=(4\pi\nu t)^{-1/2}\exp\Bigl(-\frac{z^2}{4\nu t}\Bigr),
  \qquad
  G_t^{\mathrm{per}}(z)=\sum_{k\in\mathbb Z}K_t(z+2kL),
\]
and define the Neumann heat kernel by
\[
  G_t^N(x,y)=G_t^{\mathrm{per}}(x-y)+G_t^{\mathrm{per}}(x+y).
\]
The real-line Gaussian satisfies
\[
  \norm{K_t}_{L^2}\le Ct^{-1/4},
  \qquad
  \norm{\p_zK_t}_{L^2}\le Ct^{-3/4},
  \qquad
  \norm{\p_zK_t}_{L^s}^s\le C_{\nu,s}t^{-s+1/2}.
\]
For the last estimate, use $\p_zK_t(z)=-\frac{z}{2\nu t}K_t(z)$ and substitute $z=\sqrt t\,\xi$; on the restricted range $1\le s<3/2$ the constant can be chosen uniform.  The periodization preserves these bounds up to a constant, because the sum over $k$ is controlled by the Gaussian decay and the intervals have bounded overlap; splitting the periodic sum on $[-L,L]$ into the central term and the remaining terms gives uniformly summable Gaussian tails for $0<t\le T$.  Consequently, the bounds \eqref{eq:kernelbounds} hold for $G^N_t$.
\end{proof}

\begin{proof}[Proof of Lemma~\ref{lem:heatholder}]
Extend $h$ and $F$ evenly across $x=0,L$ and $2L$-periodically.  The endpoint condition on $h'$ makes the extended initial value $C^{2+\beta}$ on the torus, and the even extension of $F$ preserves $C^{\beta/2,\beta}$.  Let $G_\rho$ be the periodic heat kernel of $\nu\p_{xx}$.  Gaussian derivative estimates and periodization give, for $j=2,3,4$ and $0<\rho\le T$,
\[
  \int_{\T_{2L}}\abs{\p_x^jG_\rho(y)}\dist(y,0)^\beta\dd y
  \le C\rho^{(\beta-j)/2},
  \qquad
  \int_{\T_{2L}}\p_x^jG_\rho(y)\dd y=0.
\]
Hence the second spatial derivative of the heat potential is the absolutely convergent integral
\[
  V_{xx}(t,x)=\int_0^t\int_{\T_{2L}}\p_{xx}G_{t-s}(y)
  \bigl(F(s,x-y)-F(s,x)\bigr)\dd y\dd s.
\]
Its sup norm is bounded by $CT^{\beta/2}[F]_{C_x^\beta}$.  For two spatial points at distance $\delta$, split the time integral at $\min\{\delta^2,T\}$.  The short-time part is controlled by the second-derivative kernel bound.  In the remaining part, translate the convolution variable and use the kernel-difference estimate
\[
  \int_{\T_{2L}}\abs{\p_x^3G_\rho(y+\xi)}\dist(y,0)^\beta\dd y
  \le C\bigl(\rho^{(\beta-3)/2}+\delta^\beta\rho^{-3/2}\bigr)
  \le C\rho^{(\beta-3)/2}
\]
for $\abs{\xi}\le\delta\le\sqrt\rho$.  The spatial mean value theorem then gives
\[
\begin{aligned}
  \abs{V_{xx}(t,x)-V_{xx}(t,x')}
  &\le C[F]_{C_x^\beta}
  \Bigl(\int_0^{\min\{\delta^2,T\}}\rho^{-1+\beta/2}\dd\rho\\
  &\quad+\delta\int_{\min\{\delta^2,T\}}^T\rho^{-3/2+\beta/2}\dd\rho\Bigr)
  \le C[F]_{C_x^\beta}\delta^\beta.
\end{aligned}
\]
For time differences, the new time slice is controlled by the second-derivative kernel bound.  The old-time part is split into $t-s\le\tau$ and $t-s>\tau$: the short interval is estimated using the second-derivative cancellation bound, while the long interval uses the identity $\p_\rho\p_{xx}G_\rho=\nu\p_x^4G_\rho$.  This gives
\[
\begin{aligned}
  \norm{V_{xx}(t+\tau)-V_{xx}(t)}_\infty
  &\le C[F]_{C_x^\beta}\\
  &\quad\times\Bigl(\tau^{\beta/2}+\tau\int_\tau^{T+\tau}\rho^{-2+\beta/2}\dd\rho\Bigr)
  \le C[F]_{C_x^\beta}\tau^{\beta/2}.
\end{aligned}
\]
The initial-value term $P^N_t h''$ has the same Hölder bounds by the same kernel estimates.  The time derivative is recovered from $z_t=\nu z_{xx}+F$.  For the time Hölder continuity of $z_x$, use the central difference quotient $D_{\rho_0} z(x)=(z(x+\rho_0)-z(x-\rho_0))/(2\rho_0)$ with step $\rho_0>0$.  The spatial Hölder bound for $z_{xx}$ gives $\norm{z_x(t)-D_{\rho_0} z(t)}_\infty\le C[z_{xx}(t)]_{C_x^\beta}\rho_0^{1+\beta}$.  The spatial Hölder bound for $z_t$ gives $\norm{D_{\rho_0} z(t+\tau)-D_{\rho_0} z(t)}_\infty\le C\tau\rho_0^{\beta-1}\sup_s[z_t(s)]_{C_x^\beta}$.  Taking $\rho_0=\sqrt\tau$ for $\tau\le(L/4)^2$ gives the required $(1+\beta)/2$ time Hölder bound for $z_x$.  Interpolation gives the bounds for the intermediate derivatives.  We first prove the estimates for smooth data and then pass to the limit: mollify with uniform Hölder bounds, obtain convergence in lower exponents or uniformly, and pass the estimates by lower semicontinuity.  Even symmetry gives the Neumann condition.
\end{proof}

\subsection{Properties of the directional alarm}\label{subsec:alarmproofs}

\begin{lemma}[Properties of $\phi_\sigma$ and $\Ical_\sigma$]\label{lem:phiproperties}
Let $\sigma>0$.  The function $\phi_\sigma$ belongs to $C^{2,1}(\R)$.  For $p>0$,
\begin{equation}\label{eq:aphiprime}
  \phi_\sigma'(p)=\frac{p^2(p^2+3\sigma^2)}{(\sigma^2+p^2)^2},
  \qquad
  \phi_\sigma''(p)=\frac{2\sigma^2p(3\sigma^2-p^2)}{(\sigma^2+p^2)^3},
\end{equation}
while $\phi_\sigma'(p)=\phi_\sigma''(p)=0$ for $p\le0$.  There is a constant $C$ independent of $\sigma$ such that
\[
\begin{gathered}
  0\le\phi_\sigma'\le\frac98,
  \qquad
  \norm{\phi_\sigma''}_{L^\infty(\R)}\le\frac{C}{\sigma},
  \qquad
  \Lip(\phi_\sigma'')\le\frac{C}{\sigma^2},\\
  0\le\phi_\sigma(p)\le p_+.
\end{gathered}
\]
The functional $\Ical_\sigma$ is defined on $W^{1,1}(0,L)$ and satisfies the Lipschitz inequality \eqref{eq:ailipschitz}.  It is twice continuously Fr\'echet differentiable on $W^{1,\infty}(0,L)$, with
\begin{equation}\label{eq:aivariations}
\begin{aligned}
  D\Ical_\sigma[m]\eta&=\int_0^L\phi_\sigma'(m_x)\eta_x\dd x,\\
  D^2\Ical_\sigma[m](\eta,\zeta)&=\int_0^L\phi_\sigma''(m_x)\eta_x\zeta_x\dd x.
\end{aligned}
\end{equation}
If $m\in H^2(0,L)$ satisfies $m_x\le0$ almost everywhere and $m_x(0)=m_x(L)=0$, then
\[
  \Ical_\sigma[m]=0,
  \qquad
  D\Ical_\sigma[m]=0,
  \qquad
  D^2\Ical_\sigma[m]=0.
\]
Moreover, for every $\eta\in W^{1,\infty}(0,L)$ and every $\eps\in\R$,
\begin{equation}\label{eq:cubicperturbation}
  0\le\Ical_\sigma[m+\eps\eta]
  \le \frac{\abs{\eps}^3}{\sigma^2}\int_0^L\abs{\eta_x}^3\dd x.
\end{equation}
\end{lemma}

\begin{proof}[Proof of Lemma~\ref{lem:phiproperties}]
Differentiating on $(0,\infty)$ gives the formulas in \eqref{eq:aphiprime}.  The right limits at $p=0$ vanish, so the formulas extend continuously to $\R$ with the stated values on $(-\infty,0]$.

Set $s=p/\sigma$.  Then $\phi_\sigma'(p)=s^2(s^2+3)/(s^2+1)^2$, whose maximum on $[0,\infty)$ is $9/8$, attained at $s=\sqrt3$.  The second derivative is $\sigma^{-1}$ times a bounded rational function of $s$, which gives the bound $C/\sigma$.  Differentiating once more,
\[
  \phi_\sigma'''(p)=\frac{6\sigma^2(p^4-6\sigma^2p^2+\sigma^4)}{(\sigma^2+p^2)^4},
\]
and the right-hand side is bounded by $C/\sigma^2$ on $p>0$.  Since $\phi_\sigma''$ is continuous at $p=0$, this gives the global Lipschitz bound and the regularity $\phi_\sigma\in C^{2,1}(\R)$.

Since $\phi_\sigma(0)=0$ and $0\le\phi_\sigma'\le9/8$, the functional $\Ical_\sigma$ is finite on $W^{1,1}(0,L)$ and the Lipschitz bound \eqref{eq:ailipschitz} follows from the mean value theorem and Hölder's inequality.

For $m\in W^{1,\infty}(0,L)$ and $\eta\in W^{1,\infty}(0,L)$, Taylor's formula gives
\[
  \phi_\sigma(m_x+\eta_x)-\phi_\sigma(m_x)
  =\phi_\sigma'(m_x)\eta_x+\frac12\phi_\sigma''(m_x)\eta_x^2+R_2,
\]
where $\abs{R_2}\le C\sigma^{-2}\abs{\eta_x}^3$ by the bound on $\Lip(\phi_\sigma'')$.  Integrating over $(0,L)$ gives the first and second variations \eqref{eq:aivariations}.  The uniform continuity of $\phi_\sigma''$ gives the continuity of the second derivative, and the remainder bound shows that the second Fr\'echet derivative is continuous.

If $m\in H^2(0,L)$ satisfies $m_x\le0$ almost everywhere and $m_x(0)=m_x(L)=0$, then $\phi_\sigma(m_x)=\phi_\sigma'(m_x)=\phi_\sigma''(m_x)=0$ almost everywhere.  Hence $\Ical_\sigma[m]=0$ and, by formulas \eqref{eq:aivariations}, $D\Ical_\sigma[m]=0$ and $D^2\Ical_\sigma[m]=0$.  For every $\eta\in W^{1,\infty}(0,L)$ and every $\eps\in\R$, the inequality $m_x\le0$ gives
\[
  (m_x+\eps\eta_x)_+\le\abs{\eps}\abs{\eta_x},
\]
and therefore
\[
  0\le\Ical_\sigma[m+\eps\eta]
  \le\frac1{\sigma^2}\int_0^L(m_x+\eps\eta_x)_+^3\dd x
  \le\frac{\abs{\eps}^3}{\sigma^2}\int_0^L\abs{\eta_x}^3\dd x.
\]
This proves inequality \eqref{eq:cubicperturbation}.
\end{proof}

\subsection{The uniform inverse estimate}\label{subsec:inverseproof}

\begin{proof}[Proof of Lemma~\ref{lem:inverse}]
Let $\mathcal L(v,n)=(-v_t-\nu v_{xx},\,n_t-\nu n_{xx}-\p_x(cv_x))$.  The operator $\mathcal L$ is an isomorphism from $X$ to $Y$.  Indeed, the first equation determines $v$ from $F$ with zero terminal value, and the second determines $n$ from $H$ and $v$ with zero initial value.  The difference $B-\mathcal L$ is
\[
  (B-\mathcal L)(v,n)=\bigl(bv_x-an,\;-bn_x-b_xn\bigr).
\]
The map $(v,n)\mapsto(v_x,n,n_x)$ is compact from $W^{2,1}_r(Q_T)^2$ to $L^r(Q_T)^3$ by Lemma~\ref{lem:compact}, and $b_x\in L^r(Q_T)$.  In the term $b_xn$, compact convergence of $n$ in $L^\infty$ is used; it is provided by the same compact embedding.  Hence $B-\mathcal L$ is compact, and $B$ is a Fredholm operator of index zero.

If $B(v,n)=(F,H)$, then multiplying the first equation by $-n$, the second by $v$, adding, and integrating over $Q_T$ gives the duality identity
\begin{equation}\label{eq:duality}
  \int_{Q_T}\bigl(an^2+c\abs{v_x}^2\bigr)\dd x\dd t
  =\int_{Q_T}(Hv-Fn)\dd x\dd t .
\end{equation}
The boundary terms vanish because $v_x=n_x=0$ at $x=0,L$, and the time terms vanish because $v(T)=0$ and $n(0)=0$.  If $F=H=0$, then $n=0$ and $v_x=0$.  The first equation and $v(T)=0$ give $v=0$.  Hence $B$ is injective, and the Fredholm alternative gives that $B$ is an isomorphism.

For the quantitative estimate, multiply the first equation by $v$ and integrate in space.  Young's inequality for the convection term and the reverse Gronwall inequality give
\[
  \norm{v}_{L^2(Q_T)}
  \le K_v\bigl(a^*\norm{n}_{L^2(Q_T)}+\norm{F}_{L^2(Q_T)}\bigr),
\]
where
\[
  K_v=\sqrt T\exp\Bigl(\frac{1+\norm{b}_\infty^2/\nu}{2}T\Bigr).
\]
Substituting this into the duality identity \eqref{eq:duality} and using $a\ge a_0$, $c\ge c_0$ gives
\[
  \frac{a_0}{2}\norm{n}_{L^2}^2+c_0\norm{v_x}_{L^2}^2\le C_3 d_2^2,
  \qquad
  \norm{v}_{L^2}+\norm{n}_{L^2}\le C_2d_2,
\]
where $d_2=(\norm{F}_{L^2}^2+\norm{H}_{L^2}^2)^{1/2}$ and
\[
  C_3=\frac{1+(K_va^*)^2}{2a_0}+\frac{K_v}{2},
  \qquad
  K_n=\sqrt{2C_3/a_0},
  \qquad
  C_2=K_n+K_v(a^*K_n+1).
\]
The maximal regularity estimate \eqref{eq:heat-estimates} gives
\[
\begin{aligned}
  \norm{v}_{W^{2,1}_r(Q_T)}&\le C_H\bigl(\norm{F}_{L^r}
  +B_0(\norm{v_x}_{L^r}+\norm{n}_{L^r})\bigr),\\
  \norm{n}_{W^{2,1}_r(Q_T)}&\le C_H\bigl(\norm{H}_{L^r}
  +B_0(\norm{n_x}_{L^r}+\norm{n}_\infty+\norm{v}_{W^{2,1}_r(Q_T)}+\norm{v_x}_{L^r})\bigr),
\end{aligned}
\]
with $B_0\ge\max\{1,\norm{b}_\infty,\norm{b_x}_{L^r},\norm{c}_\infty,\norm{c_x}_\infty,a^*\}$.  Combining these inequalities and applying the Ehrling inequality \eqref{eq:ehrling} with $\eps=(2C_0)^{-1}$, where $C_0=C_H(2+C_HB_0)(1+B_0)$, absorbs the high-order terms.  Since $r>2$, $d_2\le\abs{Q_T}^{1/2-1/r}(\norm{F}_{L^r}+\norm{H}_{L^r})$.  This proves the inverse estimate \eqref{eq:inverse} with
\[
  M=2C_0\bigl(1+C_\eps C_2\abs{Q_T}^{1/2-1/r}\bigr).
\]
Finally, integrating the second equation over space gives $\p_t\int_0^Ln\dd x=\int_0^LH\dd x$.  Since $n(0)=0$, the inverse maps $Y_M$ into $X_M$, and the restriction is an isomorphism.
\end{proof}

\setlength{\bibsep}{1pt plus 1pt}

\end{document}